\documentclass[11pt,reqno]{amsart}
\usepackage{amsmath,amssymb,amsthm,mathtools}
\usepackage[letterpaper,margin=1.05in]{geometry}
\usepackage[colorlinks=true,linkcolor=blue,citecolor=blue,urlcolor=blue]{hyperref}
\allowdisplaybreaks[1]
\advance\skip\footins by 0pt minus 3pt\relax
\numberwithin{equation}{section}

\theoremstyle{plain}
\newtheorem{theorem}{Theorem}[section]
\newtheorem{proposition}[theorem]{Proposition}
\newtheorem{lemma}[theorem]{Lemma}
\newtheorem{corollary}[theorem]{Corollary}

\theoremstyle{definition}
\newtheorem{definition}[theorem]{Definition}

\theoremstyle{remark}
\newtheorem{remark}[theorem]{Remark}

\newcommand{\PP}{\mathbb P}
\newcommand{\DD}{\mathbb D}
\newcommand{\CC}{\mathbb C}
\newcommand{\ZZ}{\mathbb Z}
\newcommand{\RR}{\mathbb R}
\newcommand{\QQ}{\mathbb Q}
\newcommand{\ddc}{dd^c}
\newcommand{\ev}{\operatorname{ev}}
\newcommand{\res}{\operatorname{res}}
\newcommand{\Gr}{\operatorname{Gr}}
\newcommand{\codim}{\operatorname{codim}}
\newcommand{\codH}{\operatorname{codim}_{\mathrm H}}
\newcommand{\bad}{\mathcal B}
\newcommand{\alg}{\mathcal A}
\DeclareMathOperator{\Height}{ht}
\DeclareMathOperator{\ord}{ord}
\DeclareMathOperator{\proj}{proj}
\DeclareMathOperator{\rad}{rad}
\DeclareMathOperator{\supp}{supp}

\title[Kobayashi Hyperbolicity Conjecture]{Kobayashi Hyperbolicity Conjecture}
\author{Bin Guo}
\address[Bin Guo]{Academy of Mathematics and Systems Science, Chinese Academy of Sciences, Beijing 100190, China}
\email{guobin@amss.ac.cn}
\author{Lei Hou}
\address[Lei Hou]{Academy of Mathematics and Systems Science, Chinese Academy of Sciences, Beijing 100190, China}
\email{houlei@amss.ac.cn}
\author{Song-Yan Xie}
\address[Song-Yan Xie]{State Key Laboratory of Mathematical Sciences, Academy of Mathematics and Systems Science, Chinese Academy of Sciences, Beijing 100190, China; School of Mathematical Sciences, University of Chinese Academy of Sciences, Beijing 100049, China}
\email{xiesongyan@amss.ac.cn}
\date{\today}
\hypersetup{
  pdftitle={Kobayashi Hyperbolicity Conjecture},
  pdfauthor={Bin Guo, Lei Hou, Song-Yan Xie}
}

\begin{document}

\begin{abstract}
For sufficiently large \(n\), almost every degree-\(d\) hypersurface
in \(\mathbb P^n\) is Kobayashi hyperbolic for \(d\ge2n-2\), and
its complement is Kobayashi hyperbolic for \(d\ge2n+1\).
Here ``almost every'' refers to Fubini--Study volume on the space
of equations at each fixed degree. Both degree thresholds are sharp.
The corresponding exceptional loci have real Hausdorff codimensions
\(2(d-2n+3)\) and \(2(d-2n)\), respectively, both in the full
parameter space and in the smooth hypersurface locus.

The proof compares analytic upper and algebraic lower bounds for
the same projective height by varying the defining equation,
without requiring the entire curves to vary smoothly.
\end{abstract}

\maketitle
\enlargethispage{3pt}

\begingroup
\setcounter{tocdepth}{1}
\tableofcontents
\endgroup

\section{Introduction}\label{sec:intro}

For a complex manifold \(X\), a point \(p\in X\) and a vector
\(v\in T_pX\), the Kobayashi--Royden infinitesimal pseudometric
is defined as follows~\cite{KobayashiSpaces,RoydenKobayashi}:
\[
 \kappa_X(p;v)=\inf\bigl\{r>0:\ \exists f\colon\mathbb D\to X
 \text{ holomorphic with } f(0)=p\text{ and } r f'(0)=v\bigr\}.
\]
The manifold \(X\) is \emph{Kobayashi hyperbolic} if this pseudometric
is locally uniformly nondegenerate.

Kobayashi conjectured that a very general hypersurface in projective space
is hyperbolic in sufficiently high degree~\cite{Kobayashi1970}.
For \(n\ge3\), a sharper formulation predicts hyperbolicity for
\(d\ge2n-1\)~\cite[p.~2031]{ShiffmanZaidenbergFermat}. For \(n\ge1\),
its logarithmic counterpart predicts that the complement of a
very general degree-\(d\) hypersurface in \(\PP^n\) is Kobayashi
hyperbolic for \(d\ge2n+1\).
Here \emph{very general} means outside a countable union of proper
closed algebraic subsets of the space of equations.

For compact complex manifolds, Brody~\cite{Brody} characterized
Kobayashi hyperbolicity by the absence of nonconstant entire curves.
Duval~\cite{Duval} gave an equivalent isoperimetric criterion:
in a fixed Hermitian metric, the area of every holomorphic disk
smooth up to the boundary is bounded by a uniform multiple
of its boundary length.

Beginning with Clemens's work~\cite{ClemensGeneric,VoisinClemens,ClemensRan},
genus bounds rule out rational and elliptic curves on very general
hypersurfaces of sufficiently high degree. Such bounds do not
exclude entire curves whose Zariski closure has dimension greater
than one.

For hypersurfaces and their complements, the dependence on degree
also appears in the study of the Oka property. This property
expresses holomorphic flexibility; Forstneri\v{c} characterized it
by convex approximation~\cite{Forstneric}.
It is conjectured
that every smooth projective manifold special in Campana's sense~\cite{CampanaSpecial}
is Oka (see~\cite[Question~1.8]{CampanaWinkelmannSpecial} and~\cite[Conjectures~10.1 and~10.2]{AnEtAlOka}).
Recent work gives a nearly complete picture
of which smooth projective hypersurfaces are Oka (see~\cite[Theorem~1.13]{AnEtAlOka}
and~\cite{ForstnericICM}) and a complete classification for their
complements~\cite[Theorem~1.14]{AnEtAlOka}. The progress on the Oka side inspired us to seek comparably precise
degree bounds for Kobayashi hyperbolicity.

\subsection{Main results}

For a nonzero
homogeneous polynomial $F$ of degree $d$
in the coordinates of $\PP^n$, write $X_F$ for its reduced zero locus
and $U_F=\PP^n\setminus X_F$. 
The simplest obstructions already come from lines. A line contained
in $X_F$ is a copy of $\PP^1$ and carries a
nonconstant entire curve. If a line $L$ meets $X_F$ in exactly two
points, then $L\setminus X_F\simeq\CC^*$ carries one by the
exponential map.

In the compact case, these line obstructions suggest the sharper
threshold $2n-2$ for $n\ge4$~\cite{PR}, already in the
general-type range.

Set
\begin{equation}\label{eq:parameter-notation}
\begin{aligned}
 V_{n,d}&=H^0(\PP^n,\mathcal O(d)),& N_{n,d}&=\binom{n+d}{n},\\
 \mathcal P_{n,d}&=\PP(V_{n,d}),& p_{n,d}&=N_{n,d}-1 .
\end{aligned}
\end{equation}
Here $\PP(V)$ parametrizes one-dimensional subspaces of $V$. Write
$V_d=V_{n,d}$ and $N_d=N_{n,d}$. The smooth hypersurface locus
is $\mathcal P_{n,d}^{\mathrm{sm}}$. The exceptional loci $\bad_{X,n,d}$
and $\bad_{U,n,d}$ record failure of hyperbolicity of $X_F$ and $U_F$,
respectively. In the Fubini--Study metric, $\codH$ denotes real ambient
dimension minus Hausdorff dimension, and \emph{almost every} refers
to Fubini--Study volume. On the compact parameter space all smooth
Riemannian metrics are bi-Lipschitz equivalent, so the Hausdorff
dimensions and volume-null sets do not depend on the chosen metric.

\begin{theorem}\label{thm:sharp-endpoint}
There is an integer $n_0$ such that the following assertions hold
for every $n\ge n_0$. At each degree $d\ge2n-2$, almost every
$X_F$ is Kobayashi hyperbolic; at each degree $d\ge2n+1$, almost
every $U_F$ is Kobayashi hyperbolic.

The corresponding exceptional loci in $\mathcal P_{n,d}$ have
real Hausdorff codimensions
\begin{align}
 \codH\bad_{X,n,d} &= 2(d-2n+3) & (d\ge2n-2),\label{eq:codim-X}\\
 \codH\bad_{U,n,d} &= 2(d-2n)   & (d\ge2n+1).\label{eq:codim-U}
\end{align}
The codimensions are unchanged on the smooth locus
$\mathcal P_{n,d}^{\mathrm{sm}}$.
\end{theorem}

The full-measure conclusion does not by itself imply hyperbolicity
for a very general equation.

\begin{remark}\label{rem:constants}
One may take $n_0=9\cdot10^{13}$ for both assertions, uniformly in $d$.
Section~\ref{sec:closing} gives the constants. In high degrees the same
codimension formulas hold already for \(n\ge8\); see
Corollary~\ref{cor:fixed-dimension-high-degree}.
\end{remark}

Classical line obstructions explain the sharpness of the degree
thresholds. For $n\ge3$, a hypersurface of degree $2n-3$ contains
a line~\cite[Theorem~2.1]{DebarreManivel}, and a general hypersurface
of degree $2n$ meets a line in two points
\cite[Theorem~1]{ZaidenbergDegree2n}. In the degree ranges of the
theorem, the same line incidences give the upper bounds on
exceptional codimension, even on the smooth locus
(Corollary~\ref{cor:line-upper-bounds}). Section~\ref{sec:algebraic-witness}
shows that allowing any entire curve with one-dimensional Zariski
closure does not increase the Hausdorff dimension of these loci.

Together with the companion paper~\cite{GHXSeriesII}, this settles
the sharp full-measure degree thresholds in all sufficiently large
dimensions and in many lower dimensions. The remaining cases are
discussed in Subsection~\ref{subsec:companion-papers}.

To bound the size of the exceptional family, we vary the defining
equation without assuming that the entire curves vary smoothly.
A family that is too large would yield a moving space of linear
functionals containing point evaluation, with incompatible analytic
upper and algebraic lower bounds for its projective height.
Near the logarithmic threshold, one branch of the argument compares
several nested spaces.

\subsection{Diophantine motivation}
Lang's conjectures relate entire curves to rational points.
For a smooth projective variety $X$ over a number field, the
Zariski closure of the images of nonconstant entire curves is
expected to be the smallest algebraic subset outside which there
are only finitely many rational points over each fixed finite
extension of the ground field~\cite{LangBull,Lang}.
In particular, if $X$ is Kobayashi hyperbolic, then $X(L)$ is
expected to be finite for every finite extension $L$ of the ground field.

Vojta's dictionary gives a quantitative form of the analogy,
relating the Nevanlinna characteristic of an entire curve to the
height of a rational point~\cite{Vojta,VojtaCime}.
On the geometric side, the Green--Griffiths--Lang conjecture stipulates
that all nonconstant entire curves on a projective variety of general
type lie in one proper algebraic subset~\cite{GreenGriffiths,Lang}.\footnote{On December~7, 2026, Levent
Alp\"oge announced, jointly with an unnamed collaborator and with
extensive use of Claude, results including Vojta's and Bombieri--Lang
conjectures; the publicly available
\href{https://github.com/riccardobrasca/statements_12_07}{Lean files}
contain statements rather than proofs. In line with the philosophy of
Vojta's dictionary, we anticipate that their methods, once available
and verified, can be applied to the Green--Griffiths--Lang conjecture,
at least for hypersurfaces, and will complement our approach here.}
Algebraic degeneracy is thus a first step toward the geometric
counterpart of Lang's conjecture on rational points. For the
hypersurfaces and complements considered here, we seek the stronger
conclusion of Kobayashi hyperbolicity.

\subsection{Jet differential approaches}
Bloch used differential expressions to constrain entire curves~\cite{Bloch}.
Green and Griffiths gave this approach an algebraic formulation~\cite{GreenGriffiths},
and Demailly developed its invariant form~\cite[Section~6]{DemaillyJets}.
On a smooth projective variety, let $\omega_1,\ldots,\omega_r$ be
negatively twisted jet differentials. The fundamental vanishing theorem
says that each $\omega_i$ vanishes on the jets of every entire curve
(see~\cite{GreenGriffiths}, \cite[Theorem~3]{SiuYeungExamples},
and~\cite[Theorem~8.15]{DemaillyVanishing}).
The difficulty is to control their common base locus, the set of jets
on which all the $\omega_i$ vanish. Even for $1$-jet differentials, it is difficult to find enough negatively
twisted forms with no common zero on the projectivized tangent bundle. Debarre's ampleness
conjecture~\cite{DebarreAmple} asks for such a construction on general
complete intersections of at least $N/2$ hypersurfaces of sufficiently
high degrees in $\PP^N$; equivalently, their cotangent bundles should
be ample. Xie~\cite{XieAmpleness} solved the conjecture in full
generality using Brotbek's explicit symmetric
differentials~\cite{BrotbekSymmetric}; see also Brotbek and
Darondeau~\cite{BrotbekDarondeau} for an alternative proof obtained
shortly afterwards. In dimension two, recent work also treats invariant
$2$-jet differentials~\cite{CHLX,HHMX}.

Inspired by work of Clemens, Ein and Voisin,
Siu~\cite{SiuICM,SiuAbel} developed an approach to the hyperbolicity
of hypersurfaces using slanted vector fields.
Merker~\cite{MerkerSlanted} gave explicit constructions with
controlled pole orders.
Diverio, Merker and Rousseau proved algebraic degeneracy of entire
curves on generic smooth hypersurfaces in $\PP^n$ for $n\ge3$ and
$d\ge 2^{(n-1)^5}$~\cite[Theorem~1.1]{DMR}.
Siu~\cite[Theorems~1.1 and~1.2]{Siu} proved hyperbolicity of generic
hypersurfaces in sufficiently high degree.
Darondeau~\cite{DarondeauSlanted} improved the pole-order estimates
for slanted vector fields.
Brotbek gave another proof of hyperbolicity for general hypersurfaces
of sufficiently high degree, using Wronskians~\cite{Brotbek} (see also~\cite{LogWronskians}).
Riedl and Yang used a Grassmannian technique to deduce hyperbolicity
in lower dimension from algebraic degeneracy in higher
dimension~\cite{RiedlYang}.
B\'erczi and Kirwan obtained the best previously known asymptotic
degree bound in general dimension for hyperbolicity of generic smooth
hypersurfaces: $d\ge16(2n-3)^3(10n-11)$ in $\PP^n$~\cite{BercziKirwan}. For surfaces in $\PP^3$ and complements of plane curves, recent
work by Xie and Zhao~\cite{XieZhao} and by Cui, Hou, Liu and
Xie~\cite[Theorem~1.1]{CHLX} combines improved degree bounds with
results on a Zariski-open set of parameters.

Jet differentials constrain entire curves on individual hypersurfaces.
Our argument instead uses finite jets to bound the size of the
exceptional family; it does not directly address the
Green--Griffiths--Lang conjecture for a fixed manifold of general type.

\subsection{Nevanlinna theory}
On the logarithmic side, the question of whether an entire curve
meets the hypersurface leads to a quantitative one: how often must
it meet the hypersurface?
Huynh, Vu and Xie proved a Second Main Theorem with truncation at one
for algebraically nondegenerate entire curves with respect to general
hypersurfaces of sufficiently high degree~\cite[Main Theorem]{HuynhVuXieSMT}.
For a related use of projective differentiation and harmonic
estimates, see~\cite[\S\S3--4]{DuXieDefects}.

In our argument, Nevanlinna theory provides a common growth scale
for disks arising from different equations. We use the
Shimizu--Ahlfors characteristic for this
purpose~\cite{ShimizuCharacteristic,AhlforsCovering}.
Ahlfors currents can vary with the choice of disks, even for a fixed
entire curve~\cite{HuynhXieAhlfors,XieCurrents}.
Averaging the joint disks with the same radial weight and normalizing
by the spatial characteristic gives the current used in the height
comparison, in the spirit of McQuillan's Nevanlinna
currents~\cite[\S\S0.3--0.4]{McQuillanFoliations}.

\subsection{Constructing hyperbolic examples}
Masuda and Noguchi constructed hyperbolic hypersurfaces in arbitrary
dimension~\cite{MasudaNoguchi}. Siu and Yeung, and later Shiffman and
Zaidenberg, obtained constructions of quadratic degree in the ambient
dimension (see~\cite[Theorem~4]{SiuYeungExamples}
and~\cite[Theorems~1 and~2]{ShiffmanZaidenbergFermat}).
Deformation gives lower-degree examples in small dimensions, including
Zaidenberg's plane quintic with hyperbolic complement~\cite{ZaidenbergStability}
and Duval's sextic in \(\PP^3\) and octic in \(\PP^4\)~\cite{DuvalSextic,DuvalOctic}
(see also Huynh~\cite{HuynhConstruction,HuynhExamples}).

Brody's theorem turns a smooth hyperbolic example into an open
family~\cite{Brody}, but gives no quantitative lower bound
for its volume. In seeking examples of linear degree, we were
led to study the size of the nonhyperbolic locus.

\subsection{Origin of the method}
The starting point was a Bertini question for entire curves. Clemens's
theorem rules out rational curves on very general hypersurfaces of
degree \(d\ge 2n-1\) in \(\PP^n\)~\cite[p.~629, after Theorem~1.1]{ClemensGeneric}; see also~\cite{VoisinClemens}.
At fixed map degree, the moduli space of stable maps is proper, so the
incidence of maps with hypersurfaces projects to a closed subset of the
space of equations~\cite[Theorem~1]{FultonPandharipandeStableMaps}. An equation outside the projected incidence
has a neighborhood disjoint from it, but this argument gives no quantitative
control of the neighborhood's Lebesgue measure as the map degree varies.
We asked for a quantitative estimate: how likely is a small neighborhood
of a random equation to contain an equation whose hypersurface contains
a rational curve?

For entire curves, Brody normalization gives compactness but no
finite-dimensional parameter space~\cite{TsukamotoBrody,TsukamotoMean}.
We obtain a finite-dimensional replacement by approximating
holomorphic disks in $\PP^n$ by rational maps, an approach suggested
by the Oka property of the ambient space~\cite{Forstneric}.
As in~\cite[Sections~4--5]{DuGuoXieFano}, we control area and keep
a marked derivative from collapsing. Here the approximants provide
a finite-dimensional family in which coefficients can vary,
rather than a limiting rational curve. The construction is outlined
in Subsection~\ref{subsec:reference-disks-overview} and carried out
in Sections~\ref{sec:disk-preparation}--\ref{sec:graph-selection}.
We were also influenced by approximation with jet
interpolation~\cite{DuGuoXieApprox} and by the use of prescribed disk
variations~\cite[Proposition~4.3]{OAICanonical}. A recent algebraic proof
of the Miyaoka--Mori criterion in characteristic zero uses finite jets
to obtain polynomial maps by turning truncated equations into exact
identities~\cite[Section~1.1 and Theorem~4.2]{GuoXieMiyaokaMori}.
Here we likewise work directly with finite jets rather than jet
differentials, but we retain and estimate the residuals.

Another source of inspiration was Bloch and P\'olya's work on random
polynomials~\cite{BlochPolya}. Later work on random polynomials and
random holomorphic sections revealed a striking degree of rigidity
in their zeros across different probabilistic models, reflected in
equilibrium distributions~\cite{ShiffmanZelditchEquilibrium},
variance asymptotics~\cite{ShiffmanZelditchVariance}, and small hole
probabilities~\cite{ShiffmanZelditchZrebiecHoles,WuXieHoles}.
For independent Gaussian sections of high powers of a positive line bundle
on a compact K\"ahler manifold, Guo proved that suitable centered and
variance-normalized common-zero statistics converge to a standard normal
law~\cite[Main Theorem~B]{GuoCommonZeros}.
These probabilistic questions suggested estimating the probability
that the residual Taylor coefficients of a single equation are
simultaneously small. Finite sampling gave a bound of order
\(n\log n/\log\log n\), rational approximation gave a linear bound,
and comparison with the Veronese image brought the leading
coefficient down to two.

To reach full measure at the sharp degrees, we changed the object
being measured: we equipped a hypothetical exceptional family with
a Frostman measure. Its small-ball estimate gives, by Fubini, a
lower bound for the volume of parameter neighborhoods, which enters
the coarea argument (Lemmas~\ref{lem:frostman} and~\ref{lem:coarea}).

\subsection{Companion papers}\label{subsec:companion-papers}

The companion paper~\cite{GHXSeriesII} reaches the sharp
full-measure bound $2n-2$ for hypersurfaces in $\PP^n$ when
$n\ge13$, and $2n+1$ for complements when $n=1,2$ or
$n\ge7$, at each fixed degree. Its refinements use the span
of the entire curve in the compact case and lifts satisfying
$F(\tilde f)=1$ for complements. The compact cases still open
in dimensions $3\le n\le12$ are listed there; the remaining
complement endpoints are $d=2n+1$ for $3\le n\le6$.

The disk and height comparison also extends to orbifold contact
conditions~\cite{GHXSeriesIII}, to cyclic covers by retaining the
covering coordinate in the disk lift~\cite{GHXSeriesIV}, and to
several boundary components by tracking the equations on each
open stratum. The proof of Theorem~\ref{thm:sharp-endpoint}
does not rely on these companion papers.

\subsection{Open questions}
For \(n+2\le d\le 2n-3\), is every entire curve in \(X_F\)
algebraically degenerate for almost every \(F\) of each degree
(cf.~\cite{GreenGriffiths,Lang})? For \(n\ge n_0\), can the
full-measure conclusions at \(d=2n-2\) for hypersurfaces and
\(d=2n+1\) for complements be strengthened to hold on a
nonempty Zariski-open set?

\subsection{Plan of the paper}
Section~\ref{sec:compact-strategy} outlines the proof.
Section~\ref{sec:algebraic-witness} treats entire curves with
one-dimensional Zariski closure.
Sections~\ref{sec:height} and~\ref{sec:algebraic-heights} pass from
currents to divisor heights and establish the algebraic lower bounds.
Sections~\ref{sec:disk-preparation}--\ref{sec:analytic-currents}
construct the disks, the residual graph and the joint currents giving
the analytic upper bounds. Section~\ref{sec:closing} combines these
estimates to prove the main results.

\section{Proof strategy for hypersurfaces}\label{sec:compact-strategy}

The proof compares two measures of the growth of a moving linear
subspace containing point evaluation. Differentiating the hypersurface
equation produces this subspace. Determinants give an upper bound
depending mainly on the ambient dimension; powers of linear forms give
a lower bound growing with the hypersurface degree. We first explain
the comparison in an ideal family of rational curves, then describe how
to recover it from entire curves that need not vary continuously with
the equation. The compact case contains the main construction; the
changes for complements are described at the end.

\subsection{Setting and an ideal degree comparison}\label{subsec:smooth-family-overview}

Let $V_d=H^0(\PP^n,\mathcal O(d))$, let
$N_d=\dim_{\CC}V_d=\binom{n+d}{n}$, and write $X_F=\{F=0\}$ for
$0\ne F\in V_d$. We consider the compact assertion of
Theorem~\ref{thm:sharp-endpoint}, with $n$ sufficiently large,
$v=n-1$, and $d\ge2v$. We prove that the nonhyperbolic locus in
$\PP(V_d)$ has real Hausdorff codimension at least $2(d-2n+3)$;
the matching upper bound comes from hypersurfaces containing a line
(Corollary~\ref{cor:line-upper-bounds}). The proof covers the equations admitting entire curves with one-dimensional
Zariski closure by countably many closed algebraic sets. We obtain a stronger
bound for the exceptional equations outside this covering.

For the model alone, let $F_{\mathrm{par}}$ vary near $F$ and suppose
there is a $C^1$
family of maps $f_{F_{\mathrm{par}}}:\PP^1\to X_{F_{\mathrm{par}}}$ of
fixed positive degree $h$. Choose locally in the parameter a family
of homogeneous polynomial lifts of degree $h$ with no common zero.
On an affine source chart write $f=f_F$ and $\tilde f=\tilde f_F$,
and use a prime for differentiation in the source variable $z$. The $(1,0)$ parameter
derivative in an equation direction $G\in V_d$, with
$\varepsilon\in\CC$, is
\[
 A_G=\left.\partial_\varepsilon
       \tilde f_{F+\varepsilon G}\right|_{\varepsilon=0}.
\]
It is polynomial in $z$ and complex linear in $G$. Differentiating
the equation, and then using homogeneity and source differentiation,
gives
\[
 G(\tilde f)=-\mathrm dF_{\tilde f}(A_G),\qquad
 \mathrm dF_{\tilde f}(\tilde f)
 =\mathrm dF_{\tilde f}(\tilde f')=0.
\]
Thus evaluation factors through the transverse quotient
$\CC^{n+1}/\langle\tilde f,\tilde f'\rangle$, of dimension $v$ where
$f'$ is nonzero. The dual image of
$G\mapsto[A_G]$ is a subspace $W(z)\subset V_d^*$ containing
the evaluation functional
$\ev_{\tilde f(z)}:G\mapsto G(\tilde f(z))$.

Assume also, only in this model, that these transverse variations
have rank $v$ at a generic source point. The Pl\"ucker coordinates
of $W$ are the coefficients of a nonzero alternating form
$\Omega\in\bigwedge^vV_d^*$, given for $G_1,\ldots,G_v\in V_d$ by
\[
 \Omega(G_1,\ldots,G_v)
 =\det[\tilde f,\tilde f',A_{G_1},\ldots,A_{G_v}].
\]
Every column has polynomial degree at most $h$. After cancelling
common factors, this tuple gives a map from $\PP^1$ to the
Grassmannian; its degree in the Pl\"ucker embedding satisfies
$\deg W\le(n+1)h$. The upper bound does not grow with $d$.

Evaluation forces an opposite bound. Choose general linear forms
$\ell_0,\ell_1$ whose pullbacks have no common zero. The pencil
$[\ell_0(\tilde f):\ell_1(\tilde f)]$ still has degree $h$.
View $W$ over $\CC(z)$ and apply its functionals coefficientwise to
$(\ell_0+\tau\ell_1)^d$, with $\tau$ an independent variable.
The resulting polynomial space
has dimension $l\le v$ and contains
$L(\tau)^d=(\ell_0(\tilde f)+\tau\ell_1(\tilde f))^d$.
The Wronskian of a basis starting with $L^d$ is nonzero by linear
independence. It differentiates at most $l-1$ times in $\tau$, so it
retains the factor $L^{d-l+1}$.
Here the degree of a coefficient tuple means the degree of its
projective map from $\PP^1$, after common factors are removed.
These coefficient degrees add under polynomial multiplication, so the
retained factor contributes $(d-l+1)h$, whereas Cauchy--Binet bounds
the Wronskian's coefficient
degree by $\deg W$
(Lemma~\ref{lem:univariate-wronskian-height}). Consequently,
\[
 (d-n+2)h\le\deg W\le(n+1)h.
\]
For $d\ge2n$ these bounds contradict one another.

The actual problem supplies neither this family nor its rank and
growth bounds. It also asks for $d=2n-2$, beyond the comparison just
obtained. We replace the family by polynomial disks with controlled
first variations, replace degree by characteristic and then divisor
height, and strengthen the algebraic estimate at the endpoint.
The central task on the analytic side is to keep the cost per
determinant column close to one, even though many equation directions
must first be discarded.

\subsection{Reference disks and a space in which coefficients can vary}
\label{subsec:reference-disks-overview}\label{subsec:residual-graph-overview}

Let $\alg_X$ be the locus of equations admitting an entire curve
with one-dimensional Zariski closure.
Proposition~\ref{prop:sharp-compact-algebraic} covers it by countably
many closed algebraic sets of real codimension at least
$2(d-2n+3)$. Outside this covering, the nonhyperbolic locus has real Hausdorff
codimension at least $\max\{4n,2(d-2n+3)\}$. We also use this bound
in the complement case.
If this failed, Frostman's lemma would give a large compact family
of exceptional equations. Adjoining a nonzero complex scaling
parameter lifts it to $\mathcal F\subset V_d\setminus\{0\}$ without
changing the codimension deficit. It carries a probability measure
$\zeta$ satisfying
\[
 \zeta(B(F,r))\le C_\zeta r^{2N_d-\delta}\quad(0<r<1),\qquad
 \delta<\max\{4n,2(d-2n+3)\}=O(d).
\]
Here $B(F,r)$ is the radius-$r$ ball centered at $F$ in a fixed
Hermitian norm on $V_d$.
Every $X_F$ in this family carries a nonconstant entire curve, but
$[F]\notin\alg_X$. In particular, $X_F$ contains no rational curve.
The deficit $\delta$ will enter the cost of selecting variations
(Lemma~\ref{lem:frostman} and Step~1 of
Proposition~\ref{prop:global-residual}).

For $\DD_r=\{|z|<r\}$ and a projective disk $f$, its characteristic is
\[
 \mathcal J_f(r)=\int_0^r\left(\int_{\DD_t}f^*\omega_{\mathrm{FS}}\right)
                       \frac{dt}{t},
\]
where the Fubini--Study form has integral one on a line. This will
replace the degree $h$ of the model. Lemma~\ref{lem:hilbert-reduction}
first selects a continuous family of normalized Brody curves of infinite
area on a compact parameter subset of positive measure.
Lemma~\ref{lem:window} then cuts and recenters these curves where their
motion remains detectable and enlargement of the disk has controlled
growth. Grouping comparable characteristics gives,
along a sequence $H\to\infty$, reference disks of characteristic
$H+o(H)$ for $F$ in compact sets $E_H\subset\mathcal F$ with
$-\log\zeta(E_H)=o(H)$. Throughout the analytic construction, $(n,d)$ and
$\mathcal F$ are fixed. After removing the harmonic part of the
logarithmic norm, the reference lifts $\tilde f_{\mathrm{ref},F}$
have $\|\tilde f_{\mathrm{ref},F}(0)\|=1$ and logarithmic growth $O(H)$
on a larger disk. Their Taylor polynomials of degree $O(dH)$
approximate them exponentially well on $\DD_1$
(Lemma~\ref{lem:gauge}).

This continuous selection on a compact parameter set does not provide
derivatives in equation directions. Each truncation is fixed by its
reference curve. To obtain variations, allow the coefficients of the
equation $\widetilde F$ and the polynomial tuple $\tilde f$ to vary
independently. The desired
disk is $[\tilde f]:\DD_1\to\PP^n$, so we must make
$\widetilde F(\tilde f)$ small and prevent common zeros of $\tilde f$.
For the latter purpose a holomorphic dual tuple
$\mathbf c_{\mathrm{ref},F}$ of each reference lift
satisfies $\sum_j\tilde f_{\mathrm{ref},F,j}c_{\mathrm{ref},F,j}=1$
(Lemma~\ref{lem:certificate}). Its Taylor truncation is a reference
value for a freely varying polynomial tuple $\mathbf c=(c_0,\ldots,c_n)$. The two
residuals are
\[
 R_{\mathrm{eq}}(z)=\widetilde F(\tilde f(z)),\qquad
 R_{\mathrm{dual}}(z)=\sum_{j=0}^n\tilde f_j(z)c_j(z)-1.
\]
An error $|R_{\mathrm{dual}}|<1/2$ rules out common zeros; quantitative
control of $\mathbf c$ also bounds $\|\tilde f\|$ from below, as needed
when normalizing the equation error.

The residual Taylor coefficients through the truncation order are
polynomial functions of the free coefficients; let $\mathcal G$ be
their graph. The free coefficient space also includes an auxiliary
equation coordinate for the parameter neighborhood in
Subsection~\ref{subsec:controlled-variations-overview}.
Reference equations and truncations determine reference points on
$\mathcal G$. Truncation preserves the reference identities through
this order, so the recorded coefficients vanish at these points. Recording them does not
make them small elsewhere. We therefore give the ambient coefficient
and residual
coordinates one fixed Hermitian norm: it measures polynomial growth
and heavily penalizes residual coefficients. Its restriction to a
graph tangent penalizes residual variations as well. Outer-circle
bounds control the unrecorded Taylor tails. Throughout the controlled
graph ball the residuals are small, as are their first variations
along tangents of norm at most $e^H$, without imposing exact equations
(Subsection~\ref{subsec:coefficient-graph} and
Lemma~\ref{lem:graph-residual}). We next explain the part of the norm
that preserves the sharp growth coefficient.

\subsection{A common norm with the correct growth cost}
\label{subsec:circle-jensen-overview}

For a lift without common zeros, Jensen's formula expresses
characteristic as the circle mean of its logarithmic norm minus its
central logarithmic norm (see~\eqref{eq:jensen-circle}). Thus our
normalized reference lifts have logarithmic circle mean $H+o(H)$.
The determinant bound likewise uses a logarithmic mean, whereas the
graph selection requires one fixed Hermitian norm. These requirements
are not interchangeable: the reference peaks occur at different angles, and an unweighted
$L^2$ norm can have a larger leading exponent.

Take the Poisson extensions of $H^{-1}\log\|\tilde f_{\mathrm{ref},F}\|$
from a slightly larger circle and restrict them to the unit circle.
Subharmonicity gives smooth majorants. The area bound for the enlarged
disks in Lemma~\ref{lem:window} ensures that their circle means
approach those of the original functions
uniformly as the outer radius tends to one. For each fixed outer radius,
the growth bounds make these majorants precompact on the unit circle.
A finite uniform net groups nearby majorants. Keep a compact subset
carrying at least half the mass of a largest-measure group, still
denoted $E_H$. Letting the smoothing scale and net mesh tend to zero
sufficiently slowly makes the number of groups $e^{o(H)}$. The measure pigeonhole
principle therefore preserves $-\log\zeta(E_H)=o(H)$. Raising the
chosen representative slightly gives a common smooth function
$v_H:\partial\DD_1\to\mathbb R$ satisfying
\[
 \log\|\tilde f_{\mathrm{ref},F}\|\le Hv_H\quad(F\in E_H),
 \qquad \frac1{2\pi}\int_0^{2\pi}v_H(e^{i\theta})\,d\theta=1+o(1)
\]
(Lemmas~\ref{lem:circle} and~\ref{lem:common-weight}).

Write $\|g\|_{\partial\DD_r}$ for the circle $L^2$ norm with
normalized angular measure. Use $w_H=e^{-Hv_H}$ in these norms of
the polynomial lift and its source derivative. The reference bound
$\|\tilde f_{\mathrm{ref},F}'\|\le
e^{o(H)}\|\tilde f_{\mathrm{ref},F}\|$ lets the same weight control
both. The full ambient norm is scaled so that the reference graph points have
norm $o(1)$, while every point in its unit ball satisfies
\[
 \|w_H\tilde f\|_{\partial\DD_1},\quad
 \|w_H\tilde f'\|_{\partial\DD_1}\le e^{o(H)}.
\]
Because the ambient norm is fixed, it measures a coefficient variation by the
same weighted circle norm. For fixed $0<\beta\le1$, a tangent of
norm at most $e^{\beta H}$
therefore has lift component $A$ with
$\|w_HA\|_{\partial\DD_1}\le e^{\beta H+o(H)}$.
For any nonzero polynomial column $g$, removing the weight and
applying concavity of $\log$ gives
\[
 \frac1{2\pi}\int_0^{2\pi}\log\|g(e^{i\theta})\|\,d\theta
 \le H+o(H)+\log\|w_Hg\|_{\partial\DD_1}.
\]
Thus each lift or source-derivative column costs $H+o(H)$, and each
such variation column costs $(1+\beta)H+o(H)$.

The norm also controls the center. Normalization supplies inner radii
$\alpha_H\downarrow0$ with
$\log(1/\alpha_H)=o(H)$ (Lemma~\ref{lem:gauge}). Including the
corresponding circle norm in the graph metric bounds the lift there
by $e^{o(H)}$ in $L^2$.
Cauchy's estimates then give subexponential upper bounds for its
central value and derivative. Once selection also gives
$\|\tilde f(0)\|\ge e^{-o(H)}$, Jensen's formula implies
$\mathcal J_{[\tilde f]}(\alpha_H)=o(H)$. This permits the later
current average to omit a shrinking central disk without losing a
leading part of its characteristic. The exact quadratic forms and
scalings are given at~\eqref{eq:metric}. The next step selects a
point with these central lower bounds and many inexpensive tangent
lifts in this same norm.

\subsection{Selecting variations and bounding their determinants}
\label{subsec:controlled-variations-overview}\label{subsec:determinant-upper-overview}

To select these tangent lifts, apply coarea to the graph's projection onto
an equation-coordinate copy of $V_d$.
The set $E_H$ may have zero Lebesgue measure, so the volume comparison
needs a neighborhood of radius $e^{-O(H)}$. To have
reference points in fibers over a neighborhood of $E_H$, the graph
includes an auxiliary equation coordinate: a small change in the
projected equation can be compensated while leaving the actual
equation $\widetilde F$, the lift and the residuals fixed. The
correction has an exponentially small coefficient, so along the
controlled tangents selected below the actual equation still varies
by $b+o(1)$ when the projected equation direction is $b\in V_d$.
This is the purpose
of the two equation blocks in Subsection~\ref{subsec:coefficient-graph}.

Frostman's estimate and Fubini give the thin parameter neighborhood volume
at least $e^{-O(dH)}$. A nonnegative plurisubharmonic weight tests the
product of the two central norms below and
$\exp(\frac1{2\pi}\int_0^{2\pi}\log\|\tilde f(e^{i\theta})\|\,d\theta-H)$
against a threshold $e^{-o(H)}$. The existing upper bounds force each factor to have a
subexponential lower bound wherever the weight is positive, giving
disks with characteristic $H+o(H)$ and
\[
 \|\tilde f(0)\|,\quad
 \|\tilde f(0)\wedge\tilde f'(0)\|\ge e^{-o(H)}.
\]
The weight is at most $e^{o(H)}$ on the graph ball and at least
$e^{-o(H)}$ at the compensated reference points. These quantitative
bounds allow the fiber mean-value inequality to give lower bounds
for the weighted fiber integrals. The volume--degree estimate bounds
the whole-graph integral from above (Lemma~\ref{lem:subvariety-vol}).
Coarea equates the integral of
the fiber integrals to the graph integral weighted by the projection
Jacobian. Hence that Jacobian cannot be too small at every point
where the selecting weight is positive. We obtain a point above the
parameter neighborhood with the required characteristic and central
bounds, and a sufficiently large Jacobian
(Lemmas~\ref{lem:coarea} and~\ref{lem:graph-weight}).

In the scaled coefficient norms the projection is contractive, so
the reciprocals of its singular values are at least one and give the
least-norm tangent lifting costs. Writing these costs as $e^{a_iH}$,
the Jacobian lower bound yields
\[
 a_i\ge0,\qquad \sum_i a_i=O(d\log(d+2)).
\]
Indeed, the graph degree has logarithm $O(d\log(d+2)H)$ and the
parameter neighborhood costs $O(dH)$; division by $H$ removes the
disk scale. For fixed $0<\beta\le1$, discarding costs with
$a_i>\beta$ leaves a subspace $B_H\subset V_d$ with
\[
 \operatorname{codim}B_H=O(d\log(d+2)/\beta),\qquad
 \|w_HA_b\|_{\partial\DD_1}\le e^{\beta H+o(H)}\|b\|
 \quad(b\in B_H).
\]
Here $A_b$ is the polynomial-lift component of the least-norm
tangent, so it is complex linear in $b$. The residual differential
remains small, giving the approximate replacement for the model's
equation variation (Lemma~\ref{lem:graph-tangent-lifts}). The cost
of high graph degree has gone into discarded directions, rather than
the leading growth of every retained column.

At this selected point write $x_H=[\tilde f]$ and let $F_H$ be the
actual equation. The variations may still fail to span the transverse
quotient. Add matrix directions from
$\mathfrak g=\operatorname{End}(\CC^{n+1})$ and use columns
\[
 A_b+\xi_HM\tilde f,\qquad \xi_H=e^{-\sqrt H},\quad M\in\mathfrak g.
\]
Use these as the $v$ variation columns beside $\tilde f,\tilde f'$
in the model's determinant, giving the tuple $\Omega_H$.
Pure matrix directions supply a transverse frame. The central bounds
above therefore make $\Omega_H$ nonzero at the
center, with $\|\Omega_H(0)\|\ge e^{-o(H)}$. The added columns change
the normalized evaluation relation by only $O(\xi_H)$; their
logarithmic cost is $o(H)$. Evaluation is extended by zero on
$\mathfrak g$, so the resulting $v$-plane belongs to
$(B_H\oplus\mathfrak g)^*$.

For a holomorphic determinant tuple $\Omega$ with $\Omega(0)\ne0$,
Jensen's formula, after cancelling common zeros, gives
\begin{equation}\label{eq:jensen-row-upper}
 \mathcal J_{[\Omega]}(1)
 \le\frac1{2\pi}\int_0^{2\pi}\log\|\Omega(e^{i\theta})\|\,d\theta
       -\log\|\Omega(0)\|.
\end{equation}
For $\Omega_H$, Hadamard's inequality and the common weighted norms
charge $H+o(H)$ for each of its $v+2=n+1$ columns and a further
$\beta H$ for each variation column. With $\beta=1/40$ we obtain
\[
 \mathcal J_{x_H}(1)=H+o(H),\qquad
 \mathcal J_{[\Omega_H]}(1)\le(n+1+v/40)H+o(H).
\]
This recovers the model's upper bound with a small extra cost,
independently of $d$ (Proposition~\ref{prop:full-row-currents}).

\subsection{From approximate disks to one exact height comparison}
\label{subsec:joint-incidence-overview}\label{subsec:height-preliminaries}\label{subsec:disks-to-contradiction}

The disks satisfy the hypersurface and evaluation relations only
approximately. We pass to a joint limit to obtain exact algebraic
relations while keeping their growth comparison. After taking
subsequences, $F_H\to F\in\mathcal F$ and $B_H\to B$. Identify the
convergent coefficient spaces by unitary maps and set
$E_{\mathrm{row}}=\bigwedge^v(B\oplus\mathfrak g)^*$.
Cancelling common determinant zeros gives joint maps
\[
 f_H:\DD_1\longrightarrow\PP^n\times\PP(E_{\mathrm{row}}),\qquad
 z\longmapsto(x_H(z),[\Omega_H(z)]).
\]
Let $\pi_1,\pi_2$ be the projections and $\omega_1,\omega_2$ their
Fubini--Study forms. The same $dt/t$ average that defines
characteristic gives currents
\[
 T_H=\frac1{\mathcal J_{x_H}(1)}
       \int_{\alpha_H}^1(f_H)_*[\DD_t]\,\frac{dt}{t}.
\]
The inner cutoff loses only $o(H)$ of spatial characteristic.
The maps have degree $O_{n,d}(H)$, and
$\log(1/\alpha_H)=o(H)$ makes their averaged boundary length
$o(H)$ by the length--area estimate. Stokes's theorem then gives a positive closed subsequential
limit $T$ with
\[
 \langle T,\omega_1\rangle=1,\qquad
 \langle T,\omega_2\rangle\le n+1+v/40.
\]
Its first projection is an Ahlfors current, realized by disk averages
with boundary-to-area ratio tending to zero.

The normalized equation residual $|R_{\mathrm{eq}}|/\|\tilde f\|^d$
tends to zero, so the first projection is supported on $X_F$. For evaluation, first vary the
equation residual along a retained tangent, then evaluate at the
selected coefficient point. Dots denote this variation:
\[
 \dot R_{\mathrm{eq}}
 =\dot{\widetilde F}(\tilde f)
       +\mathrm d(F_H)_{\tilde f}(A_b),\qquad
 \dot{\widetilde F}=b+o(1).
\]
This recovers the model's identity up to small errors. Passing to
the transverse quotient can amplify them where the disk moves
slowly. Such points carry only $o(H)$ of spatial area weighted by
the $dt/t$ average defining $T_H$. Divide evaluation by
$\|\tilde f\|^d$ and extend it by zero on the matrix directions.
Away from these slow points, the wedge of this normalized evaluation
with $\Omega_H$ is small relative to $\|\Omega_H\|$. Consequently the exact
Pl\"ucker and evaluation relations hold on
$\supp(\omega_1\wedge T)$, the support of the spatial trace
(Lemmas~\ref{lem:normal-identity} and~\ref{lem:disk-current-limit}).

To compare heights over one function field, we seek an irreducible
carrier preserving the strict growth gap. Reserve a slightly larger
level $\kappa=n+1+v/20$. Then
$\langle T,\kappa\omega_1-\omega_2\rangle>0$.
In $X_F\times\PP(E_{\mathrm{row}})$, the Pl\"ucker and
evaluation relations cut out the algebraic incidence locus.
Outside it the spatial trace vanishes, so no positive gap is
lost by seeking a carrier inside that locus. Choose one of least
dimension carrying positive gap, remove its lower-dimensional
algebraic contributions, and retain an irreducible component with
positive gap. Lemma~\ref{lem:single-diffuse-carrier} makes this
procedure precise: it gives a positive closed subcurrent $T_C\le T$
on an irreducible algebraic variety $C$, whose trace gives no mass
to proper algebraic subsets and for which the gap remains positive.

At the generic point $\eta$ of $C$, with function field $K=\CC(C)$,
the two projections now give a point and a subspace over the same
field:
\[
 x=\pi_1(\eta)\in X_F(K),\qquad
 \widehat W\subset(B\oplus\mathfrak g)^*\otimes_{\CC}K,
 \qquad \dim_K\widehat W=v,\quad(\ev_B,0)\in\widehat W.
\]
Here $\ev_B$ evaluates forms in $B$ at a homogeneous representative
of $x$. The coordinates of $x$ and $\widehat W$ are rational functions
on $C$. On a smooth
projective resolution $Y\to C$, the lifted current $\widetilde T$
supplies nonnegative weights
$w_E=\langle\widetilde T,c_1(\mathcal O_Y(E))\rangle$ for prime
divisors $E$. The absence of algebraic trace mass is what permits
this lift and ensures nonnegativity (Lemma~\ref{lem:one-divisor-height}).
For $[z_0:\cdots:z_m]\in\PP^m(K)$ use the height
\begin{equation}\label{eq:projective-height}
 \Height_w([z_0:\cdots:z_m])=-\sum_Ew_E\min_i\ord_E(z_i),
 \qquad \ord_E(0)=+\infty.
\end{equation}
The product formula $\sum_Ew_E\ord_E(g)=0$ for $g\in K^\times$
makes it invariant under common rescaling.
Write $\Height=\Height_w$, using Pl\"ucker coordinates for subspaces
and coefficient tuples for polynomials. The same weights measure
both projections: their coordinate sections have no common zero,
so their weighted degrees equal their current pairings. Thus
\[
 \Height(\pi_1):=\Height(x)=\langle T_C,\omega_1\rangle>0,\qquad
 \Height(\widehat W)=\langle T_C,\omega_2\rangle
                         <\kappa\Height(x)
\]
(Subsection~\ref{subsec:divisorial-heights}).

It remains to remove the matrix directions without losing evaluation.
Let $S=\pi_1(C)$. The projected Ahlfors current assigns positive
area to $S$; Duval localization supplies an entire curve in $S$.
Since $[F]\notin\alg_X$, this forces $\dim S\ge2$
(Corollary~\ref{cor:avoiding-duval}(1)). The space of degree-$d$
forms restricted to $S$ therefore has dimension at least
$\binom{d+2}{2}$ (Lemma~\ref{lem:hilbert-growth}), larger than
$\operatorname{codim}B=O(d\log(d+2))$ in our range. Hence $B$ cannot
vanish identically on $S$, and $\ev_B\ne0$. Restricting
$\widehat W$ to $B$ cannot increase height, even if rank drops.
The restricted image satisfies
\[
 \ev_B\in W_B,\qquad 1\le\dim_KW_B\le v,\qquad
 \Height(W_B)<\kappa\Height(x)
\]
(Lemma~\ref{lem:constant-linear-height} and
Proposition~\ref{prop:same-row-comparison}). We can now compare
this with an algebraic lower bound using the very same weights.

\subsection{Recovering the missing directions and the endpoint}
\label{subsec:pencil-wronskian-overview}\label{subsec:compact-endpoint-overview}

If $B=V_d$, the pencil argument of the model works with these
divisor heights. For general $\ell_0,\ell_1$, the coefficient height
of $\ell_0(x)+\tau\ell_1(x)$ equals $\Height(x)$; the Wronskian
retains its power $d-l+1$, where $l\le v$ is the dimension of the
pencil image of $W_B$. Hence
$\Height(W_B)\ge(d-v+1)\Height(x)$
(Lemmas~\ref{lem:divisor-base-orders} and
\ref{lem:univariate-wronskian-height}). Two obstacles remain:
powers of a pencil need not lie in $B$, and at $d=2v$ this lower
coefficient is only $v+1$, below $\kappa$.

To accommodate the missing directions, use homogeneous coordinates
$y=(y_0,\ldots,y_n)$ on $\PP^n$ and write
$\ell_a(y)=\sum_{i=0}^n a_i y_i$, with independent coefficients
$a=(a_0,\ldots,a_n)$. Requiring a degree-$t$ multiplier times
$\ell_a^{d-t}$ to belong to $B$ imposes at most
$\operatorname{codim}B$ linear conditions over $\CC(a)$. Since $\dim S\ge2$,
the space of degree-$t$ forms restricted to $S$ has dimension at
least $\binom{t+2}{2}$. Choose
$t=O(\sqrt{d\log(d+2)})=o(d)$ with
$\binom{t+2}{2}>\operatorname{codim}B$. The admissible multipliers
cannot all vanish on $S$; clearing denominators supplies a polynomial
$P(a,y)$ with
\[
 \mathcal Q(a)=P(a,y)\ell_a(y)^D\in B[a],\qquad
 D=d-t,\quad P(a,x)\ne0.
\]
The missing directions therefore cost only $o(d)$ powers
(Step~1 of Proposition~\ref{prop:global-compact}).

Apply $W_B$ coefficientwise to $\mathcal Q(a)$. Its image is a
space of dimension $l\le v$ and height at most $\Height(W_B)$,
containing $P(a,x)L(a)^D$, where $L(a)=\ell_a(x)$.
Differentiation supplies independent rows but costs at most one
power of $L$ per order.
Arrange a $K$-basis starting with this polynomial as a row and
differentiate it componentwise in $a$, keeping $K$ fixed. Take ranks
over the rational function field $K(a)$. Unlike a pencil, several
variables can give several independent derivative rows at the same
order. By polarization, pure directional derivatives span the new
row space modulo lower orders. Select independent such rows order by
order, using independent formal directions, until they span $K(a)^l$.
The first
full-rank order $p$ is at most $v-1$. If $p\le v/2$, their nonzero
determinant retains
$L^{D-p}$, giving a height coefficient at least $3d/4-t$.

If full rank is reached later, the limited total rank forces a
one-dimensional increase at some order $j\le v-p<p$. Apply linear
functionals to the new row classes modulo lower-order rows. This gives
spaces of homogeneous polynomials in a formal direction $w$, whose
derivatives belong to the preceding order's space. Once that space
is a line, this containment and homogeneity force the subsequent
polynomials to be powers of one common linear form
$\langle\alpha(a),w\rangle$, up to scalars.
Use the same direction $w$ from order $j$ onwards, keeping
the earlier directions independent. At each later order a general $w$
still supplies the single new row direction, so the determinant remains
nonzero. Each such order-$i$ row contributes the $i$th power of the common
form, giving
\[
 \begin{aligned}
 \Delta_w&=Q\langle\alpha(a),w\rangle^m,\qquad L^{D-p}\mid Q,\\
 m&=\sum_{i=j}^p i\ge vp-\frac{v(v-1)}2.
 \end{aligned}
\]
Here the polynomial coordinates of $\alpha$ have no common
nonconstant factor and $Q$ is independent of $w$. The repeated
direction factor can contribute additional height. This is the consequence of slow
rank growth used in the endpoint argument
(Lemma~\ref{lem:derivative-symbols} and Steps~2--3 of
Proposition~\ref{prop:global-compact}). Cauchy--Binet again bounds
the coefficient height of this determinant by $\Height(W_B)$.

There are two ways this supplies a stronger bound. If $\alpha$ is
proportional to $x$ on $L=0$, then
$d\,\Height(\alpha)\ge\Height(x)$. Indeed, $F(\alpha)$ is divisible
by $L$; when it is nonzero this gives the inequality by polynomial
height comparison, and when it vanishes identically the absence of
rational curves in $X_F$ forces $[\alpha]=x$
(Lemma~\ref{lem:global-hypersurface-test}). Height additivity
(Lemma~\ref{lem:height-properties}) gives
\[
 \frac{\Height(W_B)}{\Height(x)}
 \ge D-p+\frac md
 \ge d-t-v+1+\frac{v(v-1)}{2d}
 \ge\frac58d-t.
\]
The weakest case is $p=v-1$. At $d=2v$, the extra term
$v(v-1)/(2d)\sim d/8$ explains the improvement over the pencil
bound. If $\alpha$ is not proportional to $x$ on $L=0$, a direction
preserving $L$ but not annihilated by $\alpha$ on $L=0$ forces additional
powers of $L$ into $Q$, giving the stronger coefficient $3d/4-t$.
This choice of direction proves divisibility only; the height
estimate is still made with the directions formal.

In either case
$\Height(W_B)\ge(5d/8-t)\Height(x)>\kappa\Height(x)$ for
$d\ge2v$ and sufficiently large $n$, contradicting the strict
analytic bound. This excludes the Frostman family and proves the
residual codimension estimate. Combining it with the algebraic
exceptional locus gives the compact conclusion
(Proposition~\ref{prop:global-residual}).

For complements, first separate nonhyperbolic boundaries and the
algebraic exceptional sets. Dividing a reference lift by a holomorphic
$d$th root of its zero-free value under $F$ gives
$F(\tilde f_{\mathrm{ref}})=1$. The equation residual is now
$\widetilde F(\tilde f)-1$; its smallness already excludes common
zeros, so no dual tuple is needed. Using $(\tilde f,1)$ and its
source derivative leaves transverse dimension $v=n$. For $d>3n$,
a pencil with a multiplier suffices (Proposition~\ref{prop:binary-Wr}).
For $2n+1\le d\le3n$, consider the minimum, over nonconstant entire
curves, of the dimension of the space of quadratic forms restricted
to their projective Zariski closures. When this dimension is small,
vanishing quadrics, preserved
to first order by retained variations, reduce the determinant rank
(Propositions~\ref{prop:low-log-currents} and~\ref{prop:low-log-exclusion}).
When it is large, nested equation spaces permit Jacobian height
comparisons (Proposition~\ref{prop:nested-log-currents} and
Corollary~\ref{cor:core-log-endpoint}). Proposition~\ref{prop:global-residual}
assembles these cases.

\section{Rational and elliptic curves}\label{sec:algebraic-witness}

This section collects standard results and arguments from algebraic
geometry. For the reader's convenience, we give proofs in the form
needed here. In the degree ranges of the theorem, the locus of equations
admitting an entire curve with one-dimensional Zariski closure has
the same Hausdorff dimension as the corresponding line locus, also
on the smooth parameter space.
Section~\ref{sec:closing} treats entire curves with larger Zariski
closure.

We use~\eqref{eq:parameter-notation} for the spaces of equations.
Write $\Gr(k,r)=\Gr(k,\CC^r)$ and $\mathcal X_F=V(F)$ for the
hypersurface scheme. The complement of $\mathcal P_{m,d}^{\mathrm{sm}}$
is the discriminant $\Delta_{m,d}$, with $\Delta_{m,1}=\emptyset$.
For $M\in\{X,U\}$ set $M_F=X_F$ or $U_F$, respectively, and put
\begin{equation}\label{eq:algebraic-exceptional-loci}
 \alg_{M,m,d}=
 \bigl\{[F]\in\mathcal P_{m,d}: \exists f:\CC\to M_F\text{ holomorphic},
                \ \dim\overline{f(\CC)}^{\mathrm{Zar}}=1\bigr\}.
\end{equation}
The closure is taken in $\PP^m$. These loci lie in
$\bad_{M,m,d}$. At fixed $(m,d)$ write $\alg_M$ and $\bad_M$.

Except for $\codH$, codimensions are complex. For a constructible
image we count the dimension of its Zariski closure, which has
the same dimension but may contain parameters without the given
curve. For $n\ge3$ and $d\ge1$, let $\mathcal C_0$ be the locus
of equations whose zero set contains a line. For $d\ge2$, let
$\mathcal C_{d-1,1}$ be the locus admitting a line $L\not\subset X_F$
on which $F$ has two distinct roots of multiplicities $d-1,1$.

\begin{proposition}\label{prop:contactline}
Let $n\ge3$. For $d\ge1$, the locus $\mathcal C_0$ is closed and irreducible. For $d\ge2$, the locus $\mathcal C_{d-1,1}$ is constructible and irreducible. Their codimensions are
\begin{equation}\label{eq:line-codim}
 \codim_{\CC}\mathcal C_0=\max\{0,d-2n+3\},\qquad
 \codim_{\CC}\mathcal C_{d-1,1}=\max\{0,d-2n\}\quad(d\ge2).
\end{equation}
In each locus, the smooth hypersurfaces form a dense subset of the same dimension.
\end{proposition}

\begin{proof}
For the standard incidence count, see
Debarre and Manivel~\cite[\S2]{DebarreManivel} for contained lines
and Zaidenberg~\cite[proof of Theorem~1]{ZaidenbergDegree2n} for
two-root contact at $d=2n$. On a fixed line, the zero restriction
and the binary forms of type $(d-1,1)$ have codimensions $q=d+1$
and $q=d-2$ in $S_d=H^0(\PP^1,\mathcal O(d))$, respectively.
Restriction is surjective, so the incidences are irreducible of
dimension $p_{n,d}+2n-2-q$. Their images are closed in the first case
by properness and constructible in the second by Chevalley's theorem.

To find the fiber dimension, keep $F$ fixed and move the line.
A first-order displacement is given by $n-1$ linear forms $b_i\in S_1$
in the normal coordinates. If $g_i\in S_{d-1}$ are the normal
derivatives of $F$ along the line, the restriction changes by
$\sum_i b_i g_i$. Thus the fiber tangent space is the kernel of
this map modulo the tangent space to the binary restriction locus.
That tangent space is zero for a contained line and $u_0^{d-2}S_2$
at $u_0^{d-1}u_1$, where $[u_0:u_1]$ are coordinates on the line.
The $g_i$ may be chosen independently of the restriction. On the
chart $u_1=1$, take $g_{i+1}=u_0^{\min(2i,d-1)}$ for $0\le i\le n-2$;
multiplication by $1,u_0$ gives consecutive powers, so the generic rank in either
quotient is $\min(q,2n-2)$. Subtracting the general fiber dimension
$2n-2-\min(q,2n-2)$ gives~\eqref{eq:line-codim}.
General normal derivatives ensure smoothness where the binary
derivative vanishes on the line, and Bertini deals with its complement.
\end{proof}

\begin{corollary}\label{cor:line-upper-bounds}
For $n\ge3$,
\[
 \codH(\bad_{X,n,d}\cap\mathcal P_{n,d}^{\mathrm{sm}})
 \le2(d-2n+3)\quad(d\ge2n-2),
\]
and
\[
 \codH(\bad_{U,n,d}\cap\mathcal P_{n,d}^{\mathrm{sm}})
 \le2(d-2n)\quad(d\ge2n+1).
\]
Every degree-$d$ hypersurface contains a line when $1\le d\le2n-3$. When $1\le d\le2n$, a nonempty Zariski open subset of $\mathcal P_{n,d}$ has nonhyperbolic complement.
\end{corollary}

\begin{proof}
A contained line and a twice-punctured line carry entire curves,
so doubling the complex codimensions of the smooth line loci gives
the stated upper bounds. In the lower degree range the contained-line
image is closed and dominant, hence all of $\mathcal P_{n,d}$
(see also~\cite[Theorem~2.1]{DebarreManivel}). For $2\le d\le2n$,
the two-root image is dense and constructible, hence contains a
nonempty Zariski open; the endpoint is Zaidenberg's
theorem~\cite[Theorem~1]{ZaidenbergDegree2n}. For $d=1$ the
complement is affine space.
\end{proof}

For the compact case, it remains to treat entire curves whose Zariski
closure is a curve other than a line. A genus estimate excludes such
curves on a very general hypersurface in a larger projective space.
The original curve lies in every extension of its equation. The next
lemma turns this condition on the whole restriction fiber into a
codimension gain.
Varying the linear subspace is related to the Grassmannian
technique of Riedl--Yang~\cite{RiedlYang}.
Fix $d\ge1$, integers $1\le m\le N$, and the standard inclusion $\PP^m\subset\PP^N$.
Restriction gives
\[
 \res:V_{N,d}\longrightarrow V_{m,d},\qquad F\longmapsto F|_{\PP^m}.
\]
For a closed algebraic cone $A\subset V_{N,d}$, set
\[
 A^\downarrow=\{F_m\in V_{m,d}:\res^{-1}(F_m)\subset A\}.
\]
Thus every degree-$d$ extension of an equation in $A^\downarrow$ lies in $A$.

\begin{lemma}\label{lem:restriction-gain}
If $A\subset V_{N,d}$ is a proper closed algebraic cone invariant under $\mathrm{GL}_{N+1}(\CC)$, then $A^\downarrow$ is a possibly empty closed $\mathrm{GL}_{m+1}(\CC)$-invariant cone. Every irreducible component $Z$ of $A^\downarrow$ satisfies
\begin{equation}\label{eq:restriction-gain}
 \codim_{\CC}Z\ge\codim_{\CC}A+2(N-m).
\end{equation}
The codimensions are taken in $V_{m,d}$ and $V_{N,d}$, respectively.
\end{lemma}

\begin{proof}
Expansion in the free extension coefficients gives closedness and
the cone property; invariance follows from coordinate changes.
For the reader's convenience, consider one hyperplane step;
iteration along a flag gives the result. At a general smooth
$F_m\in Z$, put $Q=V_{m,d}/T_{F_m}Z$ and $c=\dim Q$. For general $L$,
the image of $L^{d-1}V_{m,1}$ in $Q$ has dimension at least
$\min(c,2)$: it contains the radial line of $[L^d]$ and, if $c\ge2$,
a direction from the nonzero differential of the nonconstant
projected Veronese map. Nonconstancy follows because the powers
$L^d$ span $Q$.

Extend $F_m$ by $F=F_m+yL^{d-1}$. The incidence
$\widetilde F(x,b(x))\in Z$ is smooth near $(F,0)$ by surjectivity
in the equation variable. It projects into $A$ by invariance
under the shear $y\mapsto y+b(x)$. Its projected tangent vectors
are precisely the variations $P$ for which
$P|_{y=0}+L^{d-1}\ell\in T_{F_m}Z$ for some $\ell\in V_{m,1}$.
The tangent image therefore has codimension at most $c-\min(c,2)$.
Its dimension is at most $\dim A$, so
$0<\codim_{\CC}A\le c-\min(c,2)$, giving the gain of two.
\end{proof}

\begin{proposition}\label{prop:sharp-compact-algebraic}
For $n\ge8$ and $d\ge2n-2$, the locus $\alg_{X,n,d}$ is contained in a countable union of $\mathrm{GL}_{n+1}(\CC)$-invariant closed algebraic subsets of $\mathcal P_{n,d}$ of complex codimension at least $d-2n+3$. Its real Hausdorff codimension equals $2(d-2n+3)$ in $\mathcal P_{n,d}$, and the same equality holds for $\alg_{X,n,d}\cap\mathcal P_{n,d}^{\mathrm{sm}}$ in $\mathcal P_{n,d}^{\mathrm{sm}}$.
\end{proposition}

\begin{proof}
By uniformization the normalization of an algebraic entire-curve
image has genus zero or one. Put $N=\lfloor(d+3)/2\rfloor$.
A general hypersurface in $\PP^N$ has no lines when $d=2N-2$
and finitely many when $d=2N-3$, by
Proposition~\ref{prop:contactline} and its fiber count.
Since $N\ge8$ gives $2d\ge3N+2$, Coskun and
Riedl~\cite[Theorem~6.1]{CR} give $2g-2\ge\deg C$
outside the line-swept locus of a very general hypersurface there.
Thus its only curves of normalization genus zero or one are lines.

For fixed degree and genus $0$ or $1$, Behrend--Manin give a
finite-type stack of stable maps to $\PP^N$~\cite[Theorem~3.14]{BehrendManin}.
On the open locus of smooth domains, pull back the universal equation
to the flat universal curve. The image of its nonvanishing open set is
open, because a flat morphism of finite presentation is open
\cite[Tag~01UA]{Stacks}; its complement is the locus of maps contained
in the hypersurface. Containment in some line is tested by projection
from the proper Grassmannian.
The incidence of maps contained in the hypersurface but not in a line
therefore has constructible image in equation space. If this image
were dense, it would contain a nonempty Zariski open set, contrary
to the very-general exclusion above. Its invariant closure is proper.
Take these closures separately for each degree and genus.

If $X_F\subset\PP^n$ contains a nonlinear curve whose normalization
has genus zero or one, that normalization map lies in every
extension hypersurface of $F$ in $\PP^N$.
Lemma~\ref{lem:restriction-gain} therefore gives codimension at least
$1+2(N-n)$, equal to $d-2n+3$ in even degree and $d-2n+4$
in odd degree. The line locus gives equality for the Hausdorff
codimension, including on the smooth locus.
\end{proof}

\begin{proposition}\label{prop:algebraic-bounds}
For $n\ge3$ and $d\ge2n+1$, the locus $\alg_{U,n,d}$ is contained in a countable union of $\mathrm{GL}_{n+1}(\CC)$-invariant closed algebraic subsets of $\mathcal P_{n,d}$ of complex codimension at least $d-2n$. Its real Hausdorff codimension is $2(d-2n)$ both in the full parameter space and after restriction to the smooth parameter locus.
\end{proposition}

The very-general exclusion of such curves at $d\ge2n+1$ follows
from Chen's inequality~\cite{ChenLog};
see also Pacienza and Rousseau~\cite[Corollary~4]{PR}. Here we count
the exceptional equations.

\begin{proof}
We recall the logarithmic tangent calculation of Pacienza and
Rousseau~\cite{PR} in the form needed for the parameter count.
The normalization of an algebraic entire-curve image is rational
with at most two punctures: the pulled-back boundary has positive
degree and $2g-2+s\le0$~\cite[Corollary~3.6]{CDR}.
With the punctures among $0,\infty$, use the finite-type incidence
$F(\gamma(u,v))=c_0u^iv^{de-i}$, with $c_0\ne0$, $0\le i\le de$,
where $\gamma$ is a base-point-free tuple of degree-$e$ binary forms.
On each component let $c$ be the codimension of the
equation-image closure. Picking a closed point of the generic
fiber and spreading it out gives a family over an étale cover
of a smooth open in that image.

On a general source fiber the two marked points give a trivial
logarithmic tangent line; along with the parameter directions
it contributes $p_{n,d}-c+1$ independent sections of the
pulled-back logarithmic tangent bundle of the universal pair
$(\PP^n\times\mathcal P_{n,d},\{F(x)=0\})$.
Tangency follows from the fixed monomial in the incidence equation.
Independence can be checked at an unramified source point: the
parameter directions are independent on the base, and the
source direction has nonzero vertical derivative. The twist by $\mathcal O(1)$ from $\PP^n$ is
globally generated~\cite[Proposition~11 in the authors' version]{PR}.
Completing the sections with $n-1+c$ twisted ones and
taking their determinant gives a nonzero section of
$\mathcal O_{\PP^1}((2n+c-d)e)$: the untwisted determinant
has degree $(n+1-d)e$. Hence $c\ge d-2n$.
The invariant closures for all $e,i$ give the countable covering,
and Proposition~\ref{prop:contactline} gives equality, also on
the smooth locus.
\end{proof}

\section{From currents to heights}\label{sec:height}

The joint disks of Section~\ref{sec:analytic-currents} have two
coordinates. The first, $x_H(z)\in\PP^n$, is the point of the disk
at the source parameter $z$. The second, $y_H(z)$, records determinant data for the lift's
responses to equation variations modulo the radial and source
tangent directions. In the compact case it gives the Pl\"ucker point
of a plane of linear functionals on the coefficient and auxiliary
matrix directions. The logarithmic constructions use the same type
of plane or a tensor of determinant coordinates adapted to their
coefficient spaces.

After identifying the determinant spaces along the sequence, write
$E_{\mathrm{row}}$ for their common coordinate space. The joint limit
is a positive closed current $T$ on
$\mathcal M=\PP^n\times\PP(E_{\mathrm{row}})$. We compare the
Fubini--Study area measured in these two factors and select a positive
closed subcurrent $T_C\le T$ on an irreducible subvariety $C$
that preserves the strict comparison. One resolution of $C$ gives the
divisor weights for both heights.

\subsection{Brody curves and hyperbolicity}\label{subsec:brody-tools}

We normalize
\[
 d^c=\frac{i}{2\pi}(\bar\partial-\partial),\qquad
 \ddc=\frac{i}{\pi}\partial\bar\partial,\qquad
 \ddc\log|z|=\delta_0.
\]
The Fubini--Study form $\omega_{\mathrm{FS}}$ on $\PP^m$ has $\int_{\PP^1}\omega_{\mathrm{FS}}=1$. With $dA$ the Lebesgue area measure on $\CC$, the derivative norm is normalized by
\[
 f^*\omega_{\mathrm{FS}}=\|f'(z)\|^2\,dA(z).
\]

For a nonconstant entire curve $f:\CC\to\PP^m$, translate so
that $f'(0)\ne0$ and apply Brody's reparametrization to the disks
$z\mapsto f(jz)$ in the compact Hermitian manifold $\PP^m$.
By Brody's reparametrization lemma~\cite{Brody}, a subsequence of the
reparametrized disks converges locally uniformly on $\CC$ to a
map $g$ with
\begin{equation}\label{eq:brody-bound}
           \|g'(0)\|=1,\qquad \sup_{\CC}\|g'\|\le1.
\end{equation}
We call $g$ a normalized Brody curve.

\begin{lemma}\label{lem:badX-closed}
For $d\ge1$, the compact space $X_F$ is Kobayashi hyperbolic if and only if it admits no nonconstant entire curve. Moreover,
\begin{equation}\label{eq:BX-closed}
 \bad_{X,m,d} \text{ is closed in the Euclidean topology of } \mathcal P_{m,d}.
\end{equation}
\end{lemma}

\begin{proof}
The equivalence follows from the compact Brody criterion
(see~\cite[Corollary~2.2]{ZaidenbergStability}).
If $[F_j]\to[F]$ and each $X_{F_j}$ is nonhyperbolic, choose representatives
with $F_j\to F\ne0$ and normalized Brody curves $g_j\colon\CC\to X_{F_j}$.
By Montel's theorem, a subsequence converges locally uniformly in $\PP^m$
to a normalized Brody curve $g$. Passing to the limit in $F_j(g_j)=0$
gives $g(\CC)\subset X_F$, so $X_F$ is nonhyperbolic.
\end{proof}

\begin{lemma}\label{lem:complement-brody}
If $X_F$ is Kobayashi hyperbolic, then $U_F$ is Kobayashi hyperbolic if and only if it admits no nonconstant entire curve.
\end{lemma}

\begin{proof}
When $U_F$ has no nonconstant entire curve, both $X_F$ and $U_F$
are Brody hyperbolic, so Zaidenberg's embedding criterion
\cite[Theorem~II.1]{ZaidenbergSurvey} makes $U_F$ hyperbolically
embedded in $\PP^m$ and hence Kobayashi hyperbolic; see
Kobayashi~\cite[Chapters~3 and~6]{KobayashiSpaces} for the
background on hyperbolicity and hyperbolic embeddings. The
converse is distance contraction.
\end{proof}

\subsection{Restricting currents and localizing entire curves}\label{subsec:carrier-localization}

\begin{definition}\label{def:currents-heights}
For a positive closed current $T$ of bidimension $(1,1)$ on a smooth
projective variety $\mathcal M$ and a line bundle $L$, write
\[
 \Height_T(L)=\langle T,c_1(L)\rangle.
\]
The same notation applies to a $\QQ$-Cartier divisor class $D$, with
$\Height_T(D)=D\cdot T$. For a regular map $f:\mathcal M\to\PP^m$,
$\Height_T(f)=\Height_T(f^*\mathcal O(1))$.
On a product of projective spaces, let $\pi_i$ be the projection
to factor $i$ and $\omega_i$ the pullback of its Fubini--Study
form, normalized to have integral one on a projective line. Then
$\Height_T(\pi_i)=\langle T,\omega_i\rangle$.
\end{definition}

For positive approximation currents, factor heights refer to the pairings with these fixed
forms, before closedness is known.

In our application, a point of $\mathcal M$ is $(\xi,[\Omega])$:
$\pi_1(\xi,[\Omega])=\xi$ keeps the point $\xi\in\PP^n$, and
$\pi_2(\xi,[\Omega])=[\Omega]$ keeps the projective determinant data.
In the compact case, $B$ is the limiting space of retained equation
directions. Each column in~\eqref{eq:augmented-column} has two
labels: $b$ varies the equation and gives the lift variation $A_b$,
while $M\in\mathfrak g=\operatorname{End}(\CC^{n+1})$ perturbs the
lift without varying the equation. The $A_b$ alone may fail to span
the transverse directions at the disk center. The matrix directions
supply these missing directions, since $M\tilde f(0)$ can be any
vector when the center lift $\tilde f(0)$ is nonzero. Their weight
$e^{-\sqrt H}$ tends to zero in the incidence calculation, yet costs
only $\sqrt H=o(H)$ per column in the logarithmic estimate
($H$ is the characteristic scale of Lemma~\ref{lem:window}).
Thus the point evaluation depends only on $b$, while the center
minor can be estimated using $M$ alone.

The lift and its source derivative occupy two of the $n+1$ columns
of the determinant. The remaining $n-1$ are the columns
\eqref{eq:augmented-column} from $n-1$ pairs $(b,M)$. Alternation
in the pairs defines a form in
$E_{\mathrm{row}}=\bigwedge^{n-1}(B\oplus\mathfrak g)^*$.
For the complement, the lift has an extra coordinate; the
corresponding determinant uses $n$ labels
(Subsection~\ref{subsec:unrestricted-rows}). The logarithmic
variants are described in Subsections~\ref{subsec:nested-rows}
and~\ref{subsec:low-log-rows}.
The restriction argument below uses only the support of the projected
area and the comparison of the two heights.

Assume
\begin{equation}\label{eq:carrier-assumptions}
 \Height_T(\pi_1)=1,\qquad
 \supp(\omega_1\wedge T)\subset I,\qquad
 \langle T,\kappa\omega_1-\omega_2\rangle>0,
\end{equation}
where $I\subset \mathcal M$ is a closed algebraic incidence locus and $\kappa>0$ is fixed
before selecting $C$ in the following lemma. The measure $\omega_1\wedge T$ counts the area in the
$\PP^n$ direction, still attached to points of the joint space.
Forgetting the determinant coordinates pushes this measure to
the spatial trace
$\omega_{\mathrm{FS}}\wedge (\pi_1)_*T=(\pi_1)_*(\omega_1\wedge T)$.
Subsections~\ref{subsec:unrestricted-rows}--\ref{subsec:low-log-rows}
give the incidence equations in each construction. In the compact
case we also require the first coordinate to lie in $X_F$; in the
low logarithmic case it lies in the zero set of the selected quadrics.
All these conditions are homogeneous and hold at the generic point
of every integral subvariety $C\subset I$.

The support assumption concerns only $\omega_1\wedge T$;
$\omega_2\wedge T$ may still charge the complement of $I$.

\begin{lemma}\label{lem:single-diffuse-carrier}
Under the assumptions in~\eqref{eq:carrier-assumptions}, there exist
an integral projective subvariety $C\subset I$ and a
positive closed current $T_C\le T$ supported on $C$. Its trace
against a K\"ahler form gives no mass to any proper closed algebraic
subset of $C$, and
\[
 \langle T_C,\kappa\omega_1-\omega_2\rangle>0.
\]
In particular, $(\pi_1)_*T$ charges $S=\pi_1(C)$, meaning that its trace measure assigns positive mass to $S$.
\end{lemma}

\begin{proof}
Write $\nu=(\kappa\omega_1-\omega_2)\wedge T$ for the signed gap
measure and $\tau=\omega\wedge T$ for the trace against a K\"ahler
form $\omega$. Then $\nu\ll\tau$. Off $I$ the spatial trace
$\omega_1\wedge T$ vanishes, so $\nu(I)\ge\nu(\mathcal M)>0$.

Choose a closed algebraic $D\subset I$ of least dimension $m$
with $\nu(D)>0$. Every lower-dimensional closed algebraic subset
of $D$ has nonpositive gap, but may still carry trace mass.
Choose an increasing sequence of such subsets $A_j$ whose
$\tau$-masses approach the supremum over all such subsets; finite
unions preserve the dimension bound. Put $A_\infty=\bigcup_j A_j$.
For any lower-dimensional closed algebraic $A\subset D$, applying
the supremum bound to $A_j\cup A$ gives $\tau(A\setminus A_\infty)=0$.
Since $\nu(A_j)\le0$, we have $\nu(D\setminus A_\infty)\ge\nu(D)>0$.

The $m$-dimensional irreducible components of $D$ cover
$D\setminus A_\infty$ up to $\tau$-null sets and have pairwise
$\tau$-null intersections there. Choose one, $C$, with
$\nu(C\setminus A_\infty)>0$. The current
$T_C=\mathbf1_{C\setminus A_\infty}T$ is the weak limit of the
restrictions to $C\setminus A_j$. They are positive and closed:
Skoda--El Mir gives closedness of the restriction off an algebraic
set by extension by zero, hence also of its complementary
restriction~\cite[Theorem~II.3]{ElMir}\cite{SibonyExtension}.
Its trace vanishes on every proper closed algebraic subset of $C$.

Finally, the positive gap and semipositivity of $\omega_2$ give
$\Height_{T_C}(\pi_1)>0$. Since $(\pi_1)_*T_C$ is supported on
$\pi_1(C)$ and is dominated by $(\pi_1)_*T$, the original projected
trace charges $\pi_1(C)$.
\end{proof}

Fix $(C,T_C)$ as in Lemma~\ref{lem:single-diffuse-carrier}.
We keep $\pi_1,\pi_2$ for the projections and their restrictions to $C$.
As in Subsection~\ref{subsec:height-preliminaries}, $x=\pi_1(\eta)$
is the point used for polynomial evaluation over $K=\CC(C)$,
where $\eta$ is the generic point of $C$.

\begin{definition}\label{def:ahlfors}
For each $j$, take finitely many maps
$u_{j,k}:\overline{\DD_1}\to\PP^n$, holomorphic on $\DD_1$ and
smooth up to the boundary. Let $A_j>0$ be their total area and
$L_j$ their total boundary length, measured in the
Fubini--Study metric and counted with multiplicity.
A positive closed current $R$ of bidimension $(1,1)$ on $\PP^n$
is an \emph{Ahlfors current} if for some such sequence
\[
 \frac{L_j}{A_j}\longrightarrow 0,
 \qquad
 \frac{1}{A_j}\sum_k (u_{j,k})_*[\DD_1]\rightharpoonup R
\quad\text{as }j\to\infty ,
\]
where the second convergence is weak.
For $F_j\to F\ne0$ in $V_{n,d}$, this sequence is an
\emph{avoiding disk realization} if
$u_{j,k}(\overline{\DD_1})\subset\PP^n\setminus X_{F_j}$ for every $j,k$.
\end{definition}

\begin{corollary}\label{cor:avoiding-duval}
Let $F\in V_{n,d}\setminus\{0\}$.
\begin{enumerate}
\item If an Ahlfors current $R$ is supported on $X_F$ and
charges a closed algebraic $S\subset X_F$, then $S$ carries a nonconstant
entire curve.
\item Suppose $X_F$ is Kobayashi hyperbolic and $U_F$ contains no nonconstant entire curve whose Zariski closure
in $\PP^n$ is a curve. If an Ahlfors current $R$ admits an avoiding disk
realization along $F_j\to F$ and charges a closed algebraic
$S\subset\PP^n$, then $S\setminus X_F$ carries a nonconstant entire curve.
\end{enumerate}
\end{corollary}

\begin{proof}
Part~(1) is Duval's analytic-set corollary~\cite[p.~307]{Duval}.
For part~(2), pass to a subsequence on which a fixed fraction of
the total area lies in shrinking neighborhoods of $S$. Disks
whose boundary-to-area ratio exceeds $\sqrt{L_j/A_j}$ account for
$o(A_j)$ area. Among the others choose one disk at each index with
a fixed positive fraction of its own area in that neighborhood.
Their normalized currents have a subsequential limit charging $S$.

Apply Duval's localization to the chosen disks
\cite[\S\S1--3]{Duval}. On its rescaling domain, each limit either lies in $X_F$ or avoids it.
For a rational bubble, this assertion concerns the rescaled plane,
not the point at infinity of its compactification. Indeed, on a small
circle around an isolated intersection, chosen away from the
discrete exceptional set for convergence, the local defining
function of the limit has positive winding. The approximating
functions have nonpositive winding: in an affine chart they
are quotients of the nowhere-zero homogeneous evaluation by
the $d$-th power of the chart coordinate. This contradicts
uniform convergence on the circle.

Hyperbolicity of $X_F$ rules out nonconstant limits in $X_F$
(compose with the exponential map for limits on $\CC^*$).
A nonconstant rational bubble avoiding $X_F$ on its rescaled plane
would give an entire curve in $U_F$ with one-dimensional Zariski
closure, contrary to the hypothesis. Duval's
localization thus gives a nonconstant limit in $U_F$ meeting $S$
in positive area, hence contained in $S$. If its source is
$\CC^*$, compose with the exponential map.
\end{proof}

Recall from~\eqref{eq:algebraic-exceptional-loci} that
$\alg_X$ and $\alg_U$ are the loci admitting an entire curve
with one-dimensional Zariski closure in $\PP^n$, lying in $X_F$
and $U_F$, respectively. Suppose that $(\pi_1)_*T$ is an Ahlfors
current, with $[F]\notin\alg_X$ in the compact case and
$[F]\notin\alg_U$ in the logarithmic case.
By Lemma~\ref{lem:single-diffuse-carrier}, this current charges
$S=\pi_1(C)$. We use its original disks, not a disk realization of
$(\pi_1)_*T_C$. In the compact case,
assume that $(\pi_1)_*T$ is supported on $X_F$. The measure $\omega_1\wedge T_C$ is supported on $\pi_1^{-1}(X_F)$ and has positive mass.
This measure vanishes on proper closed algebraic subsets of $C$.
It follows that $C\subset \pi_1^{-1}(X_F)$, so $S\subset X_F$, and
Corollary~\ref{cor:avoiding-duval}(1) supplies a nonconstant entire curve in $S$.
In the logarithmic case, assume that $X_F$ is hyperbolic and that
$(\pi_1)_*T$ admits an avoiding disk realization along $F_j\to F$.
Part~(2) of the same corollary gives a nonconstant entire curve in $S\setminus X_F$.
The curve is nonconstant, so $S$ has positive dimension.
If $\dim S=1$, the curve contradicts the corresponding
exclusion. Thus $\dim S\ge2$.

For $k\ge0$ write $V_k=H^0(\PP^n,\mathcal O(k))$. For an integral
projective $S\subset\PP^n$, let $I(S)_j\subset V_j$ be the space of
degree-$j$ forms vanishing on $S$. Its homogeneous coordinate ring has
Hilbert function
\begin{equation}\label{eq:hilbert-function}
 h_S(j)=\dim_{\CC}\bigl(V_j/I(S)_j\bigr).
\end{equation}
Whenever $U_F$ carries a nonconstant entire curve, let
\[
 h(F)=\min_{q:\CC\to U_F}h_{S_q}(2),
\]
where $q$ ranges over nonconstant entire curves in $U_F$ and $S_q$ is the Zariski closure of its
image. The minimum exists because these Hilbert values are positive
integers. Logarithmic localization gives $h_S(2)\ge h(F)$, since the
Zariski closure of the localized curve lies in $S$.

\subsection{Divisor weights from the current}

On a single resolution of $C$, the lifted current gives divisor weights
that recover the heights of both projections.

\begin{lemma}\label{lem:one-divisor-height}
Fix a smooth projective resolution $\mu:Y\to C$. The lift of
$T_C$ over the isomorphism locus extends by zero to a positive
closed current $\widetilde T$ on $Y$, with $\mu_*\widetilde T=T_C$.
For each prime divisor $E\subset Y$, set
\[
              w_E:=\langle\widetilde T,c_1(\mathcal O_Y(E))\rangle.
\]
Then $w_E\ge0$. For $i=1,2$, let $L_i=\pi_i^*\mathcal O(1)$ on $\mathcal M$.
If $D=\sum_E m_EE$ represents $\mu^*(L_i|_C)$, then
\[
                   \sum_E m_Ew_E=\Height_{T_C}(\pi_i).
\]
The weights are not all zero, since $\Height_{T_C}(\pi_1)>0$.
\end{lemma}

\begin{proof}
Choose a dense Zariski open $U\subset C_{\rm reg}$ over which
$\mu$ is an isomorphism, with $Y_U=\mu^{-1}(U)$. On $U$ the
current lifts to $Y_U$: transverse coordinates annihilate it
by support and their differentials by closedness.

Choose projective embeddings $j$ of $Y$ and $\iota$ of $\mathcal M$.
Shrink $U$ so that we can express $j\circ\mu^{-1}$ by ambient forms
of degree $k$. Appending $\sqrt\epsilon$ times all degree-$k$
monomials gives basepoint-free sections of $\iota^*\mathcal O(k)$.
The maps they define pull $\mathcal O(1)$ back to this line bundle.
Their Fubini--Study forms therefore represent $c_1(\iota^*\mathcal O(k))$
and converge on $U$ to $(j\circ\mu^{-1})^*\omega_{\rm FS}$.
Closedness fixes the total pairing with $T_C$ at
$\Height_{T_C}(\iota^*\mathcal O(k))$; by Fatou this bounds
the lift's trace mass in the K\"ahler form $j^*\omega_{\rm FS}$.
Skoda--El Mir gives a positive closed extension by zero
$\widetilde T$~\cite[Theorem~II.3]{ElMir}\cite{SibonyExtension}. Its pushforward is
$T_C$: the currents agree over $U$, and neither gives mass to
$C\setminus U$. Indeed the pullback of an ambient K\"ahler form
is bounded above by a multiple of $j^*\omega_{\rm FS}$, so the
extension contributes no mass there. On compact subsets of
$Y_U$ the two forms are comparable. Hence the lifted trace gives
no mass to $E\cap Y_U$ for a prime divisor $E$: its image is contained
in the closed proper algebraic subset $\mu(E)\subsetneq C$, to which
$T_C$ gives no trace mass. The extension gives no mass to
the rest of $E$. The same local comparison shows that shrinking $U$
has not changed the lift on the smooth isomorphism locus.

Let $\sigma$ be the canonical section of $\mathcal O(E)$ and
$\Theta$ the normalized Chern form of its smooth Hermitian metric.
A smooth representative of $c_1(\mathcal O(E))$ is
\[
 \Theta+\tfrac12\ddc\log(\|\sigma\|^2+\epsilon^2)
 \ \ge\ \frac{\epsilon^2\Theta}{\|\sigma\|^2+\epsilon^2}.
\]
Indeed, off $E$ one has $\ddc\log\|\sigma\|=-\Theta$, and the
chain rule gives the lower bound, which extends by continuity.
The right-hand side pairs to zero in the limit since $E$ has
zero trace mass. Hence $w_E\ge0$.

By linearity, $\sum_E m_Ew_E$ pairs $\widetilde T$ with
$c_1(\mathcal O_Y(D))$. The height identity follows by pushforward.
\end{proof}

\subsection{Divisorial heights of projective maps}\label{subsec:divisorial-heights}

Via $\mu$, identify $\CC(Y)$ with $K=\CC(C)$. For the weights of
Lemma~\ref{lem:one-divisor-height}, the principal divisor of $g\in K^\times$
gives
\[
 \sum_E w_E\ord_E(g)
 =\bigl\langle\widetilde T,c_1(\mathcal O_Y(\operatorname{div}(g)))\bigr\rangle=0,
\]
since its line bundle is trivial. The sum in~\eqref{eq:projective-height}
is finite: away from the divisors of the nonzero coordinates the minimum
order is zero. Rescaling all coordinates by $g$ adds $\ord_E(g)$ to
each minimum, so the product formula makes the height independent of
the representative. Normalizing one nonzero coordinate to one makes
each minimum nonpositive; thus the height is nonnegative.

For a morphism $f:Y\to\PP^m$, its coordinate sections $s_i$
generate $L_Y=f^*\mathcal O(1)$, so at every prime divisor $E$
at least one has vanishing order zero. In a rational frame $s_*$,
the tuple $(s_i/s_*)$ represents the generic value of $f$, with
$-\min_i\ord_E(s_i/s_*)=\ord_E(s_*)$. Thus the coordinate height
is the weighted degree of $\operatorname{div}(s_*)$.
For $f=\pi_i\circ\mu$, Lemma~\ref{lem:one-divisor-height}
identifies that degree with the original current pairing:
\[
 \Height(\pi_i)=\Height_{T_C}(\pi_i),\qquad i=1,2.
\]
Use these weights also for Pl\"ucker and tensor coordinates.
A fixed change of basis preserves height by applying
Lemma~\ref{lem:height-properties} to the change and its inverse;
a projection need not preserve it.
The weight $w_E$ is a cohomological pairing, not the trace mass on $E$;
it may be positive even when that mass is zero.

\begin{lemma}\label{lem:height-properties}
Let $z_1,\ldots,z_r$ be projective tuples over $K$. Let $\boldsymbol{G}$ be a tuple
of polynomials with complex coefficients, homogeneous of degree $e_i$
in the coordinate block of $z_i$. If $\boldsymbol{G}(z_1,\ldots,z_r)\ne0$, then
\[
 \Height(\boldsymbol{G}(z_1,\ldots,z_r))\le\sum_{i=1}^r e_i\Height(z_i).
\]
In particular, a fixed complex-linear projection or contraction
does not increase height if its image tuple is nonzero.

For nonzero polynomials $A,Q$ over $K$, the height of their product
is the sum of their heights:
\[
 \Height(AQ)=\Height(A)+\Height(Q).
\]
For nonzero tuples $(u_i)_i$ and $(v_j)_j$ over $K$, the analogous
identity for their tensor product is
\[
 \Height([u_iv_j]_{i,j})=\Height([u_i]_i)+\Height([v_j]_j).
\]
\end{lemma}

\begin{proof}
For $w_E>0$, put $|g|_E=\exp(-w_E\ord_E(g))$ for $g\ne0$
and $|0|_E=0$. Write $\|u\|_E=\max_j|u_j|_E$, using the
coefficient tuple for a polynomial.
Nonzero complex coefficients have absolute value one, so the
ultrametric inequality gives
$\|\boldsymbol{G}(z_1,\ldots,z_r)\|_E\le\prod_{i=1}^r\|z_i\|_E^{e_i}$.
For a tensor product of tuples, the maximum of the products is the
product of the two maxima. For polynomial multiplication the same
identity is Gauss's lemma~\cite[Lemma~1.6.3 and the following paragraph]{BombieriGubler}.
Taking logarithms and summing over $E$ gives the stated formulas.
\end{proof}

For subspaces, the same height comparison must also account for
a possible drop in rank under the linear map.

\begin{lemma}\label{lem:constant-linear-height}
Let $\Psi:U_1\to U_2$ be a linear map of finite-dimensional complex
vector spaces, and let $\Psi_K$ be its scalar extension to $K$.
For every $K$-subspace $W_0\subset U_1\otimes_{\CC}K$ with nonzero image,
\begin{equation}\label{eq:plucker-image-height}
 \Height(\Psi_K(W_0))\le\Height(W_0).
\end{equation}
\end{lemma}
\begin{proof}
Choose a basis $u_1,\ldots,u_k,v_1,\ldots,v_r$ of $W_0$ with
the $u_j$ spanning the kernel of $\Psi_K|_{W_0}$. Select $k$
fixed coordinate functionals on $U_1$ whose matrix on the $u_j$
has determinant $D_0\ne0$; for $k=0$, take $D_0=1$.
For each $r$-element subset of the fixed coordinate functionals
on $U_2$, append their pullbacks by $\Psi$. Evaluating these
functionals on the chosen basis gives a block triangular matrix
with determinant $D_0$ times the corresponding Pl\"ucker coordinate
of $\Psi_K(W_0)$. As the subset varies, Cauchy--Binet expresses
the entire resulting tuple as a fixed complex-linear image of
the Pl\"ucker tuple of $W_0$. Lemma~\ref{lem:height-properties}
and invariance under the common factor $D_0\in K^*$ give the bound.
\end{proof}

For $B\subset V_k$, write $B_K=B\otimes_{\CC}K$ and let
$\ev_B\in B_K^*$ be evaluation at $x$ restricted to $B_K$,
as in Subsection~\ref{subsec:disks-to-contradiction}. When nonzero,
its height is that of its projective class. In the determinant construction with $B\subset V_d$, restricting
the functionals to $B_K$ discards the auxiliary matrix arguments
and sends $(\ev_B,0)$ to $\ev_B$.

\begin{proposition}\label{prop:same-row-comparison}
Let $B\subset V_d$ be a complex coefficient subspace and use the
matrix space $\mathfrak g=\operatorname{End}(\CC^{n+1})$ from
Subsection~\ref{subsec:determinant-upper-overview}.
Let $\widehat W\subset(B\oplus\mathfrak g)^*\otimes_{\CC}K$
contain $(\ev_B,0)$, with $\ev_B\ne0$, and let $W_B$ be its image
under restriction to $B$. Then $\ev_B\in W_B$ and
\[
 1\le\dim_K W_B\le\dim_K\widehat W,
 \qquad \Height(W_B)\le\Height(\widehat W),
\]
where both heights use the same divisor weights.
\end{proposition}

\begin{proof}
Restriction sends $(\ev_B,0)$ to $\ev_B\ne0$, which gives the
incidence and dimension assertions. As the restriction map is
defined over $\CC$, the height inequality follows from
\eqref{eq:plucker-image-height}.
\end{proof}

Under~\eqref{eq:carrier-assumptions}, the preceding results give
one field $K=\CC(C)$ and one system of nonnegative divisor weights
for which
\[
 0<\Height(\pi_1),\qquad
 \Height(\pi_2)<\kappa\Height(\pi_1).
\]
The product formula and all fixed-linear-map comparisons use these
same weights (Lemma~\ref{lem:one-divisor-height}, Lemma~\ref{lem:height-properties}, and~\eqref{eq:plucker-image-height}).
In the applications below, Lemma~\ref{lem:disk-current-limit}
supplies an Ahlfors realization of $(\pi_1)_*T$. This current
charges $\pi_1(C)$ and is the one used for localization.

\section{Algebraic height bounds}\label{sec:algebraic-heights}

Let \(C\) be the irreducible subvariety carrying the current \(T_C\)
chosen in Lemma~\ref{lem:single-diffuse-carrier}. Write
\(K=\CC(C)\) for its function field and \(\eta\) for its generic
point. The first projection \(\pi_1:C\to\PP^n\) gives a point
\(x=\pi_1(\eta)\) over \(K\): its homogeneous coordinates are
rational functions on \(C\).

Let \(B\subset V_d\) be a subspace of degree-\(d\) forms and set
\(B_K=B\otimes_{\CC}K\), allowing coefficients in \(K\). After
choosing homogeneous coordinates for \(x\), write
\(\ev_B:B_K\to K\) for the evaluation \(P\mapsto P(x)\).
We bound the Pl\"ucker height of a subspace \(W\subset B_K^*\)
containing \(\ev_B\) by finding powers of an evaluated linear
form in a determinant computed from \(W\).

We start with one pencil: a multiplier gives a polynomial in the
pencil parameter with coefficients in $B$, and a Wronskian measures
how much of the evaluated power survives differentiation. This suffices for the logarithmic
comparisons with a small row rank or a large degree surplus
in Section~\ref{sec:closing}. For compact hypersurfaces at the
threshold, we instead vary all coefficients of a linear form
(Subsection~\ref{subsec:compact-comparison}). The remaining
logarithmic case uses the Jacobian system as the first term of
a nested flag (Subsections~\ref{subsec:jacobian-strata}
and~\ref{subsec:logarithmic-flag}).

\subsection{Hilbert growth and a univariate Wronskian}\label{subsec:hilbert-wronskian}

Recall from~\eqref{eq:hilbert-function} that $h_S(t)$ is the
dimension of the space of degree-$t$ forms restricted to $S$.
The next lemma bounds $h_S(t)$ in terms of its value at a lower
degree. We use this to choose multipliers of degree $t$ for which
$h_S(t)>\codim B$. It is a standard consequence of the normalized
matching property for products of chains~\cite[Theorem~3]{HsiehKleitman}.
We include a short proof for the reader's convenience.

\begin{lemma}\label{lem:hilbert-growth}
If $S\subset\PP^n$ is an integral complex projective subvariety
of dimension at least two and $0\le e\le t$ are integers, then
\[
 \frac{h_S(t)}{\binom{t+2}{2}}
 \ge\frac{h_S(e)}{\binom{e+2}{2}}.
\]
\end{lemma}

\begin{proof}
Choose linear forms $\ell_1,\ell_2,\ell_3$ such that
$D_1=S\cap(\ell_1=0)$ is integral, $D_2=D_1\cap(\ell_2=0)$
is an effective Cartier divisor on $D_1$, and $\ell_3$ does not
vanish at any associated point of $D_2$. Bertini gives the first
choice; the remaining choices avoid finitely many associated points.
The positive-dimensional integral varieties $S$ and $D_1$ have no
sections of negative powers of $\mathcal O(1)$.

Let $R_j$ be the image of $V_j$ in $H^0(S,\mathcal O_S(j))$.
Filter it by
\[
 F_j^a=R_j\cap
 \ell_1^a H^0(S,\mathcal O_S(j-a)),\qquad 0\le a\le j+1.
\]
Dividing by $\ell_1^a$ and restricting to $D_1$ identifies
$F_j^a/F_j^{a+1}$ with an image
$W_{j,a}\subset H^0(D_1,\mathcal O_{D_1}(j-a))$.
This follows from the Cartier-divisor exact sequence, not
divisibility in the homogeneous coordinate ring.
Filter $W_{j,a}$ in turn by its intersections with
$\ell_2^b H^0(D_1,\mathcal O_{D_1}(j-a-b))$.
After division and restriction to $D_2$, its successive quotient
is an image $U_{a,b,k}\subset H^0(D_2,\mathcal O_{D_2}(k))$,
where $k=j-a-b\ge0$. Both filtrations terminate, so
\[
 h_S(j)=\dim R_j=\sum_{a+b+k=j}\dim U_{a,b,k}.
\]
Multiplication by $\ell_1$ identifies $U_{a,b,k}$ with a subspace
of $U_{a+1,b,k}$; multiplication by $\ell_2$ does the same for
$U_{a,b+1,k}$. These maps preserve the divided leading section.
Multiplication by $\ell_3$ maps it into $U_{a,b,k+1}$ and is
injective because $\ell_3$ is a non-zero-divisor on $D_2$.
Thus $d_{\mathbf m}:=\dim U_{a,b,k}$, for $\mathbf m=(a,b,k)$,
satisfies $d_{\mathbf m}\le d_{\mathbf m+\mathbf e_r}$
for $r=1,2,3$.

Multiply these three inequalities by $m_r+1$ and sum over
$r$ and $|\mathbf m|=j$. Each degree-$j$ term receives weight
$j+3$; each degree-$(j+1)$ term receives weight $j+1$.
Consequently
\[
 (j+3)h_S(j)\le(j+1)h_S(j+1).
\]
Iteration gives the assertion. The argument requires no
Cohen--Macaulay hypothesis on the coordinate ring.
\end{proof}

The pencil $\ell_0+\tau\ell_1$ allows us to use an ordinary
Wronskian in one variable, as in
Subsection~\ref{subsec:pencil-wronskian-overview}. For general $\ell_0,\ell_1$,
the two pullback sections on $Y$ have no common divisor. Thus
passing to the pencil does not reduce the height of $\pi_1$.
The next lemma proves this equality and bounds $\Height(\ev_B)$,
as needed in Lemma~\ref{lem:stratum-jacobian} and
Proposition~\ref{prop:linlog}. It and Proposition~\ref{prop:binary-Wr}
use the following
dimension count for multipliers. If
$0\le t\le k$ and $h_S(t)>\codim B$, then for any $M\in V_{k-t}$
not vanishing identically on $S$, the kernel of $p\mapsto Mp+B$ from
$V_t$ to $V_k/B$ has smaller codimension than $I(S)_t$. It therefore
contains a $p$ with nonzero restriction to $S$. Since $S$ is integral,
$Mp\in B$ also has nonzero restriction. The same argument works after
extending scalars to a rational function field over $\CC$.

Recall that $\ev_B\in B_K^*$ is the functional $P\mapsto P(x)$ on
$B_K=B\otimes_{\CC}K$, evaluated at a homogeneous representative of
$x=\pi_1(\eta)$. Changing the representative rescales $\ev_B$,
so its projective height, when $\ev_B\ne0$, is unchanged.

\begin{lemma}\label{lem:divisor-base-orders}
Let $B\subset V_k$ be a complex linear system with $\ev_B\ne0$. For each prime divisor $E$ on $Y$, set
\[
 b_E(B)=\ord_E\bigl((\pi_1\circ\mu)^*B\bigr),
\]
the least vanishing order along $E$ among the nonzero pullback
sections. Then
\[
 \Height(\ev_B)
   =k\Height(\pi_1)-\sum_Ew_Eb_E(B).
\]
For general linear forms $\ell_0,\ell_1$ on $\PP^n$, the rational map
$[\ell_0:\ell_1]\circ\pi_1\colon C\dashrightarrow\PP^1$ has height
$\Height(\pi_1)$. If
$h_S(t)>\operatorname{codim}B$ and $0\le t\le k$, then
\[
 \Height(\ev_B)\ge(k-t)\Height(\pi_1).
\]
\end{lemma}

\begin{proof}
\emph{Step 1. The evaluation height.}
Pull back a basis of $B$ to obtain sections $\sigma_j$ of
$(\pi_1\circ\mu)^*\mathcal O(k)$, and choose a nonzero member $\sigma$
of this tuple. The ratios $\sigma_j/\sigma$ are homogeneous
coordinates for the projective class of $\ev_B$ over $K$. At a
prime divisor $E$ their least order is
$b_E(B)-\ord_E(\sigma)$. The height formula
\eqref{eq:projective-height} therefore gives
\[
 \Height(\ev_B)
   =\sum_E w_E\ord_E(\sigma)-\sum_Ew_Eb_E(B).
\]
The first sum is $k\Height(\pi_1)$ by
Lemma~\ref{lem:one-divisor-height}, since $\operatorname{div}(\sigma)$
represents $(\pi_1\circ\mu)^*\mathcal O(k)$.

\emph{Step 2. A general pencil.}
For general $\ell_0,\ell_1$, the two pullback sections have no common divisor.
Thus $b_E(\langle\ell_0,\ell_1\rangle)=0$ for every prime divisor $E$.
Applying the preceding formula with $B=\langle\ell_0,\ell_1\rangle$ and $k=1$
gives $\Height([\ell_0:\ell_1]\circ\pi_1)=\Height(\pi_1)$: the evaluation
functional on this two-dimensional space has projective coordinates
given by the pencil map.

\emph{Step 3. The bound under the Hilbert-function hypothesis.}
The effective divisor $\sum_E b_E(B)E$ is supported on finitely
many primes, since it is bounded by the divisor of any nonzero
pullback section. Choose a linear form $\ell$ whose hyperplane
contains neither $S$ nor the image of any of those primes.
The dimension count above, applied with multiplier $\ell^{k-t}$,
gives $P\in V_t$ with $\ell^{k-t}P\in B$ and $P|_S\ne0$.
Along each of those primes, the pullback of $\ell$ has order
zero, so the pullback of $P$ has order at least $b_E(B)$.
Consequently
\[
 \sum_E b_E(B)E\le\operatorname{div}((\pi_1\circ\mu)^*P).
\]
The divisor on the right has weighted degree $t\Height(\pi_1)$,
again by Lemma~\ref{lem:one-divisor-height}. Substitute this
bound into the height formula.
\end{proof}

The preceding lemma measures the height of the evaluation line.
We now need the height of a whole subspace of $B_K^*$ containing
evaluation, as obtained by restriction in
Proposition~\ref{prop:same-row-comparison}.

Recall that $B_K=B\otimes_{\CC}K$, with $K=\CC(C)$.
Let $1\le s\le\dim_{\CC}B$. A nonzero wedge
$w_1\wedge\cdots\wedge w_s$ of linear forms $w_i\in B_K^*$
determines the $K$-linear subspace
\[
 W=\operatorname{span}_K(w_1,\ldots,w_s)\subset B_K^*,
 \qquad \dim_K W=s.
\]
Thus $W$ is a $K$-point of $\Gr(s,B^*)$. The projective class of
the wedge is its Pl\"ucker point, whose height is $\Height(W)$. In a fixed basis of $B^*$, these
Pl\"ucker coordinates are rational functions on $C$. Where they
are regular and not all zero, they satisfy the Pl\"ucker relations
and give a morphism to $\Gr(s,B^*)$. This defines the rational map
$C\dashrightarrow\Gr(s,B^*)$ with generic value $W$.

The Wronskian gives a height bound for a polynomial space with a
distinguished power factor.

\begin{lemma}\label{lem:univariate-wronskian-height}
Let $\mathcal U\subset K[\tau]_{\le N}$ be an $l$-dimensional
space containing $PL^D$, where $P\in K[\tau]$ and
$L\in K[\tau]_{\le1}$ are nonzero, and $D\ge l-1$ is an integer.
Then
\begin{equation}\label{eq:pencil-wronskian-height}
 \Height(\mathcal U)\ge (D-l+1)\Height(L).
\end{equation}
\end{lemma}
\begin{proof}
Choose a basis $P_1=PL^D,P_2,\ldots,P_l$ of $\mathcal U$ and
express it in the ambient monomial basis $1,\tau,\ldots,\tau^N$:
\[
 P_i=\sum_{j=0}^N c_{ij}\tau^j,\qquad
 \mathsf C=(c_{ij})_{\substack{1\le i\le l\\0\le j\le N}}.
\]
The maximal minors of $\mathsf C$ are the Pl\"ucker coordinates
of $\mathcal U$. The derivative matrix of the basis is
$\mathsf J(\tau)\mathsf C^{\mathsf T}$, where
\[
 \mathsf J(\tau)=
 \bigl(\partial_\tau^{i-1}\tau^j\bigr)_
                         {1\le i\le l,\ 0\le j\le N}.
\]
For each $l$-element subset $I\subset\{0,\ldots,N\}$, let
$\mathsf C_I$ and $\mathsf J_I$ be the corresponding column
submatrices, and write $\Delta_I=\det\mathsf C_I$.
Cauchy--Binet gives
\begin{equation}\label{eq:wronski-plucker}
 \operatorname{Wr}_\tau(P_1,\ldots,P_l)
 =\det\bigl(\mathsf J(\tau)\mathsf C^{\mathsf T}\bigr)
 =\sum_{|I|=l}\det\mathsf J_I(\tau)\,\Delta_I.
\end{equation}
Each $\det\mathsf J_I(\tau)$ has fixed complex coefficients.
Thus the Wronskian coefficient tuple is a fixed complex-linear
image of the Pl\"ucker tuple. The Wronskian is nonzero because
the $P_i$ are independent over the characteristic-zero field $K$
\cite[Theorem~2]{BostanDumas}. A basis change rescales it by an
element of $K^*$, so its coefficient height depends only on
$\mathcal U$. Lemma~\ref{lem:height-properties} gives
\[
 \Height(\operatorname{Wr}_\tau(P_1,\ldots,P_l))
 \le\Height(\mathcal U).
\]
Differentiation keeps $K$ fixed, so the first column has the
common factor $L^{D-l+1}$. Write the Wronskian as
$L^{D-l+1}Q$ with $Q\ne0$. Polynomial height additivity in
Lemma~\ref{lem:height-properties} and $\Height(Q)\ge0$ give the bound.
\end{proof}

The Hilbert-function count lets us multiply a pencil power so that the
coefficients of the product lie in the given system $B\subset V_d$.
Evaluating those coefficients along $\pi_1$ gives a nonzero polynomial
with a power of the evaluated pencil as a factor. The Wronskian turns this
divisibility into a lower bound for the height of $W$, with the same
divisor weights on $Y$.

\begin{proposition}\label{prop:binary-Wr}
Let $B\subset V_d$ be a complex linear subspace, and let
$W\in\Gr(v,B^*)(K)$ with $v\ge1$ and $\ev_B\in W$.
Set $S=\pi_1(C)$. If an integer $0\le t\le d$ satisfies
\[
 h_S(t)>\codim B,\qquad D=d-t\ge v-1,
\]
then
\[
 \Height(W)\ge(d-t-v+1)\Height(\pi_1).
\]
\end{proposition}

\begin{proof}
Choose general linear forms $\ell_0,\ell_1$ so that $[\ell_0:\ell_1]\circ\pi_1$ has
height $\Height(\pi_1)$ by Lemma~\ref{lem:divisor-base-orders}.
Write $x=\pi_1(\eta)$ for evaluation over $K$, where $\eta$ is
the generic point of $C$. In the pencil parameter $\tau$, the map
over $\CC(\tau)$
\[
 V_t\otimes_{\CC}\CC(\tau)
 \longrightarrow(V_d/B)\otimes_{\CC}\CC(\tau),\qquad
 p\longmapsto p\,(\ell_0+\tau\ell_1)^D\bmod B
\]
uses the multiplier $M=(\ell_0+\tau\ell_1)^D$. The multiplier count from
Subsection~\ref{subsec:hilbert-wronskian} gives a kernel element $p$
not vanishing identically on $S$. Clearing denominators in $\tau$
gives $p\in V_t\otimes\CC[\tau]$. Put
\[
 \mathcal Q(\tau)=p(\ell_0+\tau\ell_1)^D\in B[\tau],\qquad
 \mathcal U=\{\lambda(\mathcal Q(\tau)):\lambda\in W\}\subset K[\tau],
\]
where $\lambda$ acts coefficientwise. This operation is the scalar
extension of a fixed complex-linear map on $B^*$. For
$L_x=\ell_0(x)+\tau\ell_1(x)$, taking $\lambda=\ev_B$ gives
$p(x,\tau)L_x^D\ne0$. Thus $1\le l:=\dim_K\mathcal U\le v$ and
$\Height(\mathcal U)\le\Height(W)$ by~\eqref{eq:plucker-image-height}.
Since $D\ge v-1\ge l-1$ and
$\Height(L_x)=\Height(\pi_1)$, \eqref{eq:pencil-wronskian-height} gives
\[
 \Height(W)\ge\Height(\mathcal U)\ge(D-l+1)\Height(\pi_1)
 \ge(d-t-v+1)\Height(\pi_1).
\]
\end{proof}

The loss of $l-1$ cannot be improved using only the polynomial
space on one pencil. For $2\le l\le D+1$, consider
\[
 \mathcal W=\langle1,\tau,\ldots,\tau^{l-2},(c_0+c_1\tau)^D\rangle
\]
over the function field, where $c_1\ne0$ and $[c_0:c_1]$ has positive height. The nonzero Pl\"ucker entries are constant multiples of $c_0^{D-j}c_1^j$ for $l-1\le j\le D$. After cancellation of $c_1^{l-1}$, they are the coordinates of the degree-$(D-l+1)$ Veronese point. Its height is $(D-l+1)\Height([c_0:c_1])$, so the degree and rank of
a one-pencil space alone do not improve the loss of $l-1$.

\subsection{Height bounds for hypersurfaces}\label{subsec:compact-comparison}

Write \(y=(y_0,\ldots,y_n)\) for the homogeneous variables.
Let \(a=(a_0,\ldots,a_n)\) be independent variables over \(K\)
and let \(\ell_a(y)=\sum_{i=0}^n a_i y_i\) be the linear form
with those coefficients. Unlike in a pencil, all coefficients
can vary independently. The evaluation point \(x=\pi_1(\eta)\)
is the \(K\)-point defined in Section~\ref{sec:algebraic-heights};
its coordinates stay fixed when we differentiate in \(a\).

At the compact endpoint $d=2v$, the one-variable estimate of
Proposition~\ref{prop:binary-Wr} gives only $n-t$, below the
required coefficient $n+1+v/20$. With several variables, derivatives
of the same order can supply independent rows. We can then reach
full rank using fewer derivatives and lose fewer factors of $\ell_a(x)$.

If full rank is reached late, the argument below finds a single
covector controlling the higher-order rows. The next lemma gives
a height bound for its coefficients when they represent $x$ on
the hyperplane $\ell_a(x)=0$.

\begin{lemma}\label{lem:global-hypersurface-test}
Assume that the degree-$d$ hypersurface $X_F$ contains no rational
curve and that $x=\pi_1(\eta)\in X_F(K)$. Choose homogeneous coordinates
$(x_0,\ldots,x_n)$ for $x$ and put $L(a)=\sum_{i=0}^n x_i a_i$.
Let $\alpha=(\alpha_0,\ldots,\alpha_n)$ be a nonzero tuple in
$K[a_0,\ldots,a_n]^{n+1}$ with no common nonconstant factor.
Assume that $\alpha$ does not vanish identically on the hyperplane
$L(a)=0$ and that there, wherever $\alpha(a)\ne0$, it is proportional
to $(x_0,\ldots,x_n)$. Then
\[
                         d\,\Height(\alpha)\ge\Height(\pi_1).
\]
\end{lemma}
\begin{proof}
Since $x\in X_F(K)$, the polynomial $F(\alpha(a))$ vanishes on
$L=0$. If it is nonzero, write $F(\alpha)=LQ$. By the product
formula in Lemma~\ref{lem:height-properties},
\[
 \Height(F(\alpha))=\Height(L)+\Height(Q)
                  \ge\Height(L)=\Height(\pi_1),
\]
since heights are nonnegative and the coefficients of $L$ are
the homogeneous coordinates of $x$. Conversely, $F$ has complex
coefficients and is homogeneous of degree $d$. The coefficients of
$F(\alpha)$ are thus homogeneous polynomials of degree $d$ in
the coefficients of $\alpha$, so the same lemma gives
$\Height(F(\alpha))\le d\,\Height(\alpha)$.

Suppose $F(\alpha)\equiv0$. If $a\mapsto[\alpha(a)]$ were
nonconstant, we could choose $u,v\in K^{n+1}$ with distinct images,
since $K$ is infinite. Specialize at a complex point $c\in C$
where $u$, $v$ and the coefficients of $\alpha$ are regular and a
nonzero minor of the two columns $\alpha(u),\alpha(v)$ remains
nonzero. The specialized map still takes distinct values at the
specializations of $u$ and $v$, and still satisfies
$F(\alpha_c)\equiv0$. Its restriction to the line joining these two
points therefore defines a nonconstant rational map
$\PP^1\dashrightarrow X_F$. Since $\PP^1$ is smooth and $X_F$
is projective, it extends to a morphism, contrary to the hypothesis.

Thus $[\alpha(a)]$ is constant, and its value on $L=0$ is $x$.
The coordinates of $\alpha$ are therefore the coordinates of
$x$ times a single polynomial. The absence of a common nonconstant
factor makes this polynomial a nonzero scalar. Hence
$\Height(\alpha)=\Height(\pi_1)$.
\end{proof}

The subspace $W\subset B_K^*$ gives a rational map
$C\dashrightarrow\Gr(s,B^*)$. The condition $\ev_B\in W$ means
that the corresponding $s$-plane contains the evaluation line at
$x=\pi_1(\eta)$. A fixed subspace can contain a varying line, so
this incidence alone does not give a height lower bound. Here the
evaluation line comes from the restriction of degree-$d$ forms to
$S$. Proposition~\ref{prop:global-compact} bounds $\Height(W)$ from below in terms of
$\Height(\pi_1)$, with the same divisor weights. Under the contrary
assumption in Section~\ref{sec:closing}, the controlled tangent
lifts give the opposite bound for this same subspace, obtained
by restricting the determinant plane to $B_K$. No smooth family
of entire curves is assumed.

\begin{lemma}\label{lem:derivative-symbols}
Let $K$ be a field of characteristic zero, let $l\ge1$, and let
$\boldsymbol\psi=(\psi_1,\ldots,\psi_l)$ have $K$-linearly
independent polynomial entries in $a=(a_0,\ldots,a_n)$.
Let $E_i\subset K(a)^l$ be the span of its derivative rows
of total order at most $i$. Then $E_0$ is a line, the spaces
strictly increase until $E_p=K(a)^l$, and $p\le l-1$.
For $i\ge1$, put $\mu_i=\dim(E_i/E_{i-1})$ and let $A_i$
be the image of $(E_i/E_{i-1})^*$ under
\[
 \lambda\longmapsto\lambda([D_w^i\boldsymbol\psi]),
 \qquad D_w=\sum_h w_h\partial_{a_h}.
\]
Thus $A_i$ is a space of homogeneous degree-$i$ polynomials
in the formal direction $w$ over $K(a)$.
If $\mu_j=1$ for some $1\le j<p$, there is a nonzero covector
$\alpha\in K(a)^{n+1}$ such that
$A_i=\operatorname{span}_{K(a)}\{\langle\alpha,w\rangle^i\}$
for every $j\le i\le p$.
\end{lemma}

\begin{proof}
If $E_i=E_{i+1}$, differentiation of its generators shows
that $E_i$ is closed under all partial derivatives.
Finite Taylor expansion then puts $\boldsymbol\psi(b)$
in $E_i$ for every $b\in K^{n+1}$.
These rows span $K^l$, since $K$ is infinite and the entries
of $\boldsymbol\psi$ are independent. Hence stabilization
occurs only at full rank.

Polarization gives $\dim A_i=\mu_i$. Differentiation by a
constant direction $e$ induces a $K(a)$-linear map
$E_i/E_{i-1}\to E_{i+1}/E_i$: differentiation of a scalar
coefficient contributes only a row in $E_i$. Therefore
\[
 \partial_{w,e}D_w^{i+1}=(i+1)D_eD_w^i,
 \qquad \partial_{w,e}A_{i+1}\subset A_i,
\]
and this holds also for $e\in K(a)^{n+1}$ by linearity.
Let $\theta_j$ span $A_j$. Since $j<p$, choose
$0\ne\Theta\in A_{j+1}$. Its derivatives have the form
$\partial_{w,e}\Theta=\theta_j\alpha(e)$ for a nonzero
covector $\alpha$. Derivatives along $\ker\alpha$ vanish.
In characteristic zero, homogeneity therefore gives
$\Theta=c\langle\alpha,w\rangle^{j+1}$ and
$\theta_j=c'\langle\alpha,w\rangle^j$.
Every other nonzero element of $A_{j+1}$ gives the same covector up
to scale, because its $j$th power spans $A_j$. Thus
$A_{j+1}$ is a line. Repeating this argument proves the assertion.
\end{proof}

\begin{proposition}\label{prop:global-compact}
Fix $C_R>0$. For all sufficiently large $n$ depending only on $C_R$,
and every $d\ge2n-2$, put $v=n-1$ and
$R_d=\lceil C_R d\log(d+2)\rceil$.

Assume $S=\pi_1(C)\subset X_F$ has dimension at least two
and $X_F$ contains no rational curve. Let $B\subset V_d$ have
$\codim B\le R_d$, and let $W\subset B_K^*$ satisfy
$\ev_B\in W$ and $1\le\dim_K W=s\le v$. If $\Height(\pi_1)>0$, then
\[
 \Height(W)>(n+1+v/20)\Height(\pi_1).
\]
\end{proposition}
\begin{proof}
We put a large power of an evaluated linear form in the first
column of a determinant. Derivatives give independent rows but
can remove one copy of the factor at each differentiation.
If full rank is reached at low order, enough copies survive.
If it is reached late, the new rows eventually depend on one
linear functional of the differentiation direction. This functional
either supplies height itself or lets us choose a direction
that does not differentiate the factor.

\emph{Step 1. A polynomial space with a distinguished element.}
First choose the multiplier degree $t$: we need
$h_S(t)>\codim B$, but want to leave as much of $d$ as possible
for the power $D=d-t$. By graded Noether normalization~\cite[Theorem~13.3]{EisenbudCA},
the homogeneous coordinate ring of $S$ contains three algebraically
independent linear forms. Their degree-$t$ monomials are therefore
linearly independent. Thus, with $t=\lceil\sqrt{2R_d}\rceil+1$,
\[
 h_S(t)\ge\binom{t+2}{2}>R_d\ge\codim B.
\]
The growth bound on $R_d$ gives
$t/d=O_{C_R}(\sqrt{\log(d+2)/d})=o(1)$ uniformly for $d\ge2v$.
In particular, $D=d-t\ge s-1$ for large $n$.

Choose homogeneous coordinates \((x_0,\ldots,x_n)\) for \(x\)
and set \(L(a)=\ell_a(x)=\sum_{i=0}^n a_i x_i\).
The multiplier argument treats \(a_0,\ldots,a_n\) as parameters
and \(y_0,\ldots,y_n\) as the polynomial variables. Its
coefficient field is \(\CC(a):=\CC(a_0,\ldots,a_n)\), the field
of rational functions in the \(a_i\) with complex coefficients.
Apply the multiplier count to \(\ell_a(y)^D\) over this field.
Choose a multiplier and clear its denominators in \(a\). Call the
resulting polynomial \(P(a,y)\). Then \(P(a,x)\ne0\), and
\[
                  \mathcal Q(a)=P(a,y)\ell_a(y)^D
\]
is a polynomial in \(a\) whose coefficients are elements of \(B\).
These coefficients are forms in \(y\), not in \(a\).
The choice of \(P\) need not be unique. Once it is made, applying
\(\lambda\in B^*\) to each coefficient of \(\mathcal Q(a)\) gives a
polynomial, denoted by \(\lambda(\mathcal Q(a))\). This defines a
fixed complex-linear map to the polynomials in \(a\) of degree
at most \(\deg_a\mathcal Q\).

Extend this coefficientwise operation to \(K\) and apply it to
every functional in \(W\). The resulting polynomials form the space
\[
             \mathcal U_P=\{\lambda(\mathcal Q(a)):\lambda\in W\}
                    \subset K[a].
\]
In particular \(\ev_B\in W\) gives the polynomial
\(L(a)^D P(a,x)\ne0\), since applying \(\ev_B\) to the coefficients
amounts to substituting \(y=x\). Thus
\(1\le l:=\dim_K\mathcal U_P\le s\le v\), and
\(\Height(\mathcal U_P)\le\Height(W)\) by
\eqref{eq:plucker-image-height}.

\emph{Step 2. Derivative rows and the determinant.}
Choose a $K$-basis $\boldsymbol{\psi}=(\psi_1,\ldots,\psi_l)$
of $\mathcal U_P$ with $\psi_1=L^DP(a,x)$. Differentiate the row component by component, holding \(K\) fixed.
Let \(E_0\) be the line spanned by \(\boldsymbol\psi\) over the
rational function field \(K(a)=K(a_0,\ldots,a_n)\). For each \(i\ge1\)
let \(E_i\) be the span over the same field of the original row and
all its partial derivative rows of total order at most \(i\).
We want the first order at which these rows span \(K(a)^l\).

Lemma~\ref{lem:derivative-symbols} shows that the first full-rank
order $p$ exists and satisfies $p\le l-1$.

For $1\le i\le p$, let $\mu_i=\dim(E_i/E_{i-1})$.
By polarization, the pure directional derivatives of order $i$
span this quotient. Use $\mu_i$ such rows with independent formal
directions at order $i$, together with the undifferentiated
first row $\boldsymbol{\psi}$. This gives a multivariable
Wronskian of the type introduced by Ostrowski~\cite{OstrowskiWronskian}.
The determinant $\Delta_{\mathrm{ind}}$ is nonzero by the choice
of rows, and its coefficients are fixed complex-linear
combinations of the Pl\"ucker coordinates of $\mathcal U_P$.
In the first column, at most $p$ differentiations of
$L^DP(a,x)$ leave the common factor $L^{D-p}$. Hence
$\Height(W)\ge(D-p)\Height(\pi_1)$. If $p\le v/2$, this already
suffices: $D-p\ge3d/4-t$, since $v\le d/2$.

\emph{Step 3. A common direction when full rank is reached late.}
Suppose $p>v/2$. Some rank increase must be one; otherwise
$l\ge1+2p>v$. Let $j$ be the first order with $\mu_j=1$.
Counting at least two new dimensions before $j$ and one thereafter
gives $l\ge p+j$, so $j\le v-p<p$. The point is to show that one linear form controls the
direction dependence in every new row from order $j$ onwards.

By Lemma~\ref{lem:derivative-symbols}, there is a common covector
$\alpha\in K(a)^{n+1}$ such that
$A_i=\operatorname{span}_{K(a)}\{\langle\alpha,w\rangle^i\}$
for $j\le i\le p$.
Clear denominators and divide the common factors so that
the coordinates of $\alpha(a)$ are primitive in $K[a]$.

Use the same direction $w$ in every row of order $j$ or higher,
and leave the earlier directions $\mathbf u$ independent.
Write $\Delta_w$ for the resulting determinant. Its coefficient tuple
is a fixed complex-linear image of that of $\Delta_{\mathrm{ind}}$.
Once we show $\Delta_w\ne0$, we have
\[
 \Height(\Delta_w)\le\Height(\Delta_{\mathrm{ind}})\le\Height(W).
\]
To prove nonvanishing and factor $\Delta_w$, express the already differentiated
rows in a basis of $K(a)^l$ adapted to the spaces $E_i$. The basis
is independent of the formal directions. For $i\ge1$, the diagonal
block at order $i$ records the images of its rows in $E_i/E_{i-1}$.
The earlier blocks have nonzero determinants independent of $w$.
Write $\langle\alpha(a),w\rangle=\sum_{h=0}^n\alpha_h(a)w_h$
for evaluation on the common direction $w$. For $i\ge j$ the block
has a single entry, a nonzero scalar multiple of
$\langle\alpha(a),w\rangle^i$. The basis change
contributes a factor in $K(a)^*$ and is used only to factor
the determinant. Thus $\Delta_w$ is nonzero and satisfies
\[
 \Delta_w=Q(a,\mathbf{u})\bigl\langle\alpha(a),w\bigr\rangle^m,\qquad
 m=\sum_{i=j}^p i\ge vp-\tfrac12v(v-1)
\]
using $j\le v-p$. Gauss's lemma makes $Q$ polynomial, since the coefficients of
$\langle\alpha(a),w\rangle$ have no common factor over $K[a,\mathbf{u}]$.
In particular $L$ does not divide $\langle\alpha(a),w\rangle$, so the previous
divisibility by $L^{D-p}$ holds in $Q$.

\emph{Step 4. Recovering the missing height.}
Restrict $\alpha$ to the hyperplane $L(a)=0$ and denote this
restriction by $\bar\alpha$. It is not identically zero, since
the coefficients of $\alpha$ have no common factor. Either
$\bar\alpha$ is proportional to $x$ wherever nonzero on the
hyperplane, or it is nonzero on some vector $w_0$ of a
$K$-basis of $\ker L$ (as a function of $a$ on the hyperplane).

If \(\bar\alpha\) is proportional to \(x\), the repeated
linear factor carries height: Lemma~\ref{lem:global-hypersurface-test}
bounds the height of \(\alpha\) from below. The polynomial
$\langle\alpha(a),w\rangle$ has exactly the same coefficient
height as $\alpha$. Since $L^{D-p}$ divides $Q$, Lemmas~\ref{lem:global-hypersurface-test}
and~\ref{lem:height-properties} give
\[
 \frac{\Height(W)}{\Height(\pi_1)}
 \ge D-p+m/d
 \ge d-t-v+1+\frac{v(v-1)}{2d}.
\]
The second inequality uses $m\ge vp-v(v-1)/2$ and $p\le v-1$:
after inserting the bound for $m$, the coefficient of $p$
is $v/d-1<0$. To bound this uniformly in $d$, write it as
\[
 \frac d2\bigl[1+(1-v/d)^2\bigr]+1-\frac{v}{2d}-t
 \ \ge\ \frac58 d-t,
\]
since $v/d\le1/2$.

Otherwise we recover powers of \(L\) by choosing the
direction \(w_0\) above. Since \(w_0\in\ker L\), differentiation
along \(w_0\) leaves \(L\) unchanged. Set $w=w_0$. The rows of order at
least $j$ then retain $L^D$ in the first column, while the earlier
rows retain at least $L^{D-j+1}$. The specialized factor
$\langle\alpha(a),w_0\rangle^m$ is prime to $L$, so $L^{D-j+1}\mid Q$.
Since $Q$ is independent of $w$, the same power divides $\Delta_w$
with $w$ still formal. The specialization at $w_0$ proves divisibility
only; the height estimate uses this unspecialized determinant. It gives
\[
 \Height(W)\ge\Height(\Delta_w)\ge(D-j+1)\Height(\pi_1).
\]
Here $j\le v-p<v/2$, so $D-j+1\ge3d/4-t$.
All cases give $\Height(W)\ge(5d/8-t)\Height(\pi_1)$.
Since $d\ge2v$ and $t/d=o(1)$ uniformly, this coefficient is
strictly larger than $v+2+v/20$ for large $v$.
\end{proof}

\subsection{Jacobian heights on resolution strata}\label{subsec:jacobian-strata}

In the compact case the height comparison uses one coefficient
space $B$ of small codimension. In the logarithmic flag argument,
we need directions usable in each argument of the alternating form
without increasing the exponential cost of a lift. Coordinate changes
supply them: move the disk lift by $e^{tM}$ and the equation by
$F\circ e^{-tM}$. The two changes cancel in the residual, as
in~\eqref{eq:orbit-lift}. The resulting equation directions form
the Jacobian system
\[
 J_F=\left\langle X_i\frac{\partial F}{\partial X_j}:0\le i,j\le n\right\rangle
 \subset V_d.
\]
Keeping $J_F$ in every space of the flag lets us test incidence
with two such directions while using only values of the restricted
tensor (Proposition~\ref{prop:nested-log-currents}).

The difficulty is that the same space must carry enough evaluation
height for the algebraic comparison. The multiplier count does not
apply directly to $J_F$, which need not have small codimension.
Moreover, its generators may vanish together along divisors lying
over singular points of $X_F$. We instead apply the count to the
tangent space of a parameter stratum. Resolving the family over
that stratum shows that the Jacobian system loses no more height
to common zeros than the tangent space does. The resulting lower
bound pays for the passage from the restricted tensor to an
alternating form in~\eqref{eq:linlog-cap}.

\begin{lemma}\label{lem:stratum-jacobian}
Let $V=H^0(\PP^n,\mathcal O(d))$, with $d>0$. There is a finite
stratification of $\PP(V)$ by smooth locally closed
$\mathrm{GL}_{n+1}(\CC)$-invariant algebraic subsets with the
following property.
Let $\mathcal S\subset V\setminus\{0\}$ be the inverse image of
a stratum under $V\setminus\{0\}\to\PP(V)$. For $F\in\mathcal S$,
write $\mathcal T=T_F\mathcal S\subset V$ for its tangent space at $F$.
Let $\gamma:\operatorname{Spec}\mathcal R\to\PP^n$ be a map from
the spectrum of a discrete valuation ring whose generic point maps
outside $X_F=(F=0)$. Trivialize $\gamma^*\mathcal O(d)$, so that each
$G\in V$ pulls back to an element $\gamma^*G\in\mathcal R$. Then
\[
 (\gamma^*G:G\in\mathcal T)\subseteq(\gamma^*G:G\in J_F),
\]
where parentheses denote the ideal generated in $\mathcal R$.
The inclusion is independent of the trivialization, since changing
it multiplies every generator by the same unit.
Consequently, if $\mathcal T$ is generically nonzero on the
image $S=\pi_1(C)\not\subset X_F$, the base orders on the fixed resolution $Y\to C$ satisfy
\[
 b_E(J_F)\le b_E(\mathcal T),\qquad
 \Height(\ev_{J_F})\ge(d-e)\Height(\pi_1)
 \quad\text{if}\quad h_S(e)>\codim \mathcal S,\quad 0\le e\le d.
\]
\end{lemma}

\begin{proof}
\emph{Step 1. Resolve the divisor over each stratum.}
Start on a smooth open subset $\mathcal S_0$ of an irreducible closed parameter
subvariety, with its reduced structure. On the smooth product
$\PP^n\times \mathcal S_0$, principalize the ideal of the universal divisor.
The resulting morphism is an isomorphism off its support, and the total
transform has simple normal crossings support
\cite[Theorem~1.0.1 and Lemma~2.5.2]{Wlodarczyk}.
By generic smoothness \cite[Corollary~III.10.7]{Hartshorne}, shrink $\mathcal S_0$ so
the resolution and every intersection of components of this support are
smooth over $\mathcal S_0$. Components of intersections which do not dominate the
base can be removed by shrinking, since they are proper over the base.
The crossing divisor is then relative simple normal crossings. Repeat
on the lower-dimensional remainder, taking disjoint smooth opens of its
irreducible components. Induction on dimension gives finitely many
strata. Pulling back to each $\CC^*$-bundle $\mathcal S$ of affine representatives
gives a proper morphism $\pi:\mathcal Y\to\PP^n\times \mathcal S$ and a relative
crossing divisor $D$. Principalization is compatible with this smooth
base change \cite[Theorem~2.4.2]{Wlodarczyk}.
The strata may be chosen invariant. Principalization is functorial
for smooth morphisms, so the linear-group action lifts to the
resolution. The relative smoothness loci and the proper images
removed above are invariant; the connected group preserves the
irreducible components used at each stage. The same is true for
their inverse images under the $\CC^*$-bundle of affine representatives.

\emph{Step 2. Compare the evaluated ideals.} The fiber $\mathcal Y_F$ of $\mathcal Y\to\mathcal S$ over $F\in\mathcal S$
carries the induced morphism $\pi_F:\mathcal Y_F\to\PP^n$.
Fix $F\in \mathcal S$, a point $y\in\mathcal Y_F$, and affine projective coordinates
$z$ about $\pi_F(y)$, obtained by setting one homogeneous coordinate
equal to $1$. For an equation $F'\in\mathcal S$, the local
universal equation is $\Phi(z,F')=F'(1,z)$, writing the distinguished
coordinate first. A local extension of any
$\dot F\in T_F\mathcal S$ lifts near $y$ to a vector field $\xi$ tangent to $D$:
in relative crossing coordinates the logarithmic tangent sheaf maps
surjectively to the pullback of $T_{\mathcal S}$. This calculation may be made in
relative \'etale coordinates, since ideal membership descends by faithful
flatness. The function $\pi^*\Phi$ is a unit times a monomial in the
local equations of $D$, so $\xi(\pi^*\Phi)\in(\pi^*\Phi)$. The chain
rule on the fiber gives
\[
 \pi_F^*(\dot F(1,z))=
 \left.\xi(\pi^*\Phi)\right|_{\mathcal Y_F}
 -\sum_j\pi_F^*(\partial_{z_j}F(1,z))\,
                \left.\xi(z_j\circ\pi)\right|_{\mathcal Y_F}.
\]
The right side belongs to the ideal generated by the pullbacks of
$F(1,z)$ and its derivatives in $z$. By Euler's identity this is the
ideal of $\pi_F^*J_F$ in the chosen trivialization. Thus the pullback
base ideal of $\mathcal T$ is contained in that of $J_F$ on $\mathcal Y_F$.
Since $\pi_F$ is proper and isomorphic off $X_F$, the generic lift of
$\operatorname{Spec}\mathcal R$ extends over $\mathcal R$, giving the asserted inclusion.
\emph{Step 3. Pass from vanishing orders to heights.}
At each prime divisor $E$ of $Y$, the larger ideal has the smaller
vanishing order: $b_E(J_F)\le b_E(\mathcal T)$. The base-order formula
subtracts these orders with nonnegative weights, so
$\Height(\ev_{J_F})\ge\Height(\ev_{\mathcal T})$. Since
$\codim\mathcal T=\codim\mathcal S$, Lemma~\ref{lem:divisor-base-orders}
gives $\Height(\ev_{\mathcal T})\ge(d-e)\Height(\pi_1)$ whenever
$h_S(e)>\codim\mathcal S$.
\end{proof}

Let $c=\codim\mathcal S$ be the complex codimension of the parameter
stratum; its affine cone has the same codimension. If $c\le d$ and
$\dim S\ge1$, two independent linear coordinates on $S$ give
$h_S(c)\ge c+1$. Taking $e=c$ in Lemma~\ref{lem:stratum-jacobian} yields
\begin{equation}\label{eq:codim-gradient}
             \Height(\ev_{J_F})\ge(d-c)\Height(\pi_1).
\end{equation}
Only the generic point of $S$ must lie outside the hypersurface; divisors
whose centers lie on its singular locus are included in this estimate.

\subsection{Height bounds for logarithmic flags}\label{subsec:logarithmic-flag}

Proposition~\ref{prop:linlog} is the logarithmic counterpart of
Proposition~\ref{prop:global-compact}. Both turn evaluation incidence
at $x$ into a height lower bound. In the compact case, the incidence
puts the evaluation line in a single plane $W$, and the proof uses
several coefficient directions to preserve powers of an evaluated
linear form. In the complement, the analytic construction controls
an alternating form only on a flag of coefficient spaces, not on the
full space of its extension. Thus the lower bound must be for the
restricted tensor itself.

The key is to shorten the flag without removing its first space,
$J_F$. A nonzero contraction by a vector killed by evaluation costs
at most $\Height(\pi_1)$ when the vector is linear in $x$. If no
such contraction is nonzero, incidence with two arguments in $J_F$
gives an alternating form on the last space whose height can still
be controlled. A pencil then supplies the lower bound.

\begin{proposition}\label{prop:linlog}
Let $K=\CC(C)$, let $\eta$ be the generic point of $C$, and set
$x=\pi_1(\eta)$, $S=\pi_1(C)$, and $h_1=\Height(\pi_1)>0$. Suppose $R\ge1$ is an integer, $d\ge2n$,
$\dim S\ge2$, and $h_S(2)>10R$. For $F\in V_d$, let
$J=\langle X_i\partial_jF\rangle\subset V_d$. Assume
$\ev_J\ne0$ and, for some integer $e\ge0$,
\begin{equation}\label{eq:linlog-jac}
 \Height(\ev_J)=h_1+\Height(\nabla F(x))\ge(d-e)h_1.
\end{equation}
Let $1\le v\le n$. For $v\ge2$, suppose
$J\subset B_v\subset\cdots\subset B_2\subset V_d$, with
$\codim B_i\le(i-1)R$, and take a nonzero tensor
$\vartheta\in J_K^*\otimes(B_2)_K^*\otimes\cdots\otimes(B_v)_K^*$.
Assume the \emph{linear restriction condition}: $\vartheta$ is the restriction
of an alternating $v$-form $\widetilde\vartheta$ on $(B_2)_K$. Assume also the
\emph{two-orbit incidence condition}:
$\ev_{B_2}\wedge\widetilde\vartheta$ vanishes on
$J\times J\times B_2\times\cdots\times B_v$.
For $v=1$, take $0\ne\vartheta\in J_K^*$ and assume
$\ev_J\wedge\vartheta=0$. If an integer $p_0\ge2$ satisfies
\begin{equation}\label{eq:linlog-parameters}
                         p_0+e\le d+1-v,
\end{equation}
then $\Height(\vartheta)\ge p_0h_1$.
\end{proposition}

The equality in~\eqref{eq:linlog-jac} is the Segre identity for the generators $X_i\partial_jF$;
Lemma~\ref{lem:stratum-jacobian} supplies the lower bound in the applications. For $v\ge2$ the
two-orbit incidence condition depends only on $\vartheta$. In its alternating expansion, when a
$B_i$-argument is omitted, the second $J$-argument can take its place because $J\subset
B_i$.

\begin{proof}
\emph{Step 1. Shorten the flag.}
Suppose the asserted inequality fails. Starting at $q=v$, write
$\vartheta$ for the tensor at stage $q$. For $q\ge2$ the retained flag is
$J\subset B_q\subset\cdots\subset B_2$, with the original
codimension bounds and the same Jacobian loss $e$.
The tensor satisfies the linear restriction and two-orbit incidence
conditions on these first $q$ arguments and
$\Height(\vartheta)<p_qh_1$, where $p_q=p_0+v-q$. At $q=1$, incidence forces
$\vartheta\propto\ev_J$, while
$p_1=p_0+v-1\le d-e$ by \eqref{eq:linlog-parameters}, contrary to
\eqref{eq:linlog-jac}.

For $q\ge2$, call $s(x)\in (B_q)_K$ a \emph{linear syzygy} if its
coordinates in a fixed basis of the last coefficient space $B_q$
are homogeneous linear forms in $x$ and
$\ev_{B_q}(s(x))=0$. If inserting such a vector into the last argument gives a nonzero tensor,
use that tensor at stage $q-1$. Up to sign it is the restriction of
$\iota_{s(x)}\widetilde\vartheta$. Since $\ev_{B_2}(s(x))=0$,
\[
 \ev_{B_2}\wedge\iota_{s(x)}\widetilde\vartheta
 =-\iota_{s(x)}(\ev_{B_2}\wedge\widetilde\vartheta).
\]
The right side vanishes in the shorter flag test: insertion of
$s(x)\in B_q$ gives the original test. The new tensor has height at most
$\Height(\vartheta)+h_1<(p_q+1)h_1$, so the induction continues without an additional loss
involving $e$.

\emph{Step 2. Recover an alternating form on the last space.}
Suppose all linear syzygies contract to zero.

Among argument positions $2,\ldots,q-1$ choose a minimal set whose full spaces
are needed for a nonzero restriction when the other $B_i$-arguments
are restricted to $B_q$. Fix constant arguments in that set and
move them to the end of the alternating extension, with a common
sign. This gives a nonzero tensor $u$ on $J\times B_q^{l-1}$,
alternating in the arguments from $B_q$, with $l\ge2$ and
$\Height(u)\le\Height(\vartheta)$.

Write $u_g=u(g,\cdot)$ and choose $g_*\in J$ with $\ev_{B_q}(g_*)\ne0$.
In the two-orbit identity with $g_*,g\in J$, each term omitting a
fixed argument is zero by minimality, since the second $J$-argument
belongs to $B_q$. The surviving terms give
\[
 \ev_{B_q}(g_*)u_g
 =\ev_{B_q}(g)u_{g_*}-\ev_{B_q}\wedge\iota_g u_{g_*}
 =\iota_g(\ev_{B_q}\wedge u_{g_*}).
\]
Thus $\omega=(\ev_{B_q}\wedge u_{g_*})/\ev_{B_q}(g_*)\in\bigwedge^l (B_q)_K^*$
has $\iota_g\omega=u_g$ for every $g\in J$, so $\omega\ne0$. All linear syzygies
lie in its radical, the kernel of contraction into $\omega$.
Inserting them in the last argument of $u$ gives zero, hence so does
inserting them in any argument of $u_{g_*}$ from $B_q$.
They also annihilate $\ev_{B_q}$. Since
$\ev_{B_q}\wedge \omega=0$,
\[
                 \ev_{B_q}(g)\omega=\ev_{B_q}\wedge u_g
                 \qquad(g\in J).
\]
These equations express $\ev_J\otimes \omega$ as a constant linear
image of $\ev_{B_q}\otimes u$. Lemma~\ref{lem:height-properties} gives
\[
 \Height(\ev_J)+\Height(\omega)
 \le\Height(\ev_{B_q})+\Height(u)
 \le d h_1+\Height(\vartheta).
\]
Subtracting the lower bound in~\eqref{eq:linlog-jac} yields
\begin{equation}\label{eq:linlog-cap}
 \Height(\omega)\le\Height(\vartheta)+e h_1<p_* h_1,
 \qquad p_*=p_q+e\le d+1-q.
\end{equation}

\emph{Step 3. Extract height from a pencil.} Let
$\rho:(B_q)_K\to U=(B_q)_K/\rad(\omega)$ be the quotient map.
The induced alternating form $\bar\omega$ on $U$ satisfies
$\rho^*\bar\omega=\omega$. The map $z\mapsto\iota_z\bar\omega$ on $U$
is injective by construction. The height $\Height(\omega)$ uses the original
coefficients on $(B_q)_K$.

Contracting $\ev_{B_q}\wedge\omega=0$ with a radical vector shows that
$\ev_{B_q}$ descends to a functional $\ev_U$ with
$\ev_U\circ\rho=\ev_{B_q}$. If $z,y\in U$ are independent and
$\ev_U(z)\ne0$, then $\iota_y\iota_z\bar\omega\ne0$. Otherwise
the descended incidence identity would give
$\ev_U(z)\iota_y\bar\omega=\ev_U(y)\iota_z\bar\omega$, contradicting
injectivity. The images of the constant columns of $B_q$ span $U$
over $K$, so $l-2$ such columns can detect any nonzero double contraction.

Choose general linear forms $\ell_0,\ell_1$ with $\ell_0(x)\ne0$. By
Lemma~\ref{lem:divisor-base-orders}, the pencil map $[\ell_0:\ell_1]\circ\pi_1$
has height $h_1$.
For $0\le j\le d$, let
\[
 \mathcal M_j=\{Q\in V_{d-j}:\ell_0^{j-i}\ell_1^iQ\in B_q\ (0\le i\le j)\},
 \qquad \codim \mathcal M_j\le(j+1)(q-1)R.
\]
For $Q\in \mathcal M_j$ and $0\le i<j$, the difference
\[
 \ell_1(x)\ell_0^{j-i}\ell_1^iQ-\ell_0(x)\ell_0^{j-i-1}\ell_1^{i+1}Q
\]
is a linear syzygy, hence killed by $\rho$. It follows that the map
$\Phi_j(Q):=\rho(\ell_0^jQ)/\ell_0(x)^j$, extended $K$-linearly to $(\mathcal M_j)_K$,
satisfies
\[
 \rho(\ell_0^{j-i}\ell_1^iQ)=\ell_0(x)^{j-i}\ell_1(x)^i\Phi_j(Q),
 \qquad \ev_U(\Phi_j(Q))=Q(x).
\]
Their images are nested: $\ell_0Q\in \mathcal M_{j-1}$ and
$\Phi_{j-1}(\ell_0Q)=\ell_0(x)\Phi_j(Q)$ for $Q\in \mathcal M_j$. The initial map
$\Phi_0=\rho$ has rank at least two because $U$ carries the nonzero alternating form $\bar\omega$ of degree $l\ge2$. Set $M=\lceil p_*/2\rceil$.
Evaluation on degree-$(d-1)$ forms is nonzero on $\mathcal M_1$, which contains every $\partial_kF$.
For $2\le j\le M$, one has $d-j\ge q+j-2$, and Lemma~\ref{lem:hilbert-growth} with $e=2$ gives,
for $s\ge q+j-2$,
\begin{equation}\label{eq:linlog-hilb}
 h_S(s)>\frac{10R}{12}(q+j-1)(q+j)
 \ge\frac{10}{3}j(q-1)R>(j+1)(q-1)R.
\end{equation}
Here $2j-1\le p_*\le d+1-q$ and $(q+j-1)^2\ge4j(q-1)$.
Thus evaluation is nonzero on every $\mathcal M_j$ up to $M$.

There are two ways to obtain enough height. If two independent
images survive to degree $M$, they give two powers of the pencil.
If rank drops to one earlier, the surviving direction is
evaluation itself, and its height supplies what the pencil has lost.

If $\Phi_M$ has rank at least two, take $Q,Q'\in \mathcal M_M$ with $Q(x)\ne0$ and independent images. By
the contraction argument on $U$ above, fix $l-2$ constant columns such that evaluating $\omega$ on them and on
$\ell_0^{M-i}\ell_1^iQ,\ell_0^{M-k}\ell_1^kQ'$, for $0\le i,k\le M$, gives, up to one
common nonzero factor, the tuple
$\ell_0(x)^{2M-i-k}\ell_1(x)^{i+k}$. Its height is $2M h_1\ge p_* h_1$, contradicting \eqref{eq:linlog-cap},
since this tuple is a constant linear image of $\omega$.

Otherwise let $j$ be the first rank-one step. There is a vector $z\in U$
with $\ev_U(z)=1$ such that $\Phi_j(Q)=Q(x)z$ for every $Q\in(\mathcal M_j)_K$.
If $j=1$, take
$p=\partial_iF$ and any linear form $c$. Both $\ell_0 p$ and $cp$ belong to
$J\subset B_q$. The syzygy $c(x)(\ell_0 p)-\ell_0(x)(cp)$ is killed by $\rho$, so
$\rho(cp)=c(x)\rho(\ell_0 p)/\ell_0(x)=c(x)p(x)z$. These products span $J$, hence
$\rho(j_0)=\ev_J(j_0)z$ for every $j_0\in J$. On the original
$B_q$ arguments this gives $u=\ev_J\otimes \rho^*(\iota_z\bar\omega)$.
The second factor is nonzero, so the Segre formula gives
\[
 \Height(\vartheta)\ge\Height(u)\ge\Height(\ev_J)
       \ge(d-e)h_1\ge p_qh_1
\]
by \eqref{eq:linlog-parameters}. This contradicts the bound at stage
$q$ directly, without a second loss of $e$.

It remains that $j\ge2$. Choose $Q'\in \mathcal M_{j-1}$ with
$\Phi_{j-1}(Q')$ independent of $z$. Apply the same contraction argument on $U$ and insert the
columns $\ell_0^{j-i}\ell_1^iQ,\ell_0^{j-1-k}\ell_1^kQ'$ into $\omega$, for
$0\le i\le j$ and $0\le k\le j-1$, letting $Q$ range over a constant
basis of $\mathcal M_j$. The resulting tuple
represents the Segre product of $\ev_{\mathcal M_j}$ with the
degree-$(2j-1)$ Veronese of the pencil. Consequently
$\Height(\omega)\ge\Height(\ev_{\mathcal M_j})+(2j-1)h_1$.
Set $s=d-p_*+j-1$. Then $q+j-2\le s\le d-j$, and
\eqref{eq:linlog-hilb} gives $h_S(s)>\codim \mathcal M_j$. Lemma~\ref{lem:divisor-base-orders} gives
$\Height(\ev_{\mathcal M_j})\ge(d-j-s)h_1$, hence
$\Height(\omega)\ge p_* h_1$, again contradicting \eqref{eq:linlog-cap}.
\end{proof}

The numerical role of the resolution strata is now transparent:
their codimension bounds the loss in the Jacobian estimate, while
the degree surplus $d-2n$ is what the flag argument can afford.
The next corollary gives the logarithmic height level used in
Section~\ref{sec:closing}.

\begin{corollary}\label{cor:core-log-endpoint}
Suppose $d=2n+g$ with $g\ge1$, and $F$ lies in a parameter stratum of
Lemma~\ref{lem:stratum-jacobian} of complex codimension $c<g$.
For an integer $R\ge1$, let $\vartheta$ be a nonzero tensor satisfying
the flag, linear restriction and two-orbit incidence hypotheses of
Proposition~\ref{prop:linlog} with $v=n$. Suppose the image $S=\pi_1(C)$ is not contained in $X_F$, with
$\dim S\ge2$ and $h_S(2)>10R$, and
$\Height(\pi_1)>0$. Then
\[
 \Height(\vartheta)\ge(n+2)\Height(\pi_1).
\]
\end{corollary}

\begin{proof}
Equation~\eqref{eq:codim-gradient} supplies~\eqref{eq:linlog-jac} with
$e=c$. Taking $p_0=n+2$ in Proposition~\ref{prop:linlog}, the numerical
condition becomes
\[
 n+2+c\le d+1-n\quad\Longleftrightarrow\quad c\le g-1,
\]
which holds. Thus the parameter strata where this Jacobian estimate is
insufficient have complex codimension at least $g$.
\end{proof}

\section{Reference disks and their lifts}\label{sec:disk-preparation}

We now construct the analytic upper bound to be compared with
Section~\ref{sec:algebraic-heights}. The normalized reference disks
supply the Taylor coefficients of the lifts in
Section~\ref{sec:graph-selection}. A sequence of selected graph
points yields, after passage to a limit, a joint current with the
required height bound and evaluation incidence on the support of
its spatial area measure
$\omega_1\wedge T$ (Section~\ref{sec:analytic-currents}).

For disks in $X_F$ the reference lift satisfies
$F(\tilde f_{\mathrm{ref}})=0$. For disks in $U_F$ we normalize it to
$F(\tilde f_{\mathrm{ref}})=1$; the added coordinate in
Section~\ref{sec:analytic-currents} makes the residual homogeneous.
When $2n+1\le d\le3n$, the quadratic Hilbert function determines
which comparison to use: a large value leaves enough forms after
the coefficient cutoffs in the flag; a small value supplies quadrics
whose gradients constrain the tangent columns. For $d>3n$ one pencil
suffices without quadrics.

\subsection{Parameter measures and degree ranges}\label{subsec:parameter-families}

With $(n,d)$ and the coefficient family fixed, Lemma~\ref{lem:window}
chooses rescaled reference disks $f_{F,H}$ whose Shimizu--Ahlfors
characteristic on the unit disk satisfies $\mathcal J_{f_{F,H}}(1)=H+o(H)$.
Thus $H\to\infty$ is a common scale for the radius-integrated
Fubini--Study area, with the source radius fixed at $1$.
Family-dependent constants enter only bounded terms or $o(H)$;
the logarithms of the net sizes are $o(H)$.

Section~\ref{sec:closing} fixes the gauge exponent $C_{\mathrm g}$,
residual tolerance $C_{\mathrm{res}}$, Taylor cutoff $C_{\mathrm{Tay}}$,
output weight $C_{\mathrm{out}}$, direction budgets $C_a,C_R$ and
dimension threshold $n_0$.
The underlying compact family and its normalized measure are fixed
before the sequence $H\to\infty$. At scale $H$, the window and
circle-net choices further restrict to compact sets $E_H$ with
$-\log\zeta(E_H)=o(H)$. The circle-net mesh $\epsilon_H$ is
chosen slowly enough to have subexponential net size
(Subsection~\ref{subsec:circle-weight}); the inner radius $\alpha_H$
comes from Lemma~\ref{lem:gauge}. The quadratic singular-value
cutoff is chosen only after a current subsequence has converged,
in Proposition~\ref{prop:low-log-currents}. These three choices
serve different estimates.

\begin{lemma}\label{lem:frostman}
Let $E$ be a Borel or analytic (Suslin) subset of a Euclidean chart. For every $s$ with
$0<s<\dim_{\mathrm H}E$, there exist a compact subset $E'\subset E$, a Borel probability
measure $\mu$, and a constant $C>0$ such that
\begin{equation}\label{eq:frostman}
 \supp\mu\subset E',\qquad
 \mu(B(x,r))\le C r^s \qquad (x\text{ in the chart},\ 0<r\le 1).
\end{equation}
Conversely, any Borel measure satisfying~\eqref{eq:frostman} vanishes on every Borel set
of Hausdorff dimension less than $s$.
\end{lemma}

This is Frostman's lemma~\cite{FrostmanCapacity};
for the form used here see~\cite[Theorems~8.8 and~8.13]{Mattila};
for analytic sets see also~\cite[p.~117]{Mattila} and the discussion before
Theorem~2.7 in~\cite{MattilaFourier}. The converse follows by a ball covering.

Throughout Sections~\ref{sec:disk-preparation}--\ref{sec:analytic-currents}
assume \(n\ge n_0\), except that we also use the unrestricted construction
without auxiliary quadrics for fixed \(n\ge8\) and \(d>3n\).
In the compact case take
$d\ge2n-2$, and in the logarithmic case take $d\ge2n+1$.
Fix a Hermitian norm on $V_d$ and a compact family of nonzero
equations $\mathcal F\subset V_d\setminus\{0\}$. Let $\zeta$ be a
probability measure supported on $\mathcal F$ satisfying
\begin{equation}\label{eq:zeta-frostman}
 \zeta(B(F,t))\le C_\zeta t^{2N_d-\delta}\quad(0<t<1),\qquad
 \delta<\begin{cases}
 \max\{4n,2(d-2n+3)\},&M=X,\\
 \max\{4n,2(d-2n)\},&M=U.
 \end{cases}
\end{equation}
We call $\delta$ the deficit in the exponent of this coefficient-space ball bound.
For each $F\in\mathcal F$, the space $M_F$ admits a nonconstant
entire curve and $[F]\notin\alg_M$. In the logarithmic case also assume that
$X_F$ is hyperbolic. These bounds give $\delta=O(d)$ throughout and
$\delta<4n$ when $M=U$ and $d\le3n$.

For a nonzero form $F\in V_d$, the scale-invariant evaluation ratio is
\[
 b_F:\PP^n\longrightarrow\RR_{\ge0},\qquad
 b_F(\xi)=\frac{|F(u)|}{\|F\|\|u\|^d},\qquad \xi=[u]\in\PP^n.
\]
This depends only on $[F]$ and $\xi$.

Put $g=d-2n$. The block size for discarding coefficient directions
is $R=\lceil C_Rn\log(n+2)\rceil$, with $C_R$ chosen in
Section~\ref{sec:closing}.

The compact and unrestricted logarithmic constructions use the
coefficient graph without auxiliary quadratic conditions
(Subsection~\ref{subsec:unrestricted-rows}). Only for complements with
$2n+1\le d\le3n$ do we partition by $h(F)$, the minimum number of
independent restrictions of quadrics to the image of a nonconstant
entire curve in $U_F$ (see~\eqref{eq:hilbert-function}).
Since $[F]\notin\alg_U$, each such Zariski closure in $\PP^n$ has
dimension at least two. Linear Noether normalization thus gives
$6\le h(F)\le\dim V_2$. In particular, the pieces on which
$h(F)=h\le10R$ is constant and the remaining piece $h(F)>10R$ form a
finite partition. We call them the low strata and the high stratum,
respectively. On a low stratum, $r$ bounds the number of columns
needed after imposing the quadratic differential constraints. The cutoff
$\lambda$ bounds the exponential growth allowed for each selected
tangent lift:
\begin{equation}\label{eq:low-params}
 r=\max\{j\in\ZZ_{\ge0}:\binom{j+2}{2}\le h\},\qquad
 \lambda=\frac{n}{4r};\qquad r=O(\sqrt{n\log(n+2)})=o(n).
\end{equation}

For a curve $q:\CC\to\PP^n$ with Zariski closure $S_q\subset\PP^n$, write
$I(S_q)_2\subset V_2$ for the space of quadrics vanishing on $S_q$. For a space
$I_2\subset V_2$, let $Z(I_2)\subset\PP^n$ be its common zero locus and let
$\operatorname{im}(dI_2(x))\subset(\CC^{n+1})^*$ denote the span of its
homogeneous differentials at a representative of $x$.

The restrictions in Lemma~\ref{lem:hilbert-reduction} are finite
in number and independent of $H$. After each restriction to a
compact set $\mathcal F'$ of positive measure, replace $\zeta$ by
$\zeta(\mathcal F')^{-1}\zeta|_{\mathcal F'}$. This changes only
$C_\zeta$ in~\eqref{eq:zeta-frostman}; the resulting measure remains
fixed when estimating $\zeta(E_H)$.

Recall that $M_F$ is the target of the entire curve: $X_F=(F=0)$
in the compact case and $U_F=\PP^n\setminus X_F$ in the logarithmic case.

\begin{lemma}\label{lem:hilbert-reduction}
On a compact subset of $\mathcal F$ of positive $\zeta$-measure,
there is a continuous family of normalized Brody curves $q_F:\CC\to M_F$ of infinite total area.
When the logarithmic quadratic stratification is used, the compact
subset can be taken in a single stratum. In a low stratum the
Zariski closure $S_{q_F}$ of the image satisfies $h_{S_{q_F}}(2)=h$.

Let $I_2(F)=I(S_{q_F})_2$ be the space of quadrics vanishing on
$q_F(\CC)$, equivalently on $S_{q_F}$. In a low stratum the map
$F\mapsto I_2(F)$ is continuous in a single affine chart of
$\Gr(\dim V_2-h,V_2)$. One fixed combination matrix $A_{\mathrm{quad}}$
selects $n+1$ quadrics $G_1,\ldots,G_{n+1}$ from each $I_2(F)$.
They cut out the common zero locus $Z(I_2(F))$ set-theoretically and span
$\operatorname{im}(dI_2(F)(x))$ at every $x\in Z(I_2(F))$, for every $F$ in this compact subset.
\end{lemma}

\begin{proof}
\emph{Step 1. Brody curves and infinite area.} For each $F\in\mathcal F$, normalize nonconstant entire
curves $q:\CC\to M_F$ by Brody
reparametrization~\eqref{eq:brody-bound} in $\PP^n$; in the logarithmic case, Hurwitz's
theorem and hyperbolicity of $X_F$ keep the limit inside $U_F$. Every retained curve has infinite total area:
a finite-area curve extends to $\PP^1$
\cite{DuvalAroundBrody}, so it would have
one-dimensional Zariski closure, contrary to $[F]\notin\alg_M$.

Let $\mathcal M_{\mathrm{Brody}}$ be the space of normalized Brody curves
$q:\CC\to\PP^n$ with the topology of locally uniform convergence; by Montel's theorem
and the uniform Lipschitz bound $\sup_{\CC}\|q'\|\le 1$, $\mathcal M_{\mathrm{Brody}}$
is compact and metrizable (hence Polish). In $\mathcal F\times\mathcal
M_{\mathrm{Brody}}$, the incidence locus $\mathcal I_M=\{(F,q):q(\CC)\subset M_F\}$ is
closed in the compact case, and in the logarithmic case equals the $G_\delta$ (hence
Borel) set
\[
 \bigcap_{k\ge 1}\Bigl\{(F,q)\in\mathcal F\times\mathcal M_{\mathrm{Brody}} : \min_{|z|\le k}b_F(q(z))>0\Bigr\}.
\]
For the compact case and the unrestricted logarithmic construction,
we select from $\mathcal I_M$. When the quadratic stratification is
used, we first restrict this relation as follows.

\emph{Step 2. The Hilbert partition.} To compute $h(F)$, start with a nonconstant entire
curve in $U_F$ attaining the minimum from Subsection~\ref{subsec:carrier-localization}.
Every quadric vanishing on this curve vanishes on each reparametrized disk and hence
on its Brody limit. Hurwitz's theorem and hyperbolicity of $X_F$ keep this nonconstant
limit in $U_F$. Its quadratic Hilbert value is therefore both at most $h(F)$ and, by
minimality, at least $h(F)$. Thus
\[
 h(F)=\min\{h_{S_q}(2):(F,q)\in\mathcal I_M\}.
\]
To see that this minimum is measurable, fix a countable dense subset $Q\subset\CC$.
The value $h_{S_q}(2)$ is the supremum of the ranks of the degree-$2$ evaluation
matrices on finite subsets of $Q$. These ranks are lower semicontinuous, so
$q\mapsto h_{S_q}(2)$ is lower semicontinuous. For each integer $s$, the set
$\{F:h(F)\le s\}$ is the projection of the Borel relation
$\{(F,q)\in\mathcal I_M:h_{S_q}(2)\le s\}$. It is analytic and hence universally
measurable. The fixed-rank relations $\{(F,q)\in\mathcal I_M:h_{S_q}(2)=s\}$ are Borel.

This finite stratification has a stratum of positive $\zeta$-measure. Since $h(F)$ is
universally measurable and $\zeta$ is a finite Radon measure, inner regularity allows
restriction to a compact subset of positive measure in that stratum. In a low stratum select
from the Borel relation $\{(F,q)\in\mathcal I_M:h_{S_q}(2)=h\}$, whose sections are nonempty; in
a high stratum retain $\mathcal I_M$. In each case, the Jankov--von Neumann
theorem~\cite[Theorem~18.1]{Kechris} gives a universally measurable selection, measurable for
the $\zeta$-completion of the Borel $\sigma$-algebra. Lusin's
theorem~\cite[Theorem~7.1.13]{Bogachev} then gives a compact subset of positive measure on which
$F\mapsto q_F$ is continuous. In a low stratum it still satisfies $h_{S_{q_F}}(2)=h$.

\emph{Step 3. A common quadratic system.} In a low Hilbert stratum, constant rank $h$ of the degree-$2$
evaluation matrix on a continuous
family $F\mapsto q_F$ implies that the quadratic vanishing ideal $F\mapsto
I_2(F)=I(S_{q_F})_2\in\Gr(\dim V_2-h,V_2)$ is continuous on $\mathcal F$. Restrict $\mathcal F$
further to a compact positive-measure subset lying inside a single affine Grassmann chart for
$I_2$.

Fix $I_2$ and vary an $(n+1)$-tuple of its quadrics. Outside $Z(I_2)$,
evaluation is nonzero, so making all $n+1$ quadrics vanish imposes
$n+1$ independent conditions, more than the dimension $n$ of the point
locus. On $Z(I_2)$, stratify by differential rank $k>0$. Each stratum
has dimension at most $n-k$: locally, $k$ quadrics with independent
differentials cut out a smooth submanifold containing it. At a fixed
point of this stratum the combination matrices surject onto the
$(n+1)$-tuples in the $k$-dimensional differential image. Failure to
span therefore has codimension $n+2-k>n-k$. Rank zero imposes no
condition. Euler's identity identifies the differential span with the
homogeneous gradient span at a base point. Thus neither incidence
projects densely into the space of combination matrices.

Chevalley's theorem applied to these incidence projections makes the
bad pairs $(I_2,A_{\mathrm{quad}})$ a constructible, hence Borel, set
$\Omega_{\mathrm{bad}}$ in the product of the chart with the space of
$(n+1)\times(\dim V_2-h)$ combination matrices. By the dimension
count, each fiber over $I_2$ has Lebesgue measure zero. By Fubini's theorem, for Lebesgue-almost every
matrix $A_{\mathrm{quad}}$, the Borel set
$\{F\in\mathcal F:(I_2(F),A_{\mathrm{quad}})\notin\Omega_{\mathrm{bad}}\}$ has full
$\zeta$-measure $1$.

Fix one such matrix $A_{\mathrm{quad}}$ and, by inner regularity, restrict $\mathcal F$
to a compact subset of positive measure in this full-measure Borel set.
The matrix $A_{\mathrm{quad}}$ then works at every $F\in\mathcal F$. This restriction
precedes disk selection, so it also applies to every limiting equation.
\end{proof}

Apply Lemma~\ref{lem:hilbert-reduction} and retain $\mathcal F,\zeta,q_F$ for the
resulting family. In a low logarithmic stratum, fix the chart decomposition
$V_2=L_0\oplus L_1$, with $\dim L_0=\dim V_2-h$ and $\dim L_1=h$. Throughout the
remaining construction, $I_2(F)$ is the graph of
$\tau_F:L_0\to L_1$, and the entries of $\tau_F\in\operatorname{Hom}(L_0,L_1)$ are
the full Grassmann chart coordinates. The fixed combination matrix selects vectors
$G_\ell^{(0)}\in L_0$, $1\le\ell\le n+1$, independent of $F$.
The selected quadrics for $F$ are
$G_\ell=G_\ell^{(0)}+\tau_F(G_\ell^{(0)})$. For a selected curve $q$, write
$\mathcal J_q(a,s)$ for its Shimizu--Ahlfors characteristic with center
$a\in\CC$ and radius $s>0$:
\begin{equation}\label{eq:disk-area-characteristic}
 A_q(a,s)=\int_{\DD(a,s)}q^*\omega_{\mathrm{FS}},\qquad
 \mathcal J_q(a,s)=\int_0^s A_q(a,t)\,\frac{dt}{t},\qquad
 M_q(s)=\sup_a \mathcal J_q(a,s).
\end{equation}
Write $\mathcal J_q(s)=\mathcal J_q(0,s)$.

With the normalization
$\ddc=(i/\pi)\partial\bar\partial$, a holomorphic lift $\mathbf h$
without common zeros near $\overline{\DD_r}$ satisfies
$\ddc\log\|\mathbf h\|=[\mathbf h]^*\omega_{\mathrm{FS}}$.
Jensen's formula~\cite{JensenFormula} then gives
\begin{equation}\label{eq:jensen-circle}
 \mathcal J_{[\mathbf h]}(r)
 =\frac1{2\pi}\int_0^{2\pi}\log\|\mathbf h(re^{i\theta})\|\,d\theta
       -\log\|\mathbf h(0)\|.
\end{equation}

\subsection{Disk selection and normalization}\label{subsec:disk-normalization}

We choose a common source radius $\rho$, mark and recenter the
disks, and then group their unit-radius characteristics to
obtain $H$. In the complement, hyperbolicity of the limiting
boundary lets us mark a point with normalized evaluation at
least $e^{-o(H)}$ without losing significant Jensen mass.
Avoidance gives the zero-free root for $F(\tilde f)=1$, and the
marked evaluation then gives $\log\|\tilde f(0)\|=o(H)$.

\begin{lemma}\label{lem:window}
Let $\mathcal F$ be a compact metric parameter set with a probability measure $\zeta$,
and let $F\mapsto q_F$ be a continuous family, in the compact-open topology,
of entire curves in $\PP^n$ with $\|q_F'\|\le1$ and infinite area.
In the logarithmic case assume also that there is a continuous equation map
$\mathcal F\to\mathcal P_{n,d}$, $F\mapsto[F]$, that $q_F(\CC)$ avoids $X_F$,
and that every $X_F$, $F\in\mathcal F$, is hyperbolic. There are sequences $\rho_m\to\infty$, $H_m\to\infty$
and compact sets $E_m\subset\mathcal F$. Writing $\rho=\rho_m$, $H=H_m$
and $E_H=E_m$ along this sequence, one has
$-\log\zeta(E_H)=o(H)$ and measurable affine reparametrizations
\[
            f_{F,H}(z)=q_F(a+\rho z_0+2\rho z),\qquad |z_0|<1,
\]
where $a,z_0$ may depend on $F$ and $\rho$, such that, uniformly on $E_H$,
\begin{gather*}
 \mathcal J_{f_{F,H}}(1)=(1+o(1))H,\qquad A_{f_{F,H}}(0,8)\le C_0H,
 \qquad \log \rho=o(H),\\
 \sup_{\CC}\|f_{F,H}'\|\le 2\rho,\qquad
 \|f_{F,H}'(0)\|\ge e^{-o(H)}.
\end{gather*}
The unweighted unit-disk areas in~\eqref{eq:disk-area-characteristic}
satisfy $\inf_{F\in E_H}A_{f_{F,H}}(0,1)\to\infty$ along $H=H_m\to\infty$.
In the logarithmic case the selected center satisfies $b_F(f_{F,H}(0))\ge e^{-o(H)}$.
The positive Green potential on $\DD_8$ of $f_{F,H}^*\omega_{\mathrm{FS}}$,
with boundary value zero, is bounded by $C_0H$ throughout $\DD_8$.
Here $C_0$ is absolute.
\end{lemma}

\begin{proof}
\emph{Step 1. A common doubling scale.} Write $q=q_F$. For any $B>0$,
compactness of the family and infinite area give a common $R$
with $A_q(0,R)>B$: the area is continuous in $F$ and increases in $R$.
Therefore $M_q(t)\ge B\log(t/R)$ for $t>R$, so $M_q(t)/\log t\to\infty$
uniformly. Also $\inf_F M_q(1)>0$ by compactness and lower semicontinuity.
Set $\rho_j=32^j$. Call $j$ good for $q$ if
$M_q(32\rho_j)\le2^{11}M_q(\rho_j)$. Since $M_q(t)\le C_0t^2$,
the product of the first $N$ doubling ratios is at most
$C_{\mathcal F}2^{10N}$. Each is at least one, so at least
$N/11-O(1)$ indices are good, uniformly. The good sets are Borel
because the supremum in $M_q$ can be taken over rational centers.
Integrating the count yields arbitrarily large $j$ with good-set
measure at least $1/12$.

Fix such a common $\rho=\rho_j$, and write $M_\rho=M_q(\rho)$ for
each curve on the good set. Choose the first rational center $a$ in
a fixed enumeration with $\mathcal J_q(a,\rho)>3M_\rho/4$. For
$p(w)=q(a+\rho w)$ and $\mu=p^*\omega_{\mathrm{FS}}$, this gives
\[
 \mathcal J_p(1)>3M_\rho/4,\qquad
 \mu(\DD_1)\le M_q(2\rho)/\log2=O(M_\rho),\qquad \|p'\|\le \rho .
\]
Clipping the Jensen weight $\Lambda(w)=\log(1/|w|)$ at
$L=2\log(1+\rho)+\sqrt M_\rho=o(M_\rho)$ restricts the area integral
to $e^{-L}\le t\le1$. The speed bound gives a loss at most
$\pi\rho^2e^{-2L}/2=o(1)$. The set
$\{\|p'\|\le e^{-\sqrt M_\rho}\}$ also contributes $o(1)$ to the
unclipped characteristic, since $\Lambda$ is integrable.

\emph{Step 2. Small evaluation in the logarithmic case.}
If $E_{\mathrm{bad}}=\{w\in\DD_1:b_F(p(w))\le e^{-\sqrt M_\rho}\}$
does not have Jensen-weighted area $o(M_\rho)$ uniformly, then along
a subsequence its clipped area is at least $cM_\rho$ for some
$0<c<1$. Write $A_{E_{\mathrm{bad}}}(t)=\mu(E_{\mathrm{bad}}\cap\DD_t)$,
$A(t)=\mu(\DD_t)$, and let $\ell(t)$ be the image length of
$\partial\DD_t$, with multiplicity. The length--area inequality
$\ell(t)^2\le 2\pi t A'(t)$ gives
\[
 \int_{e^{-L}}^1\ell(t)\,\frac{dt}{t}
 \le (2\pi L A(1))^{1/2}=o(M_\rho).
\]
Because $\int_{e^{-L}}^1A(t)\,dt/t\le M_\rho$ and $L=o(M_\rho)$, we
may take $b_{M_\rho}\to\infty$ slowly enough that
\[
 \int_{e^{-L}}^1
   \left(A_{E_{\mathrm{bad}}}(t)-\frac c2A(t)
          -b_{M_\rho}(1+\ell(t))\right)\frac{dt}{t}>0.
\]
At a radius with positive integrand the disk has a marked area fraction
greater than $c/2$ and $A(t)>b_{M_\rho}(1+\ell(t))$. The latter gives an
Ahlfors limit along a subsequence with $F\to F_\infty\in\mathcal F$.
The normalized evaluations on the marked images tend to zero, so
every closed neighborhood of $X_{F_\infty}$ eventually contains them.
By weak convergence each such closed neighborhood has limiting trace
mass at least $c/2$. Shrinking them gives the same bound on $X_{F_\infty}$.
Duval's corollary for charged analytic sets
\cite[p.~307]{Duval} contradicts its hyperbolicity.

\emph{Step 3. Recentering and a common characteristic scale.} Take the
weighted median radius $0<\varrho<1$ defined by
$\int_{\DD_\varrho}\Lambda\,d\mu=\mathcal J_p(1)/2$. The discarded
sets cannot cover this inner half. Choose the first rational point
$z_0\in\DD_\varrho$ with $\|p'(z_0)\|>e^{-\sqrt M_\rho}$ and, in the
logarithmic case, $b_F(p(z_0))>e^{-\sqrt M_\rho}$. Write $f_{F,\rho}(z)=q_F(a+\rho z_0+2\rho z)$. The choices are
measurable: the weighted area is continuous and strictly increasing
in $\varrho$, and the point test is strict. The outer half gives the
lower bound after recentering: $|w-z_0|\le2|w|$ for $\varrho\le|w|<1$,
so
\[
 \mathcal J_{f_{F,\rho}}(1)=
 \int_{\DD(z_0,2)}\log\frac2{|w-z_0|}\,d\mu(w)
 \ge\tfrac12\mathcal J_p(1)>3M_\rho/8 .
\]
By definition, $\mathcal J_{f_{F,\rho}}(1)\le M_q(2\rho)$ and
$A_{f_{F,\rho}}(0,8)\log2\le M_q(32\rho)$. Both upper bounds are at most
$2^{11}M_\rho$ by the choice of $\rho$. On $\DD_8$,
the Green kernel is bounded by $\log(16/|z-u|)$; its integral is
at most $\mathcal J_q(a+\rho z_0+2\rho z,32\rho)\le2^{11}M_\rho$.
Finally, clipping the Jensen weight of $f_{F,\rho}$ at
$2\log(1+2\rho)+\sqrt M_\rho=o(M_\rho)$ again costs $o(1)$.
The lower bound $3M_\rho/8$ then forces $A_{f_{F,\rho}}(0,1)\to\infty$
uniformly over the selected equations as $\rho\to\infty$.

For the $m$th choice, group $\mathcal J_{f_{F,\rho}}(1)$ in intervals of
endpoint ratio $1+1/m$. The bounds $1\le\mathcal J_{f_{F,\rho}}(1)\le
C_{\mathrm{win}}\rho^2$ give $O_m(1+\log\rho)$ cells. In a largest cell
take a compact $E_H$ of mass at least $c_m/(1+\log\rho)$, with $c_m>0$,
and let $H$ be the cell's lower endpoint.
Then $1\le\mathcal J_{f_{F,\rho}}(1)/H\le1+1/m$ and $H$ is comparable to
$M_\rho$. On $E_H$ write $f_{F,H}=f_{F,\rho}$. Choose the successive good radii so that $H$ increases and
$\log^+(1/c_m)\le H/m$. Since $\log\rho=o(H)$ by comparability
with $M_\rho$, the mass lower bound gives $-\log\zeta(E_H)=o(H)$.
\end{proof}

\begin{lemma}\label{lem:gauge}
Let $q=f_{F,H}$ be one of the rescaled curves from Lemma~\ref{lem:window}.
There is a primitive lift $\tilde f:\DD_6\to\CC^{n+1}$ such that, on $\DD_4$,
\[
 |\log\|\tilde f\||\le C_{\mathrm g}H,\qquad \|\tilde f'\|/\|\tilde f\|\le e^{o(H)} .
\]
In the compact case $\|\tilde f(0)\|=1$. In the logarithmic case $F(\tilde f)=1$ and
$|\log\|\tilde f(0)\||=o(H)$. In both cases
\[
 \log\|\tilde f(0)\wedge \tilde f'(0)\|=o(H),\qquad
 \frac{1}{2\pi}\int_0^{2\pi}\log\|\tilde f(e^{i\theta})\|\,d\theta=H+o(H).
\]
There is a common $\alpha_H\downarrow0$ with
$\log(1/\alpha_H)=o(H)$ and $\sup_{\DD_{2\alpha_H}}|\log\|\tilde f\||=o(H)$.
The leading constant $C_{\mathrm g}$ depends only on the window bounds and the
displayed radii.
\end{lemma}

\begin{proof}
We normalize the lift by removing the harmonic part of its
log norm. Write $\mu=q^*\omega_{\mathrm{FS}}$ and use
$\ddc\log|z|=\delta_0$. The zero-boundary Green potential of
$\mu|_{\DD_6}$ is
\[
 G(z)=\int_{\DD_6}\log\left|\frac{36-\bar w z}{6(z-w)}\right|\,d\mu(w).
\]
By domain monotonicity, the $\DD_8$ bound of Lemma~\ref{lem:window}
gives $0\le G\le C_0H$. The kernel gradient is $O(1+|z-w|^{-1})$
on $\DD_5\times \DD_6$, so the Brody bound and $\log\rho=o(H)$ give
$\sup_{\DD_5}|\nabla G|\le e^{o(H)}$.

Choose a nowhere vanishing lift on $\DD_6$ using triviality of the
tautological pullback. Its log norm and $G(0)-G$ have the same
$\ddc$; their difference is the real part of a holomorphic function.
A zero-free holomorphic scalar removes that difference, giving
$\log\|\tilde f_G\|=G(0)-G$ and $\|\tilde f_G(0)\|=1$.

Use $\tilde f_G$ in the compact case. For the complement, divide
$\tilde f_G$ by a holomorphic $d$th root of the zero-free $F(\tilde f_G)$.
Then $u=\log\|\tilde f\|=-d^{-1}\log(\|F\|b_F(q))$.
The fixed compact family of affine representatives gives
$\log\|F\|=O(1)$, and $b_F$ is uniformly bounded above.
Thus $u$ is uniformly bounded below, and the marked evaluation
from Lemma~\ref{lem:window} gives $u(0)=o(H)$.
Since $\ddc u=\mu$, the function $u+G$ plus a fixed constant is
nonnegative harmonic on $\DD_6$. Its central value is at most
$C_0H+o(H)$. Harnack from $\DD_6$ to $\DD_4$ has factor $5$,
so $|u|\le5C_0H+o(H)$ there. Harnack on $\DD_{9/2}$, the
interior harmonic gradient estimate and the Green bound give
$|\nabla u|\le e^{o(H)}$.
For either lift, the component of $\tilde f'$ along $\tilde f$, divided by $\|\tilde f\|$, has modulus
$|\nabla\log\|\tilde f\||$. The orthogonal component gives the Fubini--Study speed up to a fixed
normalization. This proves the derivative bound. The identity $\|\tilde f\wedge
\tilde f'\|\asymp\|\tilde f\|^2\|q'\|_{\omega_{\mathrm{FS}}}$ gives the central wedge estimate. Formula~\eqref{eq:jensen-circle} gives the circle mean. Finally let $L_H\ge1$ bound
$\sup_{\DD_4}|\nabla\log\|\tilde f\||$ uniformly, with $\log L_H=o(H)$.
Replace it by its running maximum and take
$\alpha_H=e^{-\sqrt H}/(4L_H)$. The segment estimate from zero
gives the inner bound. This later cutoff removes $o(H)$ of the
reference characteristic by Jensen; it is not the temporary
clipping at $L$ used to choose the marked center.

The logarithmic norms used to select cells below are measurable in
$F$. In the compact case they equal $G(0)-G$, and in the
logarithmic case they equal $-d^{-1}\log(|F(x)|/\|x\|^d)$ at
$[x]=q(z)$. Choices of phases of individual lifts do not enter the
selection.
\end{proof}

\subsection{Circle majorants and holomorphic right inverses}\label{subsec:circle-weight}

On the unit circle $|z|=1$, a common angular majorant
must control every retained lift pointwise while keeping mean
$1+o(1)$ after division by $H$. This preserves the leading
contribution of each lift column to the height. A supremum
on a larger disk would lose a fixed factor.

\begin{lemma}\label{lem:circle}
Let $u$ range over smooth subharmonic functions on $\DD_3$ with
$|u|\le C_{\mathrm g}$ there and $\int_{\DD_2}\ddc u\le C_{\mathrm g}$.
For $0<\epsilon<1/4$ there are smooth upper approximations
$v_\epsilon$ on the unit circle satisfying
\[
 v_\epsilon\ge u,\qquad
 0\le \frac{1}{2\pi}\int_0^{2\pi}
      (v_\epsilon-u)(e^{i\theta})\,d\theta \le C_{\mathrm g}\epsilon.
\]
For fixed $\epsilon$ all of these approximations belong to a
precompact family in the uniform norm.
\end{lemma}
\begin{proof}
Take the Poisson extension of $u|_{\partial\DD_{1+\epsilon}}$ and
restrict it to the unit circle to obtain $v_\epsilon\ge u$.
By the mean-value property and the Poisson--Jensen formula
\cite[Theorem~4.5.1]{RansfordPotential}, its mean excess is
\[
 \int_1^{1+\epsilon}(\ddc u)(\DD_t)\,\frac{dt}{t}
 \le C_{\mathrm g}\log(1+\epsilon)\le C_{\mathrm g}\epsilon.
\]
The extensions are bounded by $C_{\mathrm g}$ on $\DD_{1+\epsilon}$,
so harmonic normal-family compactness
\cite[Theorem~2.6]{AxlerBourdonRamey} gives precompactness on the unit circle.
\end{proof}

\begin{lemma}\label{lem:common-weight}
After restriction to compact subsets $E_H$ with
$-\log\zeta(E_H)=o(H)$, the lifts of Lemma~\ref{lem:gauge}, denoted here
by $\tilde f_{\mathrm{ref},F}$, admit a common smooth majorant $v_H$ on the unit circle such that
\begin{equation}\label{eq:weight}
 |v_H|\le C_{\mathrm g},\qquad
 \log\|\tilde f_{\mathrm{ref},F}(e^{i\theta})\|\le Hv_H(e^{i\theta}),\qquad
 \frac{1}{2\pi}\int_0^{2\pi}v_H(e^{i\theta})\,d\theta=1+o(1).
\end{equation}
In a low logarithmic stratum, the coordinates of $I_2(F)$ in the fixed Grassmann chart of
Lemma~\ref{lem:hilbert-reduction} can simultaneously be restricted to a cell whose diameter
tends to zero.
\end{lemma}
\begin{proof}
Apply Lemma~\ref{lem:circle} to $u_F=H^{-1}\log\|\tilde f_{\mathrm{ref},F}\|$.
The bound $5C_0+o(1)<C_{\mathrm g}$ for $u_F$ and the window's bound on
$\int_{\DD_2}\ddc u_F$ allow a finite uniform $\epsilon$-net of majorants.
Group parameters by the first net element $v_{\epsilon,j}$ within $\epsilon$ of
their majorant. On that cell, $v_{\epsilon,j}+\epsilon$ dominates $u_F$ and its
mean exceeds that of $u_F$ by at most $(C_{\mathrm g}+2)\epsilon$.
In the low stratum refine the partition by a mesh-$\epsilon$ grid of the
bounded Grassmann chart coordinates. Choose $\epsilon=\epsilon_H\downarrow0$
slowly enough that the log of the cell count is $o(H)$, and take a
compact subset of at least half the mass of a largest cell.
Then $v_H=v_{\epsilon_H,j}+\epsilon_H$ satisfies~\eqref{eq:weight}: the net centers inherit
$|v_{\epsilon_H,j}|\le5C_0+o(1)$, and Lemma~\ref{lem:gauge} gives the mean of $u_F$.
\end{proof}

The angular bound cannot rule out common zeros when the lift
coefficients vary. In the compact case we therefore record a
bilinear identity with a holomorphic dual: even an error less
than $1/2$ in the identity certifies that the polynomial tuple is
nonzero. In the complement the normalization $F(\tilde f)=1$
already provides such a test. This check is needed before coarea
selects the trial point.

\begin{lemma}\label{lem:certificate}
Suppose $\tilde f_{\mathrm{ref}}=(\tilde f_{\mathrm{ref},0},\ldots,\tilde f_{\mathrm{ref},n})$
is holomorphic on $\DD_4$ and
$e^{-C_{\mathrm g}H}\le\|\tilde f_{\mathrm{ref}}\|\le e^{C_{\mathrm g}H}$ there. On $\DD_3$ it has a
holomorphic dual $\mathbf c_{\mathrm{ref}}$ satisfying
\[
 \sum_{i=0}^n\tilde f_{\mathrm{ref},i}\mathbf c_{\mathrm{ref},i}=1,\qquad
 \sup_{\DD_3}\|\mathbf c_{\mathrm{ref}}\|\le e^{C_{\mathrm{dual}}H+o(H)},
\]
where one may take $C_{\mathrm{dual}}=5C_{\mathrm g}+1$, with fixed dimension factors included in
$o(H)$.
\end{lemma}
\begin{proof}
Apply the quantitative corona estimate
\cite[Theorems~A and~B, scalar-row case]{TrentCorona} to
$e^{-C_{\mathrm g}H}\tilde f_{\mathrm{ref}}(4z)$ on $\DD_1$. Its norm lies
between $\epsilon=e^{-2C_{\mathrm g}H-1}$ and $1$. The estimate gives a
holomorphic right inverse of norm
$O(\epsilon^{-2}\log(\epsilon^{-2}))$. Scaling back gives the
stated identity and $\|\mathbf c_{\mathrm{ref}}\|=O((1+H)e^{3C_{\mathrm g}H})$ on $\DD_3$.
\end{proof}

\section{The residual graph and its tangent directions}\label{sec:graph-selection}

The normalized lifts of Section~\ref{sec:disk-preparation} now
supply reference points on a polynomial residual graph.
Subsection~\ref{subsec:coarea} selects a graph point where many
equation directions have controlled tangent lifts;
Subsection~\ref{subsec:coefficient-graph} verifies the required
weight in nearby fibers using Taylor truncation.

\subsection{The coarea estimate}\label{subsec:coarea}

Coarea compares two volume estimates: a weighted lower bound on each
nearby fiber and a degree bound on the whole graph. Write
$\kappa_{2k}=\pi^k/k!$ for the volume of the Euclidean unit ball in $\CC^k$.

\begin{lemma}\label{lem:subvariety-vol}
Let $Y\subset\CC^b$ be a smooth closed affine algebraic variety of pure complex
dimension $k\ge 1$, and let $D_Y$ be the degree of its closure in $\PP^b$. For every
Euclidean ball $B(x,r)\subset\CC^b$,
\[
 \operatorname{vol}_{2k}(Y\cap B(x,r)) \le D_Y\,\kappa_{2k}r^{2k}.
\]
If $x\in Y$ and $w\ge 0$ is continuous and plurisubharmonic on $Y\cap B(x,r)$, then
\[
 \int_{Y\cap B(x,r)} w\,d\operatorname{vol}_{2k} \ge \kappa_{2k}r^{2k}w(x).
\]
\end{lemma}

\begin{proof}
On the minimal submanifold $Y$, a plurisubharmonic function is
subharmonic. The extrinsic-ball mean-value inequality gives the lower
bound, also for continuous weights by its distributional form
\cite[Corollary~2.4]{ColdingMinicozzi}. The normalized volume
$\operatorname{vol}_{2k}(Y\cap B(x,r))/(\kappa_{2k}r^{2k})$
is nondecreasing \cite[Corollary~2.2]{ColdingMinicozzi}, and its
limit at infinity is $D_Y$ by \cite[Corollary~3.7]{SampaioDaSilva}
applied to $Y-x$. This gives the upper bound.
\end{proof}

We move the equation parameter without changing the equation used
to test the reference lift. Write $F_{\mathrm{par}}\in V_d$ for the parameter and
$\widetilde F=F_{\mathrm{par}}-e^{-\Gamma}b_0$ for the equation tested, where $b_0\in V_d$
and $\Gamma\ge0$. Replacing $(F_{\mathrm{par}},b_0)$ by $(F_{\mathrm{par}}+b,b_0+e^\Gamma b)$
leaves $\widetilde F$ unchanged.

Keep $\zeta,\mathcal F,\delta$ from~\eqref{eq:zeta-frostman}, with
$(n,d)$ fixed and $H\to\infty$. Let $\mathbf v\in\CC^p$ collect
the free coefficients of the polynomial lift $\tilde f$ and of the
auxiliary data. The entries of the polynomial map
\[
 \mathcal R_H=(\mathcal R_{H,1},\ldots,\mathcal R_{H,q}):
 V_d\times\CC^p\longrightarrow\CC^q
\]
are the Taylor coefficients of orders $0,\ldots,k_H$ of the
residuals in~\eqref{eq:outputs}. The residual $\widetilde F(\tilde f)-c$
tests whether the disk lies in $X_{\widetilde F}$ ($c=0$) or whether its
lift is normalized by $\widetilde F(\tilde f)=1$ in the complement ($c=1$).
The auxiliary residual tests the dual identity
$\sum_j\tilde f_j\mathbf c_{H,j}=1$ in the compact case, or the
equations of the selected quadrics $G_\ell(\tau)$ in the low
logarithmic stratum, where $\tau$ is their chart parameter.
The graph records these coefficients as output coordinates
$\mathbf y$; it does not set them to zero:
\[
 \mathcal G=\{(F_{\mathrm{par}},b_0,\mathbf v,\mathbf y):
            \mathbf y=\mathcal R_H(F_{\mathrm{par}}-e^{-\Gamma}b_0,\mathbf v)\}
 \subset V_d\times V_d\times\CC^p\times\CC^q.
\]
The projection
\[
 \pi:\mathcal G\longrightarrow V_d,\qquad (F_{\mathrm{par}},b_0,\mathbf v,\mathbf y)\longmapsto F_{\mathrm{par}}
\]
is the coordinate projection in the free variables $(F_{\mathrm{par}},b_0,\mathbf v)$.
Thus the graph and its fibers are smooth, with
\[
 m_{\rm fib}=\dim_{\CC}\pi^{-1}(F_{\mathrm{par}})=N_d+p,\qquad
 N_{\mathcal G}=\dim_{\CC}\mathcal G=2N_d+p=N_d+m_{\rm fib}.
\]

Use the orthogonal Hermitian metric with $H^{-1}\|\cdot\|$ on
$F_{\mathrm{par}}$, the unscaled norm on $b_0$, and the chosen norms on $\mathbf v,\mathbf y$.
Let $B(0,1)$ be the ambient unit ball and set
$\mathcal D=\mathcal G\cap B(0,1)$. The projection $\pi$ is
contractive for the scaled target norm. Write $dV_{\mathcal G}$, $dV_{F_{\mathrm{par}}}$ and
$dV_{\mathrm{coeff}}$ for the induced graph, fiber and scaled target
volumes. Affine B\'ezout gives
\[
 \deg\mathcal G\le\prod_{i=1}^q\max(1,\deg\mathcal R_{H,i}),
\]
and complex linear coordinate changes preserve this degree.

For $F\in E_H\subset\mathcal F$, choose $\mathbf v_{\mathrm{ref}}(F)\in\CC^p$
and write $\rho_{\mathrm{tube},H}=e^{-\Gamma}/H$. The sheared reference points are
\[
 s_H(F,b)=\bigl(F+b,e^\Gamma b,\mathbf v_{\mathrm{ref}}(F),
                    \mathcal R_H(F,\mathbf v_{\mathrm{ref}}(F))\bigr)\in\mathcal G,
 \qquad F\in E_H,\quad b\in V_d,\quad\|b\|\le \rho_{\mathrm{tube},H}.
\]
Here $b$ is a finite displacement in the target, with
$\|e^\Gamma b\|\le H^{-1}$.

\begin{lemma}\label{lem:coarea}
Assume $N_{\mathcal G}=O_{n,d}(H)$ and $-\log\zeta(E_H)=o(H)$.
Let $\Psi\ge0$ be continuous and plurisubharmonic near
$\mathcal G\cap\overline{B(0,1)}$, with
\[
 \sup_{\mathcal G\cap B(0,1)}\Psi\le e^{o(H)},\qquad
 \|s_H(F,b)\|=o(1),\qquad
 \Psi(s_H(F,b))\ge e^{-o(H)},
\]
uniformly for $F\in E_H$ and $\|b\|\le \rho_{\mathrm{tube},H}$.
Then some $\xi\in\mathcal G\cap B(0,1)$ satisfies $\Psi(\xi)>0$ and
$\operatorname{dist}(\pi(\xi),E_H)\le \rho_{\mathrm{tube},H}$ in the unscaled coefficient norm.
The singular values $\sigma_1\le\cdots\le\sigma_{N_d}\le1$ of $d\pi(\xi)$ satisfy
\begin{equation}\label{eq:coarea-sv}
 \sum_{i=1}^{N_d}\log\sigma_i^{-1}
 \le\tfrac12\log\deg\mathcal G+\tfrac12\delta\Gamma+o(H).
\end{equation}
\end{lemma}

\begin{proof}
Let $\mathcal U$ be the open $\rho_{\mathrm{tube},H}$-neighborhood of $E_H$ in the
unscaled norm. Use unscaled balls $B(F_{\mathrm{par}},\rho_{\mathrm{tube},H})$ and scaled target volume.
Fubini and~\eqref{eq:zeta-frostman} give
\[
 \zeta(E_H)\kappa_{2N_d}(\rho_{\mathrm{tube},H}/H)^{2N_d}
 =\int_{\mathcal U}\zeta(E_H\cap B(F_{\mathrm{par}},\rho_{\mathrm{tube},H}))\,dV_{\mathrm{coeff}}(F_{\mathrm{par}})
 \le C_\zeta \rho_{\mathrm{tube},H}^{2N_d-\delta}\operatorname{Vol}(\mathcal U).
\]
Hence $\operatorname{Vol}(\mathcal U)\ge e^{-\delta\Gamma-o(H)}$.
For $F_{\mathrm{par}}\in\mathcal U$ take the reference $s_H(F_*,F_{\mathrm{par}}-F_*)$ with
$F_*\in E_H$ within tube distance. Its weight is at least $e^{-o(H)}$
and its norm is at most $\varepsilon_{\mathrm{ref},H}=o(1)$.
The ambient ball of radius $1-\varepsilon_{\mathrm{ref},H}$ centered
there lies in $B(0,1)$. Apply the weighted mean-value bound of
Lemma~\ref{lem:subvariety-vol} on the fiber. Its Euclidean comparison
factor is
$(1-\varepsilon_{\mathrm{ref},H})^{2m_{\rm fib}}=e^{-o(H)}$,
since $m_{\rm fib}=O_{n,d}(H)$. The degree bound in the same lemma
gives the second inequality below:
\[
 \int_{\mathcal D\cap\pi^{-1}(F_{\mathrm{par}})}\Psi\,dV_{F_{\mathrm{par}}} \ge e^{-o(H)}\kappa_{2m_{\rm fib}},
 \qquad
 \int_{\mathcal D}\Psi\,dV_{\mathcal G} \le e^{o(H)}\deg\mathcal G\cdot\kappa_{2N_{\mathcal G}}.
\]
In Federer's coarea formula~\cite[Theorem~3.1]{FedererCurvature},
the real Jacobian here is $\prod_i\sigma_i^2$, since each complex
singular value scales two real directions. Integrating the fiber
bound over $\mathcal U$ gives
\[
 \int_{\mathcal D\cap\pi^{-1}(\mathcal U)}
       \Psi\prod_i\sigma_i^2\,dV_{\mathcal G}
 \ge e^{-\delta\Gamma-o(H)}\kappa_{2m_{\rm fib}}.
\]
Averaging with weight $\Psi\,dV_{\mathcal G}$ and using the upper bound for
$\int_{\mathcal D}\Psi\,dV_{\mathcal G}$ yields
$\xi\in\mathcal D\cap\pi^{-1}(\mathcal U)$ with $\Psi(\xi)>0$ and
\[
 \prod_i\sigma_i(\xi)^2\ge
 e^{-\delta\Gamma-o(H)}(\deg\mathcal G)^{-1}
 \frac{\kappa_{2m_{\rm fib}}}{\kappa_{2N_{\mathcal G}}}.
\]
The logarithm of the volume ratio is $O_{N_d}(\log N_{\mathcal G})=o(H)$
because $N_{\mathcal G}-m_{\rm fib}=N_d$ is fixed. Taking
$-\frac12\log$ gives~\eqref{eq:coarea-sv}.
\end{proof}

Now let $b$ be a tangent label in the target (not a displacement
of a reference point), in a span of target singular vectors of
$d\pi_\xi$ with least singular value $\sigma$. Its unique
least-norm lift $\widehat b$ is orthogonal to $\ker d\pi_\xi$.
On that span the inverse has norm at most $\sigma^{-1}$ for the
scaled target metric, which gives $H^{-1}$ for unscaled labels.
The shear and tube bounds give the estimate on the actual equation:
\begin{equation}\label{eq:coarea-lift-limit}
 \|\widehat b\|\le H^{-1}\sigma^{-1}\|b\|,\qquad
 \operatorname{dist}(\widetilde F,\mathcal F)\le e^{-\Gamma}+\rho_{\mathrm{tube},H}.
\end{equation}
If $\Gamma\to\infty$, the actual equations have a convergent
subsequence and all their limits belong to the compact set $\mathcal F$.

\subsection{The polynomial residual map}\label{subsec:coefficient-graph}

We now specify the residual map $\mathcal R_H$. Taylor truncation
supplies the lift at a reference point; the lift coefficients are
free elsewhere on the graph. The retained graph tangents have exponent at
most $\lambda$. Without auxiliary quadrics use $\lambda=1$ and
$\Gamma=10H$; in a low logarithmic stratum use $\lambda=n/(4r)$ and
$\Gamma=2\lambda H$.
With $C_{\mathrm{Tay}}$ chosen in the order specified in
Subsection~\ref{subsec:parameter-families}, set
\[
 k_H=\lceil C_{\mathrm{Tay}}(d+\lambda+1)H\rceil,\qquad
 \widetilde F=F_{\mathrm{par}}-e^{-\Gamma}b_0 .
\]
The factor $e^{-\Gamma}$ makes the shear error along retained
tangents negligible, at coarea cost $\delta\Gamma/2$.
Besides the independent $F_{\mathrm{par}}$ and $b_0$, the free coefficient block
$\mathbf v$ lies in
\[
 \begin{cases}
 (\CC[z]_{\le k_H})^{n+1}\times(\CC[z]_{\le k_H})^{n+1},
     &\text{compact case},\\
 (\CC[z]_{\le k_H})^{n+1},
     &\text{logarithmic case without quadrics},\\
 (\CC[z]_{\le k_H})^{n+1}\times\operatorname{Hom}_{\CC}(L_0,L_1),
     &\text{low logarithmic stratum}.
 \end{cases}
\]
The polynomial tuples are $\tilde f$, and also $\mathbf c_H$ in the compact case. In the low logarithmic
case, $V_2=L_0\oplus L_1$ is the fixed decomposition for the Grassmann chart chosen in
Lemma~\ref{lem:hilbert-reduction}, with $\dim L_0=\dim V_2-h$ and $\dim L_1=h$.
The last block gives all chart coordinates of $I_2$, centered at the cell retained in
Lemma~\ref{lem:common-weight}; its dimension is $h(\dim V_2-h)$.
Write $\tau\in\operatorname{Hom}_{\CC}(L_0,L_1)$ for this variable
chart coordinate and set
$G_\ell(\tau)=G_\ell^{(0)}+\tau(G_\ell^{(0)})$.
At a reference point, $\tau=\tau_F$. Monomial and chart bases
identify these free coefficient spaces with the $\CC^p$ used above.
At the reference point indexed by $F\in E_H$, take $(F_{\mathrm{par}},b_0)=(F,0)$ and set
$\tilde f=\operatorname{Tay}_{\le k_H}(\tilde f_{\mathrm{ref}})$, the Taylor polynomial at zero. In the compact case, let $\mathbf c_H$ be the Taylor truncation of
$\mathbf c_{\mathrm{ref}}$ from Lemma~\ref{lem:certificate}; in a low logarithmic stratum, use the quadratic chart
coordinates of $I_2(F)$.
Use as outputs the coefficients of orders $0,\ldots,k_H$ of
\begin{equation}\label{eq:outputs}
 \widetilde F(\tilde f)-c,\quad G_\ell(\tau)(\tilde f)\quad(1\le \ell\le n+1,\ \text{low logarithmic stratum}),\quad
 \sum \tilde f_j\mathbf c_{H,j}-1\quad(\text{compact case}),
\end{equation}
where $c=0$ in the compact case and $c=1$ in the complement.
The recorded coefficients vanish at reference points because Taylor
truncation preserves the applicable identities modulo $z^{k_H+1}$. They
form $\mathcal R_H:V_d\times\CC^p\to\CC^q$, with $q/(k_H+1)$ equal to
$2$ in the compact case, $1$ in the logarithmic case without quadrics,
and $n+2$ in the low logarithmic stratum. Their degrees in the free
variables are at most $d+1$, $3$, and $2$ for the respective
expressions in~\eqref{eq:outputs}. The output norm controls the
recorded coefficients; Lemma~\ref{lem:graph-residual} also bounds the
unrecorded tail.

Set $w_H(e^{it})=\exp(-H v_H(e^{it}))$ and use normalized circle norms
\[
 \|g\|_{\partial\DD_r}^2
 =\frac1{2\pi}\int_0^{2\pi}\|g(re^{i\theta})\|^2\,d\theta.
\]
On the coefficients of the lift use the quadratic form
\begin{equation}\label{eq:metric}
 \|w_H \tilde f\|_{\partial \DD_1}^2+\|w_H \tilde f'\|_{\partial \DD_1}^2+\|\tilde f\|_{\partial \DD_{\alpha_H}}^2
          +e^{-12C_{\mathrm g}H}\|\tilde f\|_{\partial \DD_2}^2 .
\end{equation}
The boundary subscripts specify the circles for the normalized
$L^2$ norms. The last term is the square of the scaled outer norm
$e^{-6C_{\mathrm g}H}\|\tilde f\|_{\partial\DD_2}$; this scaling absorbs
the exponential bounds for both the reference lift and the dual
coefficients. Use
$e^{-12C_{\mathrm g}H}\|\mathbf c_H\|_{\partial\DD_2}^2$
on the dual coefficients. These forms are ordinary positive Hermitian forms on the
finite-dimensional coefficient blocks. In particular they can be taken
to Euclidean norms by linear coordinate changes. No polynomial outputs
are needed to impose them.

For a reference point all four terms in \eqref{eq:metric} are $\exp(o(H))$ or smaller by
Lemma~\ref{lem:gauge} and \eqref{eq:weight}. Indeed Taylor truncation of the reference lift, bounded by
$\exp(C_{\mathrm g}H)$ on a circle of radius $>2$ has error $\ll\exp(C_{\mathrm g}H)\theta_0^{k_H}$, with some absolute
$\theta_0<1$, on $\overline{\DD_2}$ and with its first derivative on $\overline{\DD_1}$. Choosing
$C_{\mathrm{Tay}}$ large makes this error harmless even after multiplication by $\sup w_H\le e^{C_{\mathrm g}H}$.
For the dual, Cauchy's estimate on any fixed circle of radius between
$2$ and $3$ bounds its truncation on $\partial\DD_2$ by
$e^{C_{\mathrm{dual}}H+o(H)}$, which the factor $e^{-6C_{\mathrm g}H}$ absorbs.
Multiply the coefficient norms by a common $e^{-o(H)}$ so the reference coefficient vectors lie
in a ball of radius $o(1)$. Give $F_{\mathrm{par}}$ the norm $H^{-1}\|\cdot\|$ and leave $b_0$ unscaled. Scale
the quadratic coordinates about the center of the retained grid cell by $\epsilon_H^{-1/2}$.
Their reference values have scaled norm $O_{n,d}(\sqrt{\epsilon_H})$. Throughout the unit
ball their unscaled distance from the cell center is at most $\sqrt{\epsilon_H}$. Multiply each output coefficient by $\exp(C_{\mathrm{out}}(d+\lambda+1)H)$,
where $C_{\mathrm{out}}$ is a sufficiently large absolute constant. The resulting graph $\mathcal G$ is smooth
and closed in a Euclidean space.

\begin{lemma}\label{lem:graph-residual}
With the constants chosen in Subsection~\ref{subsec:parameter-families},
at every point of the closed unit graph ball each residual $R$ in
\eqref{eq:outputs} satisfies
\begin{equation}\label{eq:res}
 |R|+|R'|+|\dot R|\le e^{-C_{\mathrm{res}}(d+\lambda+1)H}
 \qquad(|z|\le1).
\end{equation}
For $R'$, differentiate in $z$ with the graph point fixed.
For $\dot R$, hold $z$ fixed and differentiate along a tangent vector at
that graph point of norm at most $e^{aH}$ in the graph metric, with
$0\le a\le\lambda$. The bound for $|R|$ alone also holds on a fixed
collar of the unit circle. For the dual certificate, an error below $1/2$ suffices.
\end{lemma}
\begin{proof}
To bound the Taylor tail, Cauchy--Schwarz on $|z|=2$ in~\eqref{eq:metric} gives
\[
 \sup_{\DD_{3/2}}(\|\tilde f\|+\|\mathbf c_H\|+\|\tilde f'\|)
 \le e^{6C_{\mathrm g}H+o(H)}\le e^{7C_{\mathrm g}H},
\]
omitting the dual term in the logarithmic case. A tangent of norm
at most $e^{aH}$ contributes one factor $e^{aH}$ to a differentiated
product. In the unit ball, $\|\widetilde F\|=O(H+1)$,
$\|\dot{\widetilde F}\|\le(H+e^{-\Gamma})e^{aH}$, and the quadratic chart
differentials have norm $O_{n,d}(e^{aH})$. Thus on $|z|=3/2$ the
logarithmic supremum of the residuals and their tangent derivatives
is at most $(7C_{\mathrm g}(d+1)+\lambda)H+o(H)$ for fixed $n,d,\mathcal F$.
Cauchy's formula bounds the tail on $|z|\le1$ by the outer-circle supremum
times $O((k_H+1)(2/3)^{k_H})$, allowing one source derivative.

Through order $k_H$ the output norm bounds both the coefficients and
their tangent derivatives; a source derivative multiplies the $j$th
coefficient by $j$. This gives the bound
\[
          O((k_H+1)^2)e^{-C_{\mathrm{out}}(d+\lambda+1)H+\lambda H}.
\]
The choices of $C_{\mathrm{Tay}}$ and then $C_{\mathrm{out}}$ make the
two bounds smaller than the required tolerance. On the collar without
differentiation the tail ratio is $1.05/1.5$ and the output weight
absorbs $1.05^{k_H}$. These leading constants use only the fixed radii
and the absolute doubling constant.
\end{proof}

In the compact case the certificate now gives $\|\tilde f\|\ge (2\|\mathbf c_H\|)^{-1}\ge e^{-7C_{\mathrm g}H}$ on
$\overline{\DD_1}$. In the logarithmic case $|\widetilde F(\tilde f)-1|<1/2$ gives a lower bound for $\|\tilde f\|$ on
this disk. Thus each point of the unit graph ball determines a holomorphic disk
$\DD_1\to\PP^n$, $z\mapsto[\tilde f(z)]$; in the logarithmic case it takes values in $U_{\widetilde F}$.
At points over the tube used below $\|\widetilde F\|=O_{\mathcal F}(1)$, so the logarithmic lower
bound is a fixed positive constant there. In particular $(\tilde f,1)$ and $\tilde f$ have comparable
norms at selected logarithmic points.

\begin{lemma}\label{lem:graph-weight}
There is a positive $b_H=o(H)$ such that the graph weight
\begin{equation}\label{eq:psh}
 \Psi=\max\!\left\{
  \exp\!\left(\frac{1}{2\pi}\int_0^{2\pi}
            \log\|\tilde f(e^{i\theta})\|\,d\theta-H\right)\,
  \|\tilde f(0)\|\,\|\tilde f(0)\wedge\tilde f'(0)\|-e^{-b_H},\,0\right\}
\end{equation}
is continuous, nonnegative and plurisubharmonic on a neighborhood of
the closed unit graph ball, with $\sup_{\mathcal G\cap B(0,1)}\Psi\le e^{o(H)}$, and
$\Psi\ge e^{-b_H}$ at every reference point and at its
sheared copies over distances at most $e^{-\Gamma}/H$.
At a point of the unit graph ball where $\Psi>0$, the lift is primitive on $\overline{\DD_1}$,
\[
 |\log\|\tilde f(0)\||+|\log\|\tilde f(0)\wedge \tilde f'(0)\||=o(H),
\]
and
\begin{equation}\label{eq:twoJ}
 \mathcal J_{[\tilde f]}(1)=H+o(H),\qquad
 0\le \mathcal J_{[\tilde f]}(\alpha_H)
 \le\log\|\tilde f\|_{\partial \DD_{\alpha_H}}-\log\|\tilde f(0)\|=o(H).
\end{equation}
\end{lemma}
\begin{proof}
At the reference points Lemma~\ref{lem:gauge} gives the circle mean
$H+o(H)$ and both central logarithms $o(H)$ for the original lift.
Taylor truncation preserves the central first jet and changes the
circle values by an exponentially small relative error. Hence the
product in~\eqref{eq:psh} is $e^{o(H)}$ at the references, and we can
choose $b_H=o(H)$ with $\Psi\ge e^{-b_H}$ there. The compensated
displacement leaves $\widetilde F$ and the lift unchanged, so the bound holds
at the sheared copies.

By Lemma~\ref{lem:graph-residual}, $\tilde f$ stays nonzero throughout
the closed disk on a neighborhood of the closed unit graph ball.
The circle mean of $\log\|\tilde f\|$ is plurisubharmonic there.
The product in~\eqref{eq:psh} is continuous and plurisubharmonic:
it is the exponential of the sum of this mean minus $H$ and the
two central log norms, with value zero where the wedge vanishes.
Subtracting $e^{-b_H}$ and taking the maximum with zero preserve
both properties.

On the unit ball, Jensen's inequality and \eqref{eq:metric} give
\[
 \begin{aligned}
 \frac{1}{2\pi}\int_0^{2\pi}\log\|\tilde f(e^{i\theta})\|\,d\theta
 &\le \frac{H}{2\pi}\int_0^{2\pi}v_H(e^{i\theta})\,d\theta
       +\log\|w_H\tilde f\|_{\partial \DD_1}\\
 &\le H+o(H).
 \end{aligned}
\]
The inner-circle norm gives $\|\tilde f(0)\|\le e^{o(H)}$ and, by Cauchy's
formula, $\|\tilde f'(0)\|\le\alpha_H^{-1}e^{o(H)}=e^{o(H)}$.
The logarithms of the three factors in \eqref{eq:psh} are thus bounded above by $o(H)$,
which gives $\sup\Psi\le e^{o(H)}$. Where $\Psi>0$, their sum exceeds $-b_H$.
Each logarithm is therefore at least $-o(H)$. The last two factors give the central
estimates, and formula~\eqref{eq:jensen-circle} gives \eqref{eq:twoJ}.
\end{proof}

The inner-circle term is needed for the second estimate in \eqref{eq:twoJ}: controlling only
$\tilde f(0)$ and $\tilde f'(0)$ would allow a quadratic term of size $e^Hz^2$ to carry characteristic inside
a fixed circle.

Pass to Euclidean coordinates by linear isometries of the
Hermitian block norms; degree and contractivity are unchanged.
We have $N_{\mathcal G}=O_{n,d}(H)$. The reference bounds and
$\|e^\Gamma b\|\le H^{-1}$ give $\|s_H(F,b)\|=o(1)$.
Apply Lemma~\ref{lem:coarea} with $\Psi$ to select $p_H$.
At this same point, $\Psi(p_H)>0$ gives the characteristic and
center bounds of Lemma~\ref{lem:graph-weight}, and
\eqref{eq:coarea-sv} bounds the number of discarded directions.
The inner characteristic in~\eqref{eq:twoJ} accounts for only
$o(1)$ of the normalized first-factor mass in~\eqref{eq:current}.

B\'ezout applied to the graph equations gives the explicit bound
\begin{equation}\label{eq:degree}
 \log\deg\mathcal G
 \le (k_H+1)\bigl[\log(d+1)+\mathbf1_X\log2+
                    \mathbf1_{\mathrm{low}}\,(n+1)\log3\bigr].
\end{equation}
Here $\mathbf1_X$ and $\mathbf1_{\mathrm{low}}$ indicate the compact case and the low
logarithmic stratum, respectively. In particular, the dual variables cost only $k_H+1$
quadratic equations.
At $p_H$, write $\sigma_i$ for the singular values of $d\pi_{p_H}$,
in increasing order, and put $a_i=H^{-1}\log\sigma_i^{-1}$.
For $a\in[0,\lambda]$, retain the span of the target singular
directions with $a_i\le a$. For a unit vector $b$ in this span
(measured in the unscaled coefficient norm), let $\widehat b$ be
the least-norm tangent vector to the graph at $p_H$ satisfying
$d\pi_{p_H}(\widehat b)=b$. By~\eqref{eq:coarea-lift-limit},
$\|\widehat b\|\le H^{-1}e^{aH}$ in the graph norm.
A dot denotes differentiation along $\widehat b$, so
$\dot F_{\mathrm{par}}=b$ and $A_b=\dot{\tilde f}$; we continue to use $\tilde f'$
for the source derivative.

Without auxiliary quadrics, $\delta=O(d)$ and
\begin{equation}\label{eq:unrestricted-budget}
 \sum_i a_i\le C_a d\log(d+2)+o(1)
\end{equation}
for an absolute $C_a$. Thus, for $0<\beta\le1$, discarding at most
\[
 R_\beta=\lceil 2C_a d\log(d+2)/\beta\rceil
\]
directions leaves a coefficient space $B_H\subset V_d$ of
codimension at most $R_\beta$. For each unit vector $b\in B_H$,
the column $A_b$ has weighted circle norm at most
$e^{\beta H+o(H)}$. In the compact case take
$\beta=1/40$ and $R_d=\lceil C_Rd\log(d+2)\rceil$, with $C_R>80C_a$.

For the high-degree comparison we use \(\beta=1\) and the more precise
bound
\begin{equation}\label{eq:sharp-unrestricted-budget}
 R_*(d)=\left\lceil \frac{C_{\mathrm{Tay}}}{2}(d+2)
                    \log\bigl(2(d+1)\bigr)+15d\right\rceil .
\end{equation}
Indeed \(k_H=C_{\mathrm{Tay}}(d+2)H+O(1)\), \(\Gamma=10H\), and
\(\delta<3d\) by \eqref{eq:zeta-frostman}. By \eqref{eq:coarea-sv}
and \eqref{eq:degree},
\(\sum_i a_i\) is at most the quantity inside the ceiling plus \(o(1)\).
Each discarded direction has \(a_i>1\). Since \(d\) is fixed and the
number discarded is an integer, this number is at most \(R_*(d)\)
for sufficiently large \(H\).

For the nested logarithmic row, $d\le3n$ and $\delta<4n$, so the same sum is
$O(n\log(n+2))$. For $2\le j\le n$, denote the nested coefficient spaces obtained by
deleting the first $(j-1)R$ directions by $B_{j,H}$. Then
\begin{equation}\label{eq:high}
 \codim B_{j,H}\le(j-1)R,\qquad
 \sum_{j=2}^n a_{(j-1)R+1}\le R^{-1}\sum_i a_i<1/40
\end{equation}
after increasing the absolute $C_R$. For large $n$, $(n-1)R<N_d=\binom{n+d}{n}$, so all
the subspaces $B_{j,H}$ have positive dimension.

In a low logarithmic stratum, $k_H=O(nH)$ and the quadratic outputs give
$\log\deg\mathcal G=O(n^2H)$. Since $\Gamma=2\lambda H$, the number of exponents
exceeding $\lambda=n/(4r)$ is
\begin{equation}\label{eq:low-budget}
 O(n^2/\lambda+\delta)=O(nr+n).
\end{equation}
This includes the full range $\delta<4n$ required for the residual estimate.

\begin{lemma}\label{lem:graph-tangent-lifts}
At the selected point $p_H$, let $\widehat b$ be the least-norm
tangent lift of $b$ through $d\pi_{p_H}$. Write $A_b$ for the derivative
of the lift coordinate $\tilde f$ along $\widehat b$.
The map $b\mapsto A_b$ is linear. If $b$ is a unit vector in
the span of the target singular directions with $a_i\le a\le\lambda$,
then the weighted circle norm of $A_b$ is at most
$e^{aH+o(H)}$, and the actual equation variation is
$\dot{\widetilde F}=b-e^{-\Gamma}\dot b_0=b+o(1)$.
After passage to a subsequence, the actual equations $F_H=\widetilde F(p_H)$ converge to $F\in\mathcal F$, and the
corresponding reference equations in $E_H$ converge to the same $F$.
In a low logarithmic stratum the selected quadratic chart converges
to the chart of $I_2(F)$.
\end{lemma}
\begin{proof}
The right inverse is linear on the entire target, so its
restrictions agree on the singular subspaces above. By~\eqref{eq:metric}
the circle norms of the lift component cost only another
$e^{o(H)}$ beyond the lift norm. Also $\dot F_{\mathrm{par}}=b$ and
$\|\dot b_0\|\le e^{aH}$; differentiating the shear formula gives
$\dot{\widetilde F}-b=-e^{-\Gamma}\dot b_0=o(1)$ since $a\le\lambda$.

The actual and reference equations are within
$\rho_{\mathrm{tube},H}+e^{-\Gamma}$ of one another by~\eqref{eq:coarea-lift-limit}
and the reference tube construction. Compactness gives a shared
subsequential limit. In the low stratum both chart tuples are
within $O_{n,d}(\sqrt{\epsilon_H})$ of the cell center, and the
reference tuple tends to the chart of $I_2(F)$ by continuity
on $\mathcal F$.
\end{proof}

\section{Joint currents and their height bounds}\label{sec:analytic-currents}

At the graph point selected in Section~\ref{sec:graph-selection},
we form determinant coordinates that retain the evaluation relation
and satisfy a height bound, then pass them and the spatial disk to
the same current limit. The same limiting argument applies to
three constructions, using one coefficient space, a logarithmic
flag, and auxiliary quadrics, respectively.

\subsection{Normal evaluation and joint current limits}\label{subsec:current-limits}

At the selected graph point $p_H$, let $F_H=\widetilde F(p_H)$ be the actual
equation and $\tilde f$ the polynomial lift. We write
$x_H(z)=[\tilde f(z)]$ for the selected polynomial disk
$x_H:\DD_1\to\PP^n$ and retain $f_{F,H}$ for the reference disk.
The lift has no common zero by Lemma~\ref{lem:graph-residual}.
Lemma~\ref{lem:graph-tangent-lifts} gives $F_H\to F$ along a subsequence
and supplies the polynomial column $A_b$ for the equation direction $b$.

For the selected disk, let $P=\tilde f$ and $\Phi=F_H$ in the
compact case. For the logarithmic residual $F_H(\tilde f)-1$, let
$P=(\tilde f,1)$ and $\Phi(u,s)=F_H(u)-s^d$, extending $A_b$ by
zero in the last coordinate. At each source point $z$, let
$E(z)=\operatorname{span}_{\CC}\{P(z),P'(z)\}$, with the prime
denoting differentiation in $z$. We project $A_b(z)$ orthogonally
onto $E(z)^\perp$ to remove the radial and source tangent
components. The differentiated residual controls the error
introduced by this pointwise projection. The projection is used
only for the normal estimate: the determinant coordinates below
are formed from the original polynomial columns.

The weighted circle norms of $\tilde f,\tilde f'$ are at most $e^{o(H)}$.
For a unit coefficient direction whose tangent lift has exponent
at most $a$, the corresponding $A_b$ has weighted norm at most
$e^{aH+o(H)}$.

Let $\alpha_H$ be the inner cutoff from Lemma~\ref{lem:gauge}.
For a measurable set $\mathcal E\subset\DD_1$, let
$\mathsf A_H(\mathcal E)$ be its \emph{Jensen-weighted spatial area}:
\[
 \mathsf A_H(\mathcal E)
 =\int_{\alpha_H}^1\left(\int_{\DD_t\cap\mathcal E}
                       x_H^*\omega_{\mathrm{FS}}\right)\,\frac{dt}{t}
 =\int_{\mathcal E}\log\frac1{\max\{\alpha_H,|z|\}}\,
                       x_H^*\omega_{\mathrm{FS}}.
\]

The expansion in $P$ and $P'$ may require large coefficients when
the component of $P'$ perpendicular to $P$ is small relative to
$\|P\|$. The same ratio bounds the Fubini--Study speed up to a fixed
constant. The proof below discards only a set of Jensen-weighted
area $o(H)$, which contributes no mass to the limiting spatial trace.

For $\xi=[u]\in\PP^n$ and $B\subset V_d$, write
$\ev_{B,\xi}(b)=b(u)$ for $b\in B$, using a nonzero homogeneous
representative $u$. Changing $u$ rescales the functional. Its wedge
equations are therefore well defined, even if the functional vanishes.
At the generic point of a carrier, the corresponding function-field
evaluation is denoted by $\ev_B$, as in Section~\ref{sec:algebraic-heights}.

\begin{lemma}\label{lem:normal-identity}
Let $\ev_H^{\mathrm{nor}}$ denote evaluation at $\tilde f$,
divided by $\|\tilde f\|^d$. Outside a set of Jensen-weighted
area $o(H)$, uniformly for unit labels $b$ in the retained span
with exponents at most $\lambda$, we have
\begin{equation}\label{eq:normal}
 \ev_H^{\mathrm{nor}}(b):=\frac{b(\tilde f)}{\|\tilde f\|^d}
 =-\frac{d\Phi_P(A_b^\perp)}{\|\tilde f\|^d}+o(1),
 \qquad A_b^\perp=\proj_{E^\perp}A_b.
\end{equation}
The covector $-d\Phi_P/\|\tilde f\|^{d-1}$ has bounded norm. The same normal identity
holds for each auxiliary quadric, with its coefficient variation included.
\end{lemma}
\begin{proof}
Set $s=\|\proj_{P^\perp}P'\|/\|P\|$. The Fubini--Study speed is at
most $C_{n,d,\mathcal F}s$; for $(\tilde f,1)$ this uses the fixed lower bound for $\|\tilde f\|$.
Hence $s<e^{-\sqrt H}$ carries weighted area $O_{n,d,\mathcal F}(e^{-2\sqrt
H})$.

On its complement write $A_b=A_b^\perp+\gamma_0P+\gamma_1P'$.
Orthogonalizing $P'$ against $P$ and using the lower bound for
$\|\tilde f\|$ from Lemma~\ref{lem:graph-residual}, together with the outer
coefficient bounds, gives
\[
 |\gamma_0|+|\gamma_1|\le e^{(28C_{\mathrm g}+\lambda)H+o(H)}.
\]
Write $R_\Phi=\Phi(P)$ for the value at $p_H$ of the graph residual
$\widetilde F(\tilde f)-c$. A prime differentiates in the source coordinate $z$.
A dot differentiates the graph residual along $\widehat b$ before
evaluating at $p_H$; in particular it includes the variation of $\widetilde F$.
Homogeneity of degree $d$ gives $d\Phi_P(P)=d\,R_\Phi$,
and differentiation in the source gives $d\Phi_P(P')=R_\Phi'$. Coefficient differentiation then
gives
\[
 \ev_H^{\mathrm{nor}}(b)=-\frac{d\Phi_P(A_b^\perp)}{\|\tilde f\|^d}
 +\frac{\dot R_\Phi-d\gamma_0R_\Phi-\gamma_1R_\Phi'}{\|\tilde f\|^d}
 +\frac{(b-\dot{\widetilde F})(\tilde f)}{\|\tilde f\|^d}.
\]
The residual and its derivatives decay fast enough to absorb
the cost of orthogonalization and division by $\|\tilde f\|^d$ by the
choice of $C_{\mathrm{res}}$. The shear error tends to zero separately by
Lemma~\ref{lem:graph-tangent-lifts}. Both estimates are uniform on unit
labels. The same calculation applies to a quadric. Bounded
coefficients and bounded $\|P\|/\|\tilde f\|$ give the covector bound.
\end{proof}

The determinant constructions below verify four estimates for the
same polynomial coordinate tuple: a central norm at least $e^{-o(H)}$,
a logarithmic circle-mean upper bound, degree $O_{n,d}(H)$, and
relative incidence error $o(1)$ outside Jensen-weighted spatial area
$o(H)$. Jensen's formula turns the first two into the second-factor
height bound. The following lemma transfers that bound and the
incidence to one joint current.

\begin{lemma}\label{lem:disk-current-limit}
Keep the selected spatial disks $x_H$ and assume $F_H\to F\in\mathcal F$.
Let $E_{\mathrm{row}}$ be the fixed Hermitian space of determinant
coordinates described below. Suppose
$f_H=(x_H,y_H):\DD_1\to\PP^n\times\PP(E_{\mathrm{row}})$ is a joint map given by
polynomial coordinates of degree $O_{n,d}(H)$, with
$\mathcal J_{y_H}(1)\le\kappa H+o(H)$. The projection $\pi_1$ keeps
$x_H$, whereas $\pi_2$ keeps the determinant coordinate $y_H$.
Consider the currents
\begin{equation}\label{eq:current}
 T_H=\frac1{\mathcal J_{x_H}(1)}\int_{\alpha_H}^1(f_H)_*[\DD_t]\,\frac{dt}{t}.
\end{equation}
They have a subsequential positive closed limit $T$ on this product with
\[
 \Height_T(\pi_1)=1,\qquad \Height_T(\pi_2)\le\kappa.
\]
Its pushforward $(\pi_1)_*T$ is an Ahlfors current, supported on $X_F$ in the
compact case and realized by avoiding disks along
$F_H\to F\in\mathcal F$ in the logarithmic case. A bihomogeneous
incidence relation whose coefficients converge in the fixed target
coordinates passes to the limit on $\supp(\omega_1\wedge T)$ if it
holds with relative error $o(1)$ off Jensen-weighted area $o(H)$.
\end{lemma}

We use the $dt/t$ averages of McQuillan's Nevanlinna current
construction~\cite[\S\S0.3--0.4]{McQuillanFoliations}. Here the
integral in~\eqref{eq:current} starts at $\alpha_H$, and we divide by
the full first-factor characteristic $\mathcal J_{x_H}(1)$, not
by the mass on the product. The selected polynomial disks come from
the graph construction, using reference disks cut from entire curves.
We do not assume that the selected disks extend to entire curves.
The Ahlfors realization is for $(\pi_1)_*T$ and serves localization;
$T_C$ is a subcurrent selected for the height comparison.

\begin{proof}
Pairing~\eqref{eq:current} with $\omega_1$ and using~\eqref{eq:twoJ}
gives
\[
 \langle T_H,\omega_1\rangle
 =\frac{\mathcal J_{x_H}(1)-\mathcal J_{x_H}(\alpha_H)}
        {\mathcal J_{x_H}(1)}
 =1+o(1).
\]
The second-factor mass satisfies $\langle T_H,\omega_2\rangle
\le\kappa+o(1)$ by the bound on $\mathcal J_{y_H}(1)$.
Thus the positive currents have bounded mass for $\omega_1+\omega_2$
and a weakly convergent subsequence.

For closedness, each polynomial tuple extends to $\PP^1$ after
canceling its common factors and homogenizing. Its total
Fubini--Study area is its degree, so
$\int_{\DD_1}f_H^*(\omega_1+\omega_2)=O_{n,d}(H)$.
Cauchy--Schwarz gives
\begin{equation}\label{eq:close}
 \int_{\alpha_H}^1\operatorname{length}(f_H(\partial \DD_t))\,\frac{dt}{t}
 =O_{n,d}\!\left(\sqrt{H\log(1/\alpha_H)}\right)=o(H).
\end{equation}
Here $\log(1/\alpha_H)=o(H)$ by Lemma~\ref{lem:gauge}.
By Stokes, for each smooth one-form $\xi$, the absolute value of
$\langle T_H,d\xi\rangle$ is at most $\|\xi\|_\infty$ times the
left-hand side of~\eqref{eq:close} divided by
$\mathcal J_{x_H}(1)=H+o(H)$. This tends to zero, so $T$ is closed.

The unnormalized first projection in~\eqref{eq:current} has area
$H+o(H)$ and integrated boundary length $o(H)$ by~\eqref{eq:close}.
Approximate it by a Riemann sum in $\log t$ with positive rational
weights at radii $t\in(\alpha_H,1)$. Include area, boundary length,
and the integrals of the first $\lfloor H\rfloor$ forms in a uniformly
dense list of smooth test forms of norm at most one, each to error
at most $1$. Clearing denominators repeats the disks $z\mapsto x_H(tz)$
without changing the area-normalized currents or the boundary-to-area
ratio. Their area-normalized currents converge to $(\pi_1)_*T$.
The residual bound on the closed disk gives avoidance of $X_{F_H}$
in the logarithmic case and, with $F_H\to F$, support on $X_F$ in the
compact case.

Let $e_H$ and $e$ be the absolute errors of a bihomogeneous incidence
equation and its limit, evaluated on unit representatives. Coefficient
convergence gives $e_H\to e$ uniformly on the projective product.
The integral of $e_H$ against $\omega_1\wedge T_H$ tends to zero:
the error is uniformly $o(1)$ away from the exceptional source set,
whose normalized area is
$\mathsf A_H(\mathcal E_H)/\mathcal J_{x_H}(1)=o(1)$.
Weak convergence of the trace measures and uniform convergence of the
errors give $\int e\,\omega_1\wedge T=0$. Thus $e$ vanishes on the
support of $\omega_1\wedge T$, not necessarily on the support of $T$.
\end{proof}

To apply Lemma~\ref{lem:disk-current-limit}, take a subsequence
on which the coefficient spaces have fixed dimensions and converge
in the Grassmannian, or in the flag variety in the nested case.
Unitary maps of $V_d$ tending to the identity carry these spaces
to their limits and induce identifications of the exterior and
tensor factors with a fixed $E_{\mathrm{row}}$. These identifications
are independent of the source variable and act only on the coefficient
labels; the auxiliary factors, the actual equation $F_H$, and the
spatial disks $x_H$ are left unchanged.

Write $\Xi$ for a nonzero polynomial tuple of determinant coordinates
after these identifications. The map $[\Xi]:\DD_1\to\PP(E_{\mathrm{row}})$
is obtained by canceling common scalar factors. This does not
increase degree; the removed zeros have zero Jensen-weighted area.
If $\Xi(0)\ne0$, \eqref{eq:jensen-row-upper} applies to the original
polynomial coordinates.

For the three constructions below, each entry $\Xi_j$ in orthonormal label
and ambient bases is a determinant or an exterior-product coordinate
of $m$ polynomial columns $U_{1j},\ldots,U_{mj}$. The number of entries
and $m$ are bounded in terms of the fixed $n,d$. Suppose that
$\|w_H U_{ij}\|_{\partial \DD_1}\le e^{a_iH+o(H)}$ in the normalized $L^2$
norm, uniformly in $j$, and that $\|\Xi(0)\|\ge e^{-o(H)}$.
For each column position $i$, write $u_i^2=\sum_j\|U_{ij}\|^2$ on the circle.
Hadamard's inequality gives $\|\Xi\|\le\prod_i u_i$ in the Euclidean
coefficient norm, since $\sum_j\prod_i\|U_{ij}\|^2\le\prod_i u_i^2$.
The finite sum also gives $\|w_H u_i\|_{\partial \DD_1}\le e^{a_iH+o(H)}$.
Polynomiality and $\Xi(0)\ne0$ ensure the logarithms are integrable.
Jensen's inequality for each $w_Hu_i$ and the circle mean
in~\eqref{eq:weight} give
\begin{equation}\label{eq:row-circle-bound}
 \begin{aligned}
 \mathcal J_{[\Xi]}(1)
 &\le \frac{mH}{2\pi}\int_0^{2\pi}v_H(e^{i\theta})\,d\theta
      +\sum_{i=1}^m\log\|w_Hu_i\|_{\partial \DD_1}-\log\|\Xi(0)\|\\
 &\le\left(m+\sum_{i=1}^m a_i\right)H+o(H).
 \end{aligned}
\end{equation}
Uniformly equivalent coefficient norms affect the bound only by
$O_{n,d}(1)$. The columns below have degree at most $k_H$, so the
row coordinates have degree $O_{n,d}(H)$ as required by
Lemma~\ref{lem:disk-current-limit}.

\subsection{Determinant rows on one coefficient space}\label{subsec:unrestricted-rows}

No auxiliary quadrics are used here. Let $v=n-1$ in the compact case
and $v=n$ in the complement. For $0<\beta\le1$, the retained equation
directions $B_H$ have lift exponent at most $\beta$ and codimension
at most $R_\beta$ (or $R_*(d)$ for $\beta=1$); see
\eqref{eq:unrestricted-budget}--\eqref{eq:sharp-unrestricted-budget}.

\begin{proposition}\label{prop:full-row-currents}
Under the assumptions of Subsection~\ref{subsec:parameter-families},
there are $F\in\mathcal F$, $B\subset V_d$ with
$\codim B\le R_\beta$, and a current $T$ on
$\PP^n\times\PP(E_{\mathrm{row}})$, where
$E_{\mathrm{row}}=\bigwedge^v(B\oplus\mathfrak g)^*$, such that
\[
 \Height_T(\pi_1)=1,\qquad \Height_T(\pi_2)\le n+1+v\beta.
\]
At each $(\xi,[\Omega])$ in the support of $\omega_1\wedge T$,
a nonzero representative $\Omega$ of the determinant coordinate
is decomposable and satisfies $(\ev_{B,\xi},0)\wedge\Omega=0$. The pushforward $(\pi_1)_*T$ has the
properties of Lemma~\ref{lem:disk-current-limit}. For \(\beta=1\)
one has \(\codim B\le R_*(d)\). In the compact case one may take
\(\beta=1/40\), and then \(\codim B\le R_d\).
\end{proposition}
\begin{proof}
The determinant built from the $A_b$ alone need not have a large
minor at the origin. We add matrix directions $M\in\mathfrak g$
to supply such a minor without varying the equation. Thus evaluation
on $B_H\oplus\mathfrak g$ is
$\ev_H^{\mathrm{nor}}(b,M)=\ev_H^{\mathrm{nor}}(b)$. Set
\begin{equation}\label{eq:augmented-column}
 C_{b,M}=A_b+\xi_HM\tilde f,\qquad \xi_H=e^{-\sqrt H}.
\end{equation}
In the logarithmic case the summand $M\tilde f$ is extended by
zero in the last coordinate. The factor $\xi_H$
tends to zero for the incidence estimate, but its logarithm is $o(H)$
for the estimate at the origin. The polynomial
alternating form on $B_H\oplus\mathfrak g$ at $z$ is
\[
 \Omega_H(z)(s_1,\ldots,s_v)=\det[P,P',C_{s_1},\ldots,C_{s_v}](z).
\]
The covector in~\eqref{eq:normal} is bounded, so the auxiliary
columns add an error $O_{n,d,\mathcal F}(\xi_H)$ on unit labels.
Off the exceptional set of Lemma~\ref{lem:normal-identity},
the leading covector and determinant factor through $E(z)^\perp$,
of dimension $v$, so their wedge vanishes. Thus
\[
 \|\ev_H^{\mathrm{nor}}\wedge\Omega_H\|=o(1)\|\Omega_H\|
\]
off weighted area $o(H)$.

At the origin, unit matrix labels can send $\tilde f(0)$ to an orthogonal frame scaled by $\|\tilde f(0)\|$.
In the compact case take the frame in $\langle \tilde f(0),\tilde f'(0)\rangle^\perp$. In the logarithmic
model, expansion in the last coordinate leaves $\tilde f'$ and $n$ lift columns, so take a frame in
$\tilde f'(0)^\perp$. The bounds for $\tilde f(0)$ and $\tilde f(0)\wedge \tilde f'(0)$ in
Lemma~\ref{lem:graph-weight} give an origin minor at least $e^{-o(H)}$, including
the factors $\xi_H^v$.

The compact determinant uses $\tilde f,\tilde f'$ and $v=n-1$
columns $C_{b,M}$; in the logarithmic determinant, expansion as
above leaves $\tilde f'$ and $v=n$ such columns. Thus $m=n+1$ in
both cases. By~\eqref{eq:metric}, both $\tilde f$ and $\tilde f'$
have weighted circle norm at most $e^{o(H)}$. Differentiation thus
adds no exponent to the weighted norm; undoing the weight still
contributes $H+o(H)$ to the logarithmic upper bound for each column.
For unit labels $(b,M)$,
the same bound holds for $\xi_H M\tilde f$, and the retained columns
$A_b$ have weighted circle norm at most $e^{\beta H+o(H)}$.
Hence~\eqref{eq:row-circle-bound} gives
\[
 \mathcal J_{[\Omega_H]}(1)\le(n+1+v\beta)H+o(H).
\]
After taking a Grassmannian limit $B_H\to B$ and identifying labels as above,
apply Lemma~\ref{lem:disk-current-limit} to $f_H=(x_H,[\Omega_H])$ in the stated
projective product. Decomposability and the incidence relation persist in the limit.
\end{proof}

\subsection{Determinant rows on logarithmic flags}\label{subsec:nested-rows}

Assume $2n+1\le d\le3n$ and $h(F)>10R$ on $\mathcal F$.
Recall that $B_{j,H}$ discards the first $(j-1)R$ equation directions
in decreasing order of lift exponent; \eqref{eq:high} gives the
resulting bounds column by column. Coordinate
changes are useful here for two reasons: their exact lifts cost no
extra exponent in the weighted norm, and two coordinate-change labels
let us test the evaluation identity without leaving the flag.

\begin{proposition}\label{prop:nested-log-currents}
Under the assumptions of Subsection~\ref{subsec:parameter-families},
with $2n+1\le d\le3n$ and $h(F)>10R$ on $\mathcal F$, there are $F\in\mathcal F$,
a flag $J_F\subset B_n\subset\cdots\subset B_2$ with
$\codim B_j\le(j-1)R$, and a current $T$ on
$\PP^n\times\PP(E_{\mathrm{row}})$, where
$E_{\mathrm{row}}=J_F^*\otimes B_2^*\otimes\cdots\otimes B_n^*$.
The two projection heights satisfy
\[
 \Height_T(\pi_1)=1,\qquad \Height_T(\pi_2)\le n+1+1/40<n+2.
\]
Its pushforward $(\pi_1)_*T$ has the properties of
Lemma~\ref{lem:disk-current-limit}. At each $(\xi,[\vartheta])$ in
the support of $\omega_1\wedge T$, the tensor representative
$\vartheta$ satisfies the linear restriction and two-orbit incidence
conditions of Proposition~\ref{prop:linlog}, with evaluation at $\xi$
and $v=n$.
\end{proposition}
\begin{proof}
The subspaces $B_{j,H}$ need not contain the coordinate-change directions
$J_H=J_{F_H}\subset V_d$. Include them in every space by replacing
$B_{j,H}$ with $(B_{j,H}\cap J_H^\perp)\oplus J_H$. The intersection
loses at most $\dim J_H$ dimensions, so adjoining $J_H$ does not
increase codimension. Using the same $J_H$ in every argument space preserves
nesting. The orthogonal part keeps its coarea bound. For the inserted
directions we use exact orbit lifts.
For $M\in\operatorname{End}(\CC^{n+1})$, in the formal variables
$Z=(Z_0,\ldots,Z_n)\in\CC^{n+1}$ the form
\[
 b(Z)=-\sum_{j=0}^n(MZ)_j\partial_jF_H(Z)
\]
belongs to $J_H$. On the logarithmic graph without auxiliary quadrics take the tangent
$(\dot F_{\mathrm{par}},\dot b_0,\dot{\tilde f})=(b,0,M\tilde f)$, so that $\dot{\widetilde F}=b$. The
derivative of the full residual is the polynomial identity
\begin{equation}\label{eq:orbit-lift}
 b(\tilde f)+d(F_H)_{\tilde f}(M\tilde f)=0.
\end{equation}
Thus all output derivatives vanish. By~\eqref{eq:metric}, the
weighted circle norm of the polynomial column $M\tilde f$ is
at most $\|M\|e^{o(H)}$.

For a unit coefficient direction $b\in J_H$, the matrix $M$
representing this coordinate change can be chosen uniformly
bounded near the limiting equation. Indeed, hyperbolicity
makes $X_F$ line-free. A reducible or nonreduced equation would have a component of degree at
most $d/2\le3n/2\le2n-3$ for $n\ge6$, which contains a line by
Corollary~\ref{cor:line-upper-bounds}. Thus $F$ is irreducible. Since $d>1$, its hypersurface spans $\PP^n$.
If $M$ lies in the kernel of the orbit differential at $F$, then
$F(e^{tM}Z)=F(Z)$ because its derivative in $t$ vanishes. Each
projective orbit on $X_F$ is an entire curve and hence constant.
The projective eigenspaces of $M$ therefore cover $X_F$; irreducibility
and spanning force $M=\lambda I$. The kernel equation becomes
$d\lambda F=0$, so $M=0$. This injectivity gives a bounded inverse
on the image near $F$. In particular $J_H\to J_F$ in the
Grassmannian, with constant dimension for large $H$.
On each of the spaces obtained this way, use the minimal right inverse on the
$J_H^\perp$ summand and the orbit lift on the $J_H$ summand.
For a unit orbit label, $M$ is bounded. Its projected label costs $H^{-1}$
in the graph norm, the norm of the lift is multiplied by at most $\|M\|$,
and the shear and output derivatives vanish. Combining the
two lifts gives a linear map $b\mapsto A_b$ on each of these
subspaces, with the same exponential bound for each $B_{j,H}$.
The calculation in Lemma~\ref{lem:normal-identity} still applies:
for the orbit summand the dotted residual and shear error vanish
exactly, and the radial and source-tangent residual estimates are unchanged.

Restrict the determinant
\[
 \det[P,P',A_{b_1},\ldots,A_{b_n}]
 \quad\text{to}\quad J_H\times B_{2,H}\times\cdots\times B_{n,H},
\]
and call this tensor $\vartheta_H$. Its row factor is
$\PP(J_H^*\otimes B_{2,H}^*\otimes\cdots\otimes B_{n,H}^*)$.
The determinant extends to an alternating $n$-form on $B_{2,H}$.
Test the wedge with normalized evaluation on the $n+1$ labels
\[
 u_1,u_2\in J_H,\qquad b_j\in B_{j,H}\quad(2\le j\le n).
\]
The leading covector in Lemma~\ref{lem:normal-identity}
and the determinant both factor through the $n$-dimensional
space $E^\perp$, so their wedge vanishes. In the error terms
of the wedge expansion, deleting $u_1$ or $u_2$ leaves one orbit
label and one label in every $B_{j,H}$. If instead $b_j$ is deleted,
one orbit label takes its place, since $J_H\subset B_{j,H}$.
Thus each determinant in the error terms is, up to sign, a value
of $\vartheta_H$, and the wedge on unit labels is
$o(1)\|\vartheta_H\|$.

Expansion in the last coordinate leaves $\tilde f'$ and the
$n$ columns $A_{b_i}$. Testing coordinate-change directions at
zero gives a minor at least
\[
 c_{n,d,\mathcal F}\|\tilde f(0)\|^{n-1}\|\tilde f(0)\wedge \tilde f'(0)\|\ge e^{-o(H)}.
\]
Here $m=n+1$. The exponent for $\tilde f'$ is zero by~\eqref{eq:metric},
and the column corresponding to $b_1\in J_H$ also has exponent zero by the weighted
circle bound on $M\tilde f$.
For $b_j\in B_{j,H}$, $j\ge2$, the chosen space retains the exponent
$a_{(j-1)R+1}$. Therefore~\eqref{eq:row-circle-bound}
and~\eqref{eq:high} give
\[
 \mathcal J_{[\vartheta_H]}(1)\le\left(n+1+\sum_{j=2}^n a_{(j-1)R+1}\right)H+o(H)
 \le(n+1+1/40)H+o(H).
\]
Transport the flag to its limit by the unitary identifications
above. These maps tend to the identity, so normalized evaluation on
unit labels changes by $o(1)$, uniformly in the point of evaluation.
The relative error estimate still holds after transport. Apply
Lemma~\ref{lem:disk-current-limit} to $f_H=(x_H,[\vartheta_H])$.
The restriction of alternating forms has a closed linear image,
so the limiting tensor has the required extension. The evaluation
identity on two labels from $J_F$ holds on the support of
$\omega_1\wedge T$.
\end{proof}

\subsection{Determinant rows with auxiliary quadrics}\label{subsec:low-log-rows}

Take the curve $q_F$ from Lemma~\ref{lem:hilbert-reduction}, with
Zariski closure $S_{q_F}$. Here $h=h(F)=h_{S_{q_F}}(2)$ counts the
independent restrictions of quadrics to that closure and
$r=\max\{j\ge0:\binom{j+2}{2}\le h\}$ as in~\eqref{eq:low-params}. We retain coefficient directions along which the selected
$n+1$ quadrics do not vary to first order. Differentiating their
residuals then pairs the gradients with the lift columns without
a term from variation of the quadrics. The next lemma bounds the
common gradient kernel. Minimality enters again if the first-factor
trace charges the locus where the rank drops: a curve localized
there must have the same quadratic system.

\begin{lemma}\label{lem:quadratic-rank}
Let $S\subset\PP^n$ be an integral projective subvariety. If the common kernel of the gradients of $I(S)_2$ at a general point of its affine cone has dimension $r_0+1$, then
\[
 h_S(2)\ge\binom{r_0+2}{2}.
\]
\end{lemma}

\begin{proof}
Let $\mathcal N_z$ be the common gradient kernel and $\widehat S$ the affine
cone. Choose one constant projection $\mathrm{pr}$ to $\CC^{r_0+1}$ whose
restriction to $\mathcal N_z$ is an isomorphism at a general point; the
same minor stays nonzero where the rank is fixed, on a dense open. The projected cone
spans the target: if a linear form $a$ vanished on it, choose a
linear form $\ell$ nonzero at a general point of $\widehat S$. The
quadric $\ell(a\circ\mathrm{pr})$ vanishes on $\widehat S$, so there
its differential on $\mathcal N_z$ is
$\ell(z)a\circ\mathrm{pr}|_{\mathcal N_z}$, forcing $a=0$.

If $Q\circ\mathrm{pr}$ vanishes on $\widehat S$, then its differential
annihilates $\mathcal N_z$, so $dQ_{\mathrm{pr}(z)}=0$ at a general $z$. The partial
derivatives of $Q$ are linear and vanish on the spanning projected
cone; hence $Q=0$. This injects the target quadrics into the
quadratic coordinate ring of $S$.
\end{proof}

As in the unrestricted construction, $\mathfrak g=\operatorname{End}(\CC^{n+1})$
is the space of auxiliary matrix directions. A label $M\in\mathfrak g$
adds the lift column $(M\tilde f,0)$, with a small scalar factor, and
does not vary the equation. The determinant tensor keeps $r$ such
coefficient or matrix labels and $r+2$ ambient wedge factors,
including the lift and its source derivative.

\begin{proposition}\label{prop:low-log-currents}
Under the assumptions of Subsection~\ref{subsec:parameter-families},
let $2n+1\le d\le3n$, $\delta<4n$, and suppose $h(F)\equiv h\le10R$ on
$\mathcal F$. There are a limiting equation $F\in\mathcal F$, a space
$B\subset V_d$ of codimension $k=O(nr+nh+n)$, and a current
$T$ on $\PP^n\times\PP(E_{\mathrm{row}})$, where
\[
 E_{\mathrm{row}}
 =\bigwedge^r(B\oplus\mathfrak g)^*\otimes\bigwedge^{r+2}\CC^{n+2}.
\]
The factor heights satisfy
\[
          \Height_T(\pi_1)=1,\qquad
          \Height_T(\pi_2)\le r+2+n/4.
\]
At each $(\xi,[\Omega])$ in the support of $\omega_1\wedge T$,
write $\Omega_\nu$ for the scalar $r$-form obtained by taking the
$\nu$-th ambient wedge coordinate of a representative $\Omega$.
Each $\Omega_\nu$ is decomposable or zero and satisfies
\[
               (\ev_{B,\xi},0)\wedge\Omega_\nu=0 .
\]
The pushforward $(\pi_1)_*T$ has the properties of
Lemma~\ref{lem:disk-current-limit}, with this same $F$. It is carried by
$Z(I_2(F))$, the common zero locus of the quadrics vanishing on the
curve $q_F$ of Lemma~\ref{lem:hilbert-reduction}. The trace measure of $(\pi_1)_*T$
gives zero mass to the subset of $Z(I_2(F))$ on which the differentials
of $I_2(F)$ have rank less than $n-r$.
\end{proposition}
\begin{proof}
\emph{Step 1. Choice of coefficient directions.} In the low logarithmic
graph, $\lambda=n/(4r)$ and $\Gamma=2\lambda H$. We have $k_H=O(nH)$,
$\log\deg\mathcal G=O(n^2H)$ and at most $O(nr+n)$ coefficient
directions with exponent greater than $\lambda$ by~\eqref{eq:degree}
and~\eqref{eq:low-budget}. First fix the first-factor limit and
$F\in\mathcal F$ by applying Lemma~\ref{lem:disk-current-limit} with
a constant determinant coordinate. Write $G_{\ell,H}=G_\ell(\tau(p_H))$,
using the quadratic chart $\tau\in\operatorname{Hom}(L_0,L_1)$ of
Subsection~\ref{subsec:coefficient-graph}. Among the equation directions
with lift exponents $a_i\le\lambda$, retain the kernel $B_H$ of the
quadratic variation along the least-norm lift $\widehat b$:
\[
 b\longmapsto\bigl(\dot\tau(G_\ell^{(0)})\bigr)_{\ell=1}^{n+1}
                   \in L_1^{n+1}.
\]
This gives $\dot G_{\ell,H}=0$ along the chosen lifts and imposes
at most $(n+1)h$ further conditions. Pass to a subsequence
of constant codimension $k=O(nr+nh+n)$ and take $B_H\to B$ in
$\Gr(N_d-k,V_d)$. The leading constants are absolute, with $n,d$
and the coefficient norms fixed before taking the limit.

Write $I_2=I_2(F)=I(S_{q_F})_2$ for the quadrics of the selected
minimizing curve for this $F$. The $n+1$ combinations from
Lemma~\ref{lem:hilbert-reduction} still cut out $Z(I_2)$ at the limit
and span its full quadratic gradient system at every point of
$Z(I_2)$.

\emph{Step 2. The quadratic normal directions.} The coefficients of
$G_{\ell,H}$ converge to those of $G_\ell(\tau_F)=G_\ell$ by
Lemma~\ref{lem:graph-tangent-lifts}. Since $F_H$ stays bounded and
$|F_H(\tilde f)-1|<1/2$, we have $\|\tilde f\|\ge c_*>0$ throughout $\DD_1$.
The residual bound \eqref{eq:res} gives, uniformly on this disk,
\[
 \frac{|G_\ell(\tilde f)|}{\|\tilde f\|^2}
 \le C_{n}\|G_\ell-G_{\ell,H}\|
     +c_*^{-2}e^{-C_{\mathrm{res}}(d+\lambda+1)H}=o(1).
\]
The trace of the limit in $\PP^n$ is carried by $Z(I_2)$. If the closed
rank-drop locus there, where the gradient rank is less than $n-r$,
had positive mass, Corollary~\ref{cor:avoiding-duval}(2) applied
to the original avoiding disks would give an entire curve in that
locus and in $U_F$. Let $S'$ be its Zariski closure. Then
$I_2\subset I(S')_2$, while minimality for the same limiting equation $F$ gives
$h_{S'}(2)\ge h$. Here the compact selection of
Lemma~\ref{lem:hilbert-reduction}, continuity of $I_2(F)$ there,
and Lemma~\ref{lem:graph-tangent-lifts} identify this equation
and its quadratic space throughout the limit. The two quadratic spaces are therefore equal.
On the affine cone over $S'$, their common gradient kernel has
dimension at least $r+2$. Lemma~\ref{lem:quadratic-rank} would give
$h\ge\binom{r+3}{2}$, contrary to the choice of $r$.

Outside a set of Jensen-weighted area $o(H)$, we show that the
normalized columns $A_b^\perp/\|\tilde f\|$ for unit $b$ lie within
$o(1)$ of a common $r$-dimensional subspace of $E^\perp$ at each
point. That subspace may vary with the source point and $H$:
it bounds wedges of $r+1$ columns, but is not used to define the
determinant coordinates. Those use the polynomial columns.
Let the matrix $D_{\mathrm{quad},H}$ have the rows
$\mathrm dG_{\ell,H}|_{\tilde f}/\|\tilde f\|$, extended by zero in the
last coordinate. Let $s_{\mathrm{quad}}(\xi)$ be the $(n-r)$th
largest singular value of the limiting gradient
matrix at a unit lift of the point $\xi\in\PP^n$. It is phase-independent and
continuous, and its zero set is null for the trace measure of the
limit in $\PP^n$.

On the good speed set, Euler's identity and the differentiated
quadratic residuals give $\|D_{\mathrm{quad},H}|_{E(z)}\|=o(1)$. Thus the zero-extended restriction to
$E^\perp$ differs by $o(1)$ from the limiting gradient matrix at
$x_H$, using the same phase of the lift. Lemma~\ref{lem:normal-identity}
also gives $D_{\mathrm{quad},H} A_b^\perp/\|\tilde f\|=o(1)$ uniformly for
unit $b\in B_H$, since the quadrics have zero
coefficient variation along these lifts.

For fixed $\varepsilon>0$, weak convergence of the trace measures on
$\PP^n$ bounds the limsup of their masses on the closed set
$\{s_{\mathrm{quad}}\le2\varepsilon\}$ by its mass for the limit. This tends to zero
as $\varepsilon\downarrow0$.
Choose $\eta_{\mathrm{quad},H}\downarrow0$ slowly enough that the discarded mass
is $o(1)$ after normalization and both errors above are $o(\eta_{\mathrm{quad},H})$.
By the singular-value perturbation bound, outside the resulting
exceptional set of Jensen-weighted area $o(H)$, the restriction
$D_{\mathrm{quad},H}|_{E^\perp}$ has at least $n-r$ singular values
at least $\eta_{\mathrm{quad},H}$, and
\[
 \sup_{\substack{\|b\|=1\\ b\in B_H}}\bigl\|D_{\mathrm{quad},H} A_b^\perp/\|\tilde f\|\bigr\|=o(\eta_{\mathrm{quad},H}).
\]

Let $Q_H$ project onto the $r$-dimensional orthogonal complement of
the right singular directions for the largest $n-r$ singular values of $D_{\mathrm{quad},H}|_{E^\perp}$.
For $u\in E^\perp$ we have
$\|(1-Q_H)u\|\le\eta_{\mathrm{quad},H}^{-1}\|D_{\mathrm{quad},H}u\|$.
To obtain a nonzero minor at the origin, use the columns
$C_{b,M}$ from~\eqref{eq:augmented-column}, with the matrix term
extended by zero. For $(b,M)\in B_H\oplus\mathfrak g$, set
\[
 \mathcal A_H(b,M)=\frac{\proj_{E^\perp}C_{b,M}}{\|\tilde f\|}.
\]
The auxiliary summand has operator norm at most $\xi_H$ in $\mathcal A_H$ and
does not vary the equation. Hence $\|\mathcal A_H-Q_H \mathcal A_H\|=o(1)$: the displayed
projection inequality controls the columns $A_b$, and the small
operator norm controls the added matrix columns. Since $Q_H \mathcal A_H$
has rank at most $r$, the $(r+1)$st largest singular value
$\sigma_{r+1}(\mathcal A_H)$ is $o(1)$. Separately, the normal identity
gives
\[
  \|\ev_H^{\mathrm{nor}}-\ell\circ\mathcal A_H\|=o(1),
 \qquad \ev_H^{\mathrm{nor}}(b,M)=b(\tilde f)/\|\tilde f\|^d.
\]
Here $\ell=-\mathrm d\Phi_P/\|\tilde f\|^{d-1}$ restricted to
$E^\perp$, with $\Phi$ as in Lemma~\ref{lem:normal-identity}.
It is uniformly bounded, and all errors are uniform on the good set.

\emph{Step 3. The alternating row.} The polynomial tensor at $z$ is
\[
 \Omega_H(z)(s_1,\ldots,s_r)
       =(P\wedge P'\wedge C_{s_1}\wedge\cdots\wedge C_{s_r})(z),
       \qquad s_i\in B_H\oplus \mathfrak g.
\]
We keep all its ambient coordinate minors, so the target includes
both the alternating label factor and $\bigwedge^{r+2}\CC^{n+2}$.
For projectivization we need an error relative to $\|\Omega_H\|$.
Write $\ev_H^{\mathrm{nor}}=\ell\circ\mathcal A_H+\epsilon$ with $\|\epsilon\|=o(1)$ on the good set.
The common factor $\|\tilde f\|^r$ times wedging with $P,P'$
is a scalar multiple of an isometry on $\bigwedge^rE^\perp$.
Before applying this factor, the $\ell\circ\mathcal A_H$ term contracts
$\bigwedge^{r+1}\mathcal A_H$ by $\ell$. Thus in exterior operator norms,
\[
 \|\ev_H^{\mathrm{nor}}\wedge\Omega_H\|
 \le \bigl(\|\ell\|\sigma_{r+1}(\mathcal A_H)+\|\epsilon\|\bigr)\|\Omega_H\|
 =o(1)\|\Omega_H\|,
\]
using $\|\bigwedge^{r+1}\mathcal A_H\|=\sigma_{r+1}(\mathcal A_H)\|\bigwedge^r\mathcal A_H\|$.
This also covers zero rows. Changing to fixed coefficient norms
costs only a constant for fixed $n,d$.

\emph{Step 4. Origin, circle and limit.} At zero choose $r$ orthonormal vectors in
$E(0)^\perp\cap(\CC^{n+1}\times0)$, whose dimension is at least
$n-1$. Unit-norm matrices can send $\tilde f(0)$ to their lift components
times $\|\tilde f(0)\|$. These purely auxiliary columns give
\[
 \|\Omega_H(0)\|\ge
 c_{n,d}\xi_H^r\|P(0)\wedge P'(0)\|\|\tilde f(0)\|^r
 \ge e^{-o(H)}.
\]
For the full exterior product $m=r+2$. On the selected logarithmic
disk, $\|\tilde f\|$ is bounded below by a fixed positive constant on
$\overline{\DD_1}$, as shown after Lemma~\ref{lem:graph-residual}.
Thus $\|P\|$ is bounded by a constant times $\|\tilde f\|$, and
$P'=(\tilde f',0)$. Both columns have weighted circle exponent zero.
In $C_{s_i}$, the tangent-lift column has exponent at most $\lambda$,
and the matrix term has exponent zero for a unit label.
Applying~\eqref{eq:row-circle-bound} gives
\[
 \mathcal J_{[\Omega_H]}(1)\le(r+2+r\lambda)H+o(H)
                         =(r+2+n/4)H+o(H).
\]

Use the unitary identifications to carry $B_H$ to $B$, and apply Lemma~\ref{lem:disk-current-limit} to
$f_H=(x_H,[\Omega_H])$ in the stated projective product, taking a subsequence of the sequence $x_H$ already fixed above. The resulting positive closed current $T$ has the previously fixed limit on $\PP^n$ as its pushforward,
and the same limiting equation $F$, with $\Height_T(\pi_1)=1$ and
$\Height_T(\pi_2)\le r+2+n/4$. The polynomial incidence equations hold on
$\supp(\omega_1\wedge T)$ for every coordinate block of the limiting projection $\Omega$.
Each corresponding polynomial block of $\Omega_H$ is a decomposable
scalar $r$-form or zero: project onto its $r+2$ chosen ambient coordinates,
contract their volume form with the projected $P,P'$, and pull
back by the linear map $s\mapsto C_s$. The
homogeneous Pl\"ucker equations persist in the limit.

\end{proof}

\section{Proof of the main results}\label{sec:closing}

We combine the algebraic lower bounds of
Section~\ref{sec:algebraic-heights} with the joint-current upper
bounds of Section~\ref{sec:analytic-currents}.
Recall that $\pi_1$ keeps the point in $\PP^n$ and
$\pi_2$ the determinant coordinate. The divisor weights of
Section~\ref{sec:height} transfer their height comparison to the
function field $K=\CC(C)$ of the selected carrier.

\emph{Common reduction.} Let $T$ be one of the joint currents
constructed in Section~\ref{sec:analytic-currents}. Suppose it has
the corresponding evaluation incidence on the support of $\omega_1\wedge T$ and
$\Height_T(\pi_2)<\kappa\Height_T(\pi_1)$. By
Lemmas~\ref{lem:single-diffuse-carrier} and~\ref{lem:one-divisor-height},
a subcurrent $0\le T_C\le T$ on one irreducible subvariety $C$
supplies divisor weights with
$\Height(\pi_1)>0$ and $\Height(\pi_2)<\kappa\Height(\pi_1)$.

By Lemma~\ref{lem:single-diffuse-carrier}, the projected current
$(\pi_1)_*T$ has positive trace mass on $S=\pi_1(C)$.
We apply Corollary~\ref{cor:avoiding-duval} using the Ahlfors
realization of this current from the disks $x_H$, not a realization
of $T_C$. In the compact case, $S\subset X_F$ by
Subsection~\ref{subsec:carrier-localization}. In the complement
case, the disks avoid $X_{F_H}$, with $F_H\to F$ and $X_F$
hyperbolic. We obtain a nonconstant entire curve in $S$ or
$S\cap U_F$, respectively. Since $[F]$ lies outside the
corresponding locus in~\eqref{eq:algebraic-exceptional-loci},
the curve's Zariski closure has dimension at least two. Hence
$\dim S\ge2$; in the complement case, $S\not\subset X_F$ and
$h_S(2)\ge h(F)$.

Write $a_X=d-2n+3$ and $a_U=g=d-2n$ for the complex codimensions
required of the algebraic exceptions. The target real Hausdorff
codimensions of the residual sets are $L_M=\max\{4n,2a_M\}$.
All disk limits keep $(n,d)$ fixed.

For the analytic estimates in
Lemmas~\ref{lem:window}--\ref{lem:graph-residual} and
Lemma~\ref{lem:normal-identity}, take
\[
\begin{gathered}
 C_0=10^4,\qquad C_{\mathrm g}=6C_0,\qquad C_{\mathrm{res}}=20C_{\mathrm g},\\
 C_{\mathrm{Tay}}=100C_{\mathrm g},\qquad C_{\mathrm{out}}=30C_{\mathrm g},\qquad
 C_a=3C_{\mathrm{Tay}},\qquad C_R=1000C_a.
\end{gathered}
\]
The window selection in Lemma~\ref{lem:window} gives $M_\rho\le3H$,
where $M_\rho$ is the supremum of the radius-$\rho$ characteristic
of $q_F$ over centers, so $3\cdot2^{11}/\log2<C_0$
covers the window bounds. The gauge and dual exponents are at most
$C_{\mathrm g}$ and $5C_{\mathrm g}+1<6C_{\mathrm g}$, respectively. Cauchy from $\DD_2$ gives the
$7C_{\mathrm g}$ outer exponent, also sufficient for the inverse lift norm.
The residual tolerance satisfies $C_{\mathrm{res}}(d+\lambda+1)>7C_{\mathrm g}d+28C_{\mathrm g}+\lambda$,
which pays for orthogonalization and division by $\|\tilde f\|^d$.

The collar tail gains $(7/10)^{k_H}$. The inequalities
$C_{\mathrm{Tay}}\log(10/7)>C_{\mathrm{res}}+7C_{\mathrm g}+2$ and $C_{\mathrm{out}}>C_{\mathrm{res}}+C_{\mathrm{Tay}}\log(1.05)+2$
cover the tail and the recorded coefficients, respectively.

For the bounds on the discarded coefficient directions, $\delta<L_M\le3d$ in the stated
degree ranges: $4n\le2d+4\le3d$ and $2a_M\le2d$. With $\lambda=1$,
\eqref{eq:degree} and~\eqref{eq:coarea-sv} bound $\sum_i a_i$ by
$(2C_{\mathrm{Tay}}+15)d\log(d+2)+o(1)$, within the choice of $C_a$.
For the nested row ($d\le3n$) this gives
$\limsup R^{-1}\sum_i a_i\le6C_a/C_R<1/40$.
For the low logarithmic row, $d+\lambda+1<4n$ and
$\log(d+1)+(n+1)\log3<2n$. After division by $H\lambda$, the degree
term of~\eqref{eq:coarea-sv} contributes at most
$16C_{\mathrm{Tay}}nr+o(1)$ by~\eqref{eq:degree}, while the second term
is $\delta<4n$ because $\Gamma=2\lambda H$. This bounds the
number of discarded directions with $a_i>\lambda$. Freezing the
quadrics costs at most $(n+1)h$ further directions, giving
$\codim B\le16C_{\mathrm{Tay}}nr+4n+(n+1)h+1\le(33C_{\mathrm{Tay}}+4)nh$.

Take $n_0=9\cdot10^{13}$. Monotonicity of $s/\log(4s+4)$ gives
$s>144C_R\log(4s+4)$ for $s\ge n_0$.
In Proposition~\ref{prop:global-compact}, $t\le\sqrt{2C_Rd\log(d+2)+2}+2$.
For $d\ge2v$, the decreasing function $\log(d+2)/d$ and
$n>144C_R\log(4n+4)$ give
\[
 \frac{2C_R\log(d+2)}{d}
 \le \frac{C_R\log(2n)}{n-1}<\frac{n}{144(n-1)}.
\]
Thus
\[
 \frac{t}{d}<\sqrt{\frac{n}{144(n-1)}+\frac2{d^2}}+\frac2d
 <\frac1{11}\qquad(n\ge n_0).
\]
Thus $D=d-t\ge v-1$, as required for every restricted row
of dimension at most $v$. The coefficient in the compact
comparison satisfies
\[
 \frac58d-t>\frac{47}{88}d\ge\frac{47}{44}v
 =\frac{21}{20}v+\frac{v}{55}>v+2+\frac v{20}.
\]

For complements the same monotone inequality gives
\begin{gather*}
 (n-1)R<\dim V_3,\qquad \sqrt{20R}<n/2,\\
 hn^2/48>(33C_{\mathrm{Tay}}+4)nh,\qquad
 1+96C_a g\log(3g+2)<g^2/32\quad(g>n).
\end{gather*}
These bounds ensure that the nested spaces have the required
dimensions, that the low logarithmic exterior product has few
enough columns, and that the coefficient cutoffs leave nonzero
evaluation.
We first verify the low-rank comparison used only for
$2n+1\le d\le3n$ and $h(F)\le10R$.

\begin{proposition}\label{prop:low-log-exclusion}
For $n\ge n_0$, there is no pair $(\mathcal F,\zeta)$ satisfying the logarithmic assumptions of Subsection~\ref{subsec:parameter-families} with $2n+1\le d\le3n$ and $h(F)\equiv h\le10R$ on $\mathcal F$.
\end{proposition}
\begin{proof}
Suppose such a pair exists. Since $d\le3n$,
\eqref{eq:zeta-frostman} gives $\delta<4n$.
Proposition~\ref{prop:low-log-currents} gives $F\in\mathcal F$, $B\subset V_d$ and a current $T$ with
row $\Omega$. The height $\Height_T(\pi_1)$ is one and the row height is at
most $r+2+n/4$, with $r$ from~\eqref{eq:low-params}. At the level
$\kappa=r+2+n/3$ the signed gap is at least $n/12$.
The common reduction gives $\Height(\pi_1)>0$,
$\Height(\Omega)<\kappa\Height(\pi_1)$ and $h_S(2)\ge h(F)=h$.
Set $t=\lfloor n/2\rfloor$. Lemma~\ref{lem:hilbert-growth}
and the dimension bounds give
\[
 h_S(t)\ge\frac h6\binom{t+2}{2}\ge\frac{hn^2}{48}
 >(33C_{\mathrm{Tay}}+4)nh\ge k:=\codim B.
\]
The multiplier count in Subsection~\ref{subsec:hilbert-wronskian}
gives a form in $B$ not vanishing on $S$, so $\ev_B\ne0$.

At the generic point of $C$, select one nonzero scalar $r$-form
$\Omega_\nu$ by taking the $\nu$-th ambient wedge coordinate of $\Omega$.
Over $K=\CC(C)$ it gives the Pl\"ucker vector of a subspace
$W\subset (B\oplus\mathfrak g)^*\otimes_{\CC}K$ of dimension $r$;
$\mathfrak g$ is still the space of auxiliary matrix labels.
Fixed projection to this block gives $\Height(W)\le\Height(\Omega)$
(Lemma~\ref{lem:height-properties}), and its wedge equation
$(\ev_B,0)\wedge\Omega_\nu=0$ gives $(\ev_B,0)\in W$.

Let $W_B$ be the image of $W$ under restriction of the functionals
to $B$. Proposition~\ref{prop:same-row-comparison} gives
$\ev_B\in W_B$, $1\le s=\dim_K W_B\le r$, and
$\Height(W_B)<\kappa\Height(\pi_1)$.
Since $r^2\le2h\le20R$ and $\sqrt{20R}<n/2$, we have $d-t\ge s-1$.
Proposition~\ref{prop:binary-Wr} gives the lower coefficient
$d-t-s+1\ge d-t-r+1$ for the same $W_B$. It exceeds $\kappa$, since
$d-t-r+1-\kappa\ge7n/6-2r>n/6$ by $d\ge2n+1$ and
$t=\lfloor n/2\rfloor$. This contradicts the strict upper bound.
\end{proof}

\emph{Single-pencil comparison.} For an unrestricted row, let $C$
be the carrier obtained by the common reduction at level $\kappa>0$.
Suppose an integer $0\le t\le d$ satisfies
\[
 h_S(t)>\codim B,\qquad d-t-n+1\ge\kappa.
\]
Then $h_S(d)\ge h_S(t)>\codim B$, so $B$ is not contained in
$I(S)_d$ and $\ev_B\ne0$. At the generic point of $C$, the
decomposable row defines a plane containing $(\ev_B,0)$.
Proposition~\ref{prop:same-row-comparison} gives its restriction $W_B$
containing $\ev_B$, with $1\le s=\dim_K W_B\le n$ and
$\Height(W_B)<\kappa\Height(\pi_1)$. Since $d-t\ge s-1$,
Proposition~\ref{prop:binary-Wr} gives the opposite inequality on $W_B$:
\[
 \Height(W_B)\ge(d-t-s+1)\Height(\pi_1)
              \ge\kappa\Height(\pi_1).
\]

\emph{High degrees.} Let $n\ge8$ and $t=d-3n-1\ge0$. Suppose
\begin{equation}\label{eq:fixed-dimension-high-degree}
 \binom{t+2}{2}>R_*(d).
\end{equation}
For either type of family in Subsection~\ref{subsec:parameter-families},
take $\beta=1$ in Proposition~\ref{prop:full-row-currents}. Then
$\codim B\le R_*(d)$, the first-factor height is one, and the row height
is at most $2n$ for the hypersurface or $2n+1$ for the complement.
Use the common reduction at $\kappa=2n+2$. Since $\dim S\ge2$,
$h_S(t)\ge\binom{t+2}{2}>\codim B$, and $d-t-n+1=\kappa$.
The single-pencil comparison therefore excludes either family.

\begin{proposition}\label{prop:global-residual}
Suppose either \(n\ge n_0\), or \(n\ge8\) and
\eqref{eq:fixed-dimension-high-degree} holds for \(t=d-3n-1\ge0\).
Set $a_X=d-2n+3$ and $a_U=d-2n$. For $M=X$ with $d\ge2n-2$, or $M=U$ with $d\ge2n+1$, the locus $\bad_{M,n,d}$ is contained in a countable union of $\mathrm{GL}_{n+1}(\CC)$-invariant closed algebraic subsets of complex codimension at least $a_M$, together with a residual set of real Hausdorff codimension at least $\max\{4n,2a_M\}$.
\end{proposition}
\begin{proof}
\emph{Step 1. From a residual set to an affine family.} Let $E$ be the Borel
residual set in $\mathcal P_{n,d}=\PP(V_d)$, and let $p_{n,d}=N_d-1$
be the complex dimension of this parameter space. If
$\dim_{\mathrm H}E>2p_{n,d}-L_M$, then $E$ meets some coefficient
chart in a set of dimension greater than $2p_{n,d}-L_M$.
Apply Lemma~\ref{lem:frostman} to that intersection to obtain a compact
subset $\mathcal F_{\mathrm{proj}}$ carrying a probability satisfying~\eqref{eq:frostman}
with $s>2p_{n,d}-L_M$.

Coarea uses a measure in the affine coefficient space $V_d$.
Normalize one coefficient to one on the chart, and multiply the
equation by an independent complex scalar distributed by normalized
area on $|u-1|\le1/2$. This changes neither the hypersurface nor
its complement. These are bi-Lipschitz product coordinates on
the lifted compact family $\mathcal F\subset V_d\setminus\{0\}$,
whose projective image is $\mathcal F_{\mathrm{proj}}$: the scalar is
the distinguished coefficient, and division recovers the chart.
A coefficient ball restricts both the projective chart coordinates
and the scalar coordinate to balls of comparable radius. Thus the lifted
probability $\zeta$ on $\mathcal F$ has ball-counting exponent
$s+2=2N_d-\delta$, where
\[
 \delta=2N_d-2-s<L_M.
\]
Thus the affine probability satisfies~\eqref{eq:zeta-frostman}.
For conditioning on a compact subset of positive measure,
see Subsection~\ref{subsec:parameter-families}.

\emph{Step 2. Compact hypersurfaces.} Let $A_X$ be the union of the
closed algebraic sets in Proposition~\ref{prop:sharp-compact-algebraic},
each of complex codimension at least $a_X$. The residual
$E_X=\bad_{X,n,d}\setminus A_X$ is Borel by~\eqref{eq:BX-closed}.
Its equations define nonhyperbolic hypersurfaces and lie outside
$\alg_X$.
If $\codH E_X<L_X$, the reduction gives $(\mathcal F,\zeta)$
satisfying the compact assumptions of Subsection~\ref{subsec:parameter-families}.

If \eqref{eq:fixed-dimension-high-degree} holds with \(t\ge0\),
the single-pencil comparison above excludes this family.
Otherwise we have \(n\ge n_0\) and use the following argument.
With $v=n-1$ and $\beta=1/40$, Proposition~\ref{prop:full-row-currents}
gives $F\in\mathcal F$, $B\subset V_d$, and a current with
$\Height_T(\pi_1)=1$ and row height at most $n+1+v/40$. The gap at
$\kappa=n+1+v/20$ is at least $v/40>0$. Apply the common
reduction at this level. The exclusion $[F]\notin\alg_X$ also
rules out rational curves on $X_F$.

Lemma~\ref{lem:hilbert-growth} with $e=0$ gives
$h_S(d)\ge\binom{d+2}{2}>R_d$. Since $\codim B\le R_d<h_S(d)=\codim I(S)_d$,
evaluation on $B$ is generically nonzero along $S$.
The incidence gives a plane $W$ containing $(\ev_B,0)$ at the generic
point of $C$. Proposition~\ref{prop:same-row-comparison} gives its
restriction $W_B$, which contains $\ev_B$ and satisfies
$\Height(W_B)<\kappa\Height(\pi_1)$. But
Proposition~\ref{prop:global-compact} gives
$\Height(W_B)>\kappa\Height(\pi_1)$ for this same restricted row.
This contradiction proves $\codH E_X\ge L_X$ for $d\ge2n-2$.

\emph{Step 3. Complements: algebraic exceptions and the boundary.}
Here $g\ge1$. Include in $A_U$ the covering of $\alg_U$ from Proposition~\ref{prop:algebraic-bounds} and the
sets forming $A_X$, whose codimensions are at least $g+3$.
Only in the range $g\le n$ ($d\le3n$) add the closures of the
Jacobian strata of complex codimension at least $g$.
Thus every member of the countable covering has complex
codimension at least $g$. Invariance of the strata and their affine
inverse images is part of Lemma~\ref{lem:stratum-jacobian}.

Outside $A_U$, any parameter with a nonhyperbolic boundary already
belongs to $E_X$, which has real Hausdorff codimension at least
$L_X\ge L_U$. Thus it remains to bound only
\[
 E_U^\circ=\bad_{U,n,d}\setminus(A_U\cup E_X).
\]
The set $E_U^\circ$ lies in $\mathcal P_{n,d}\setminus\bad_{X,n,d}$,
which is Euclidean-open by~\eqref{eq:BX-closed}. On this open set,
hyperbolicity of the complement is equivalent to hyperbolic embedding
by Lemma~\ref{lem:complement-brody} and its proof. This condition is
relatively open by Zaidenberg's stability theorem, in its form for
the complete linear system of effective divisors, including nonreduced
divisors~\cite[Corollary~2.4 and the remark following its proof, p.~354]{ZaidenbergStability}.
The nonhyperbolic-complement locus is therefore relatively closed on this open set. Removing the
Borel set $A_U\cup E_X$ gives the Borel set $E_U^\circ$.
If $\codH E_U^\circ<L_U=\max\{4n,2g\}$, the affine reduction gives
$(\mathcal F,\zeta)$ satisfying~\eqref{eq:zeta-frostman}, with
$[F]\in E_U^\circ$ for every $F\in\mathcal F$. Thus $X_F$ is hyperbolic
and $[F]\notin\alg_U$. Since $U_F$ is not hyperbolic,
Lemma~\ref{lem:complement-brody} gives a nonconstant entire curve
in $U_F$, as required in Subsection~\ref{subsec:parameter-families}.

If \eqref{eq:fixed-dimension-high-degree} holds with \(t\ge0\),
the same single-pencil comparison excludes the family.
In the remaining cases \(n\ge n_0\).

\emph{Step 4. Near the threshold: $1\le g\le n$, or $2n+1\le d\le3n$.}
Here $L_U=4n$. The parameter strata of Lemma~\ref{lem:stratum-jacobian}
still available after removing $A_U$ have complex codimension $c<g$. Choose one of positive measure
and restrict to a compact positive-measure subset, so that the
limiting equation remains in that stratum. Now apply the Hilbert
partition of Lemma~\ref{lem:hilbert-reduction}. A fixed low value
$h\le10R$ is excluded by Proposition~\ref{prop:low-log-exclusion}.

If instead $h(F)>10R$ throughout the retained family, use the
nested row of Proposition~\ref{prop:nested-log-currents}. It gives
$F\in\mathcal F$ and $T$ with $\Height_T(\pi_1)=1$ and row height at
most $n+1+1/40$. At level $n+2$ the gap is at least $39/40$.
At this level the common reduction gives $S\not\subset X_F$,
$\dim S\ge2$, and $h_S(2)\ge h(F)>10R$. The limiting equation
$F$ lies in the retained stratum, so $c<g$. The flag, alternating
extension and incidence on two $J_F$ arguments supplied by
Proposition~\ref{prop:nested-log-currents} hold at the generic point
of $C$. With the divisor weights from $T_C$, this tensor satisfies
$\Height(\vartheta)<(n+2)\Height(\pi_1)$, while
Corollary~\ref{cor:core-log-endpoint} gives
$\Height(\vartheta)\ge(n+2)\Height(\pi_1)$ for this same tensor.

\emph{Step 5. Beyond the threshold range: $g>n$, or $d>3n$.}
The degree surplus allows a single pencil without a Hilbert or
Jacobian stratification. Use the unrestricted row of Proposition~\ref{prop:full-row-currents}
with $\beta=\min\{1/2,g/(16n)\}$ and reserve $t=\lfloor g/4\rfloor$
for the pencil multiplier. This gives $F\in\mathcal F$, $B\subset V_d$
and a current with first-factor height one and decomposable row of
height at most $n+1+n\beta\le n+1+g/16$. The common
reduction with $\kappa=n+1+g/8$ gives $S$ of dimension at least two.
Since $g>n$ and $d<3g$, the cutoff and linear Noether normalization give
\[
 \codim B\le R_\beta
 \le1+2C_a d\log(d+2)\max\{2,16n/g\}
 \le1+96C_a g\log(3g+2)<g^2/32\le h_S(t).
\]
The last inequality uses $h_S(t)\ge\binom{t+2}{2}$. Also
$d-t-n+1=n+1+g-t\ge n+1+3g/4>\kappa$.
The single-pencil comparison excludes the family.

Both degree ranges
therefore give $\codH E_U^\circ\ge L_U$. The residual outside
$A_U$ is contained in $E_U^\circ\cup E_X$; countable stability and
$L_X\ge L_U$ give the required codimension.
\end{proof}

\begin{proof}[Proof of Theorem~\ref{thm:sharp-endpoint}]
Each algebraic set in the covering from
Proposition~\ref{prop:global-residual} has complex codimension at least
$a_M$, hence real Hausdorff codimension at least $2a_M$.
The residual has real Hausdorff codimension at least
$\max\{4n,2a_M\}$, so the countable union gives the same lower bound
$2a_M$ for the full nonhyperbolic locus. In the opposite direction,
the two line families from Corollary~\ref{cor:line-upper-bounds}
are contained in the corresponding exceptional loci and have real
dimension $2p_{n,d}-2a_M$ already on the smooth parameter space.
This proves the codimension equalities and their attainment in the
smooth locus. In both stated degree ranges $a_M>0$, giving the
full-measure assertions at each fixed degree.
\end{proof}

\begin{corollary}\label{cor:fixed-dimension-high-degree}
For \(n\ge8\) and \(d\ge3n+1\), the codimension formulas
\eqref{eq:codim-X} and~\eqref{eq:codim-U} hold, also on the smooth
locus, whenever \eqref{eq:fixed-dimension-high-degree} holds with
\(t=d-3n-1\).
In particular it suffices that
\[
 d\ge\max\{6n+2,\ 510{,}000{,}000\}.
\]
\end{corollary}
\begin{proof}
The preceding proof of the codimension formulas uses only the
covering in Proposition~\ref{prop:global-residual} and the line
examples. Both apply in this range.

For the explicit bound, put \(D_0=510{,}000{,}000\).
Since \((27/10)^{21}>2(D_0+1)\) and \(e>27/10\),
\(\log(2(D_0+1))<21\). With \(C_{\mathrm{Tay}}=6\cdot10^6\),
\[
 3\cdot10^6(D_0+2)\cdot21+15D_0+1<D_0^2/8.
\]
The ratio
\(\bigl(3\cdot10^6(d+2)\log(2(d+1))+15d+1\bigr)/d^2\)
decreases for \(d\ge D_0\). Thus \(R_*(d)<d^2/8\) there.
If also \(d\ge6n+2\), then \(t\ge d/2\), so
\(\binom{t+2}{2}>d^2/8\).
\end{proof}

\section*{Acknowledgments}
Song-Yan Xie thanks Jo\"el Merker and Julien Duval for sharing
their insights into the jet-differential method and the construction
of explicit hyperbolic examples, respectively, during his doctoral
studies at Orsay a decade ago.
Their insights brought the limitations of both approaches into focus
and prompted the authors to develop the method used here.

\section*{Grant support}
S.-Y. Xie acknowledges partial support from the National Key R\&D Program of China under Grants No.~2023YFA1010500 and No.~2021YFA1003100, and from the National Natural Science Foundation of China under Grants No.~12288201 and No.~12471081, as well as support from the Xiaomi Young Talents Program.

B. Guo and L. Hou acknowledge support from the CAS Project for Young Scientists in Basic Research under Grant No.~YSBR-033.

\section*{AI assistance}
The guiding idea, shared with Dinh Tuan Huynh several years
earlier, was a Bertini-type incidence argument. In the product of the
intended moduli space of nonconstant entire curves and the parameter
space of hypersurfaces, the pairs in which the curve lies on the
hypersurface should project to only a small set of hypersurface
parameters. Since no suitable algebraic moduli space of entire curves
was available, we developed a probabilistic version using
finite-dimensional parameter spaces of rational maps to approximate
holomorphic disks taken from entire curves.

This work grew out of a decade of research on complex hyperbolicity.
In July 2026, we used GPT 5.6 to explore two routes.
Our jet-differential approach did not improve the known
\(O(n^4)\) bound~\cite[Theorem~1.4]{BercziKirwan}. To construct explicit
hyperbolic hypersurfaces of degree \(O(n)\), a problem we had long
discussed with Huynh, we tried several methods, including
Zaidenberg's deformation method, but obtained no such examples.
We thank Guoxiong Gao for testing both routes at our suggestion
with the Pharos system at Peking University. The Pharos tests did not
improve the degree bound. In August, after our own and the Pharos
team's unsuccessful attempts using Zaidenberg's deformation method, we asked
Julien Duval whether he could construct a hyperbolic octic in
\(\PP^4\). In November, he constructed one by deforming a union of
two quartics~\cite[Theorem~1]{DuvalOctic}. The method
developed here still does not reach that case.

In August 2026, we began testing the probabilistic idea with
random polynomials. The classical point of comparison was Clemens's
theorem: a very general hypersurface of degree \(d\ge 2n-1\) in \(\PP^n\)
contains no rational curves~\cite[p.~629, after Theorem~1.1]{ClemensGeneric}. We
asked how likely it is that a small neighborhood of a random
hypersurface contains a rational curve. With GPT 5.6, we used
finite sampling on holomorphic disks to obtain hyperbolic examples of
degree \(O(n\log n/\log\log n)\), with probability exponentially
close to one in our random-polynomial model. In early September,
we shared the bound, but not the proof, with Mihai P\u{a}un. OpenAI's October~6 release included no
paper directly addressing the Green--Griffiths--Lang conjecture or
Kobayashi's conjecture for general hypersurfaces and their
complements~\cite{OAIRelease}. This reinforced our view
that the standard approaches we had tried were not the right route
to the degree bounds sought here, and we focused on the probabilistic
approach.

Replacing disks by rational curves brought the bound down to \(O(n)\).
We then modified disks from entire curves and truncated their lifts
to obtain rational approximations; comparison with the Veronese image
yielded \(2n+o(n)\). Finally, we put a possibly singular probability
measure on a hypothetical exceptional family. The Frostman small-ball
bound yielded \(2n+O(1)\) with a full-measure conclusion, as well as the
Hausdorff-codimension estimates.

We supplied the guiding ideas. From July to December 2026, ChatGPT
(5.6, 6, and 6.2) helped at each stage to find viable routes and work out
the arguments and calculations. We also used GPT and Gemini to draft
and revise the exposition, and we take responsibility for the proofs
and the final text.

\end{document}